\documentclass[reqno,10pt]{article}
\usepackage[utf8]{inputenc} 
\usepackage[T1]{fontenc} 
\usepackage{longtable}
\usepackage{soul}
\usepackage[a4paper]{geometry} 
\usepackage{amsmath, amssymb, mathtools, amsthm, bbm}
\usepackage{mathtools} 
\usepackage{mathrsfs} 
\usepackage{graphicx} 
\usepackage{vwcol} 
\usepackage{mathpazo}
\usepackage[OT1]{eulervm}
\usepackage{xcolor}
\usepackage[backend=biber,maxbibnames = 99, url = false, isbn = false]{biblatex}
\AtEveryBibitem{\clearlist{issn}}
\AtEveryBibitem{\clearfield{pages}}
\AtEveryBibitem{\clearfield{note}}

\usepackage[title]{appendix}
\usepackage{varwidth}
\usepackage{enumitem} 
\usepackage{multicol}
\usepackage[colorlinks=true]{hyperref}
\hypersetup{
    breaklinks=true,
    colorlinks,
    citecolor={[rgb]{1,0,0}},
    filecolor={[rgb]{1,0,0}},
    linkcolor={[rgb]{1,0,0}},
    urlcolor= {[rgb]{1,0,0}}
}

\newcommand{\one}{\mathbf{1}}
\newcommand{\R}{\mathbb{R}}
\newcommand{\N}{\mathbb{N}}

\newcommand{\sP}{\mathscr{P}}
\newcommand{\BV}{\mathrm{BV}}
\newcommand {\Om} {\Omega}

\newcommand {\e}  {\varepsilon}

\newcommand {\Chi} {{\bf \raise 2pt \hbox{$\chi$}} }

\newcommand {\sgn} { {\rm sgn} }

\newcommand {\caH} { {\mathcal H} }

\newcommand {\cas} { {\mathcal S} }

\newcommand {\caN} { {\mathcal N} }
\newcommand {\caS} { {\mathcal S} }

\newcommand {\caU} { {\mathcal U} }

\newcommand {\caW} { {\mathcal W} }

\newcommand {\bs}{\boldsymbol}

\newcommand {\el}   {k}

\newcommand {\tho} { {\text{\normalfont\TH}} } 

\newcommand{\dist}{\mathrm{dist}}

\newcommand{\co}{\colon}
\newcommand{\diff}{\mathop{}\!\mathrm{d}}

\theoremstyle{plain}
\newtheorem{thm}{Theorem}[section]

\newtheorem{lemma}[thm]{Lemma}

\newtheorem{proposition}[thm]{Proposition}
\newtheorem{corollary}[thm]{Corollary}

\theoremstyle{definition}
\newtheorem{definition}[thm]{\bf Definition}
\theoremstyle{remark}
\newtheorem{remark}[thm]{\bf Remark}

\title{On the Hyperbolic Structure of Advection-Cross-Diffusion Systems in One Spatial Dimension}

\author{Guy Parker  \thanks{
Address: Université Claude Bernard Lyon 1, ICJ UMR5208, CNRS, Ecole Centrale de Lyon, INSA Lyon, Université Jean Monnet, 69622
Villeurbanne, France. \\ E-mail: parker@math.univ-lyon1.fr.}
}

\date{}

\usepackage{xurl}

\begin{document}

\maketitle

\begin{abstract}
\noindent 
In the modelling of biological phenomena, several proposed systems describe the evolution of two interacting species whose densities evolve according to a common pressure, driving a joint diffusive behaviour. 
However, where the pressure is common across the populations, the dynamics of the two densities may vary due to advective effects which are specific to each species.
In this manuscript, we study the associated class of cross-diffusion systems over one spatial dimension and time, investigating how a specific change to Lagrangian coordinates reveals a parabolic-hyperbolic structure between the aggregate density and a ratio variable which, in the Eulerian frame, appears only to satisfy a transport equation. 
Combining techniques from the theory of scalar conservation laws with local parabolic estimates, we apply this novel perspective to uncover a one-sided Lipschitz regularity for each density which, remarkably, can only be observed when the dynamics of the two species genuinely differs.
By consequence of this novel inequality, we establish a BV regularity which occurs from measure valued inital data and develop original methods by which to obtain the existence and non-uniqueness of weak solutions.
Our analysis holds for pressure laws which behave like a power law of positive exponent.
\end{abstract}
\newline\textit{Keywords and phrases:} Scalar Conservation law, Cross-diffusion, Oleinik Estimate, Hyperbolic-Parabolic.
{\tableofcontents}
\section{Introduction}\label{sec:Intro}
In models which describe the behaviour of multiple interacting species, it is often assumed that the constituent agents will evolve so as to minimise their proximity to the overall population, a behaviour which is motivated by a need to maximise access to resources, nutrients or personal space \cite{gurtinmaccamy77,GurneyNisbet75,Ernest71}.
Thus, in describing the corresponding systems at the macroscopic level, such an assumption is reflected in the governing equations by letting the evolution of each species' density be driven by the minimisation of a common pressure whose size depends only on the aggregate of the two populations. 
The behaviour and dynamics of the resulting cross-diffusion systems has been studied since  \cite{GurtinPipkin,TravisBusenberg} and has paved the way for applications in the study of tumour growth \cite{SherrattChaplain01,Friedman04,BertschHilhorst20}. 
However, whilst fruitful in application, much of the theory for these models is limited to the setting in which the dynamics are completely homogeneous across the two species, a limitation which excludes the investigation and faithful replication of many phenomena of interest.

\medskip 

In this manuscript, we develop a theory which allows the two species to exhibit heterogeneous dynamics arising from an individual advection. 
The inclusion of these effects is particularly relevant in the study of cell-cell adhesion \cite{CarrilloMurakawa19,FalcoBakerCarrillo24} and digit morphogenesis \cite{Tsutsumietal25}.

\medskip 

To formally construct the system, let $(\rho_1,\rho_2)$ be a pair of densities which evolve in a smooth, bounded and open domain $\Omega \subset \R^n$, and whose dynamics are governed by a common pressure law $f \in C^3(0,+\infty)$.
A typical example here is the positive power law: $f(s) \propto s^\alpha$ with $\alpha > 0$. 
The system is then endowed with potentials $U_i\in C^2(\Om)$, which prescribe the advective effects, and equipped with no-flux boundary conditions so that the governing equations read
\begin{equation}\label{eq:formalintro}
\begin{cases}
        \partial_t \rho_i = \nabla \cdot \left( \rho_i \nabla\left( f'(\rho_1 +\rho_2) + U_i\right) \right) \text{ in } (0,+\infty) \times \Omega, \\[5pt]
        0 = \rho_i \nabla\left( f'(\rho_1 +\rho_2) + U_i\right) \text{ on } (0,+\infty) \times \partial\Omega, 
\end{cases}
\text{ for } i \in \{1, 2\}.
\end{equation}

\subsection*{Literature Review}
The prevailing obstruction to a detailed analysis of System \eqref{eq:formalintro} is caused by the distinct irregularity which is to be expected of the constituent densities. 
This irregular behaviour is brought about by the degeneracy of the diffusion. 
In particular, writing the matrix of cross-diffusion coefficients 

\medskip 

\[
\begin{pmatrix}
    \rho_1 f''(\rho_1+\rho_2) &   \rho_1 f''(\rho_1+\rho_2) \\
      \rho_2 f''(\rho_1+\rho_2) &   \rho_2 f''(\rho_1+\rho_2)
\end{pmatrix}
\]

\medskip 

one observes that this matrix is not strictly positive definite for any value of $(\rho_1,\rho_2) \in \R^2$ and therefore System \eqref{eq:formalintro} resists the application of popular existence theories, such as those established in \cite{Amannqlsexistence,Jun:15}, which require that the matrix of cross-diffusion coefficients possesses some of notion uniform ellipticity. 

\medskip 
As a consequence of this structural degeneracy, it has been observed that solutions to System \eqref{eq:formalintro} may possess discontinuous densities which exhibit jump discontinuities and sharp inter-species interfaces (see \cite{BertschGurtin87EqualVelocity}), even in one spatial dimension and when there are no drifts. 
Moreover, the development of jump discontinuities suggests that there is no possibility to derive global-in-time Sobolev estimates for each species and, without such estimates, even a weak existence theory presents a significant challenge. 
Indeed, without further estimation, it is not clear that any given approximation of System \eqref{eq:formalintro} possesses the compactness needed to identify the product term 
\[
\rho_i\nabla(\rho_1 + \rho_2) 
\]
which appears within the momentum.

\medskip 

When the system exhibits a species-homogeneous structure, the difficulty imposed by the lack of regularity is slightly mitigated. 
In particular, if each species follows a similar dynamic then System \eqref{eq:formalintro} remains homogeneous with respect to its aggregate density, facilitating a route to well-posedness (for instance, see \cite{GwiPerSwi:19,BubPerPouSch:20,JacobsRCDS}).
On the other hand, when the drifts are truly distinct, this strategy breaks down: the homogeneity is lost and the dynamics of the aggregate density heavily depend on the constituent populations. 
Despite these difficulties, several recent works have proliferated an analysis of the heterogeneous system in the setting of one spatial dimension, establishing the existence and non-uniqueness of weak solutions. 
Along this line of investigation, we can delineate two distinct approaches in the literature. 

\
\subsubsection*{Segregated Solutions}

Given two initial densities which are segregated and ordered, so that the support of one density sits entirely to the left of the other, one may expect that the two species remain segregated, preserving an essentially disjoint support, as long as the drifts are suitably chosen with respect to this initial ordering (for illustration, see \cite[Page 16. Figure 1]{MeszarosKim2018}).
This scenario was the setting of \cite{MeszarosKim2018}, where the existence of ordered and segregated solutions was proven using a minimising movement scheme and techniques from optimal transport. 
On the other hand, without a distinct ordering between the initial profiles and the drifts, the global persistence of segregation is far less intuitive. 
However, this was the study of the recent work \cite{santambrogioschulz2026segregated}, where, in assuming segregated initial data, a global existence theory for segregated solutions was proven in the absence of any ordering constraints, this time, applying a minimising movements scheme from a Lagrangian perspective.

\subsubsection*{Vanishing Viscosity Solutions}

In parallel to the work on segregated solutions, a line of research has also established the existence of solutions when the densities are allowed to segregate or overlap. 
Here, weak existence was initially established for a logarithmic pressure law in the case of \emph{totally mixed} solutions \cite{meszarosParker} which require that the initial densities share the same support.
To do so, the authors used a viscous approximation of System \eqref{eq:formalintro} to produce a smooth approximation of the dynamics. 
Then, via a suitable transformation of variables and the consequent development of an $L^\infty_t \BV_x $ theory, it was shown that weak solutions could be obtained in the inviscid limit.
Subsequently, in \cite{elbarfilippo2025}, this approach was expanded upon, facilitating an existence theory for fast-diffusions and, following this, the necessity of the total mixing assumption was disposed of in \cite{MeszarosParker26}.

\medskip 

Most recently, the existence of solutions extended to a pressure law corresponding to a power law of any positive exponent \cite{Skrzeczkowski2026crossdiffusion}. 
Whilst using a vanishing viscosity approach, this existence result did not rely upon $\BV$ estimates. 
Instead employing compensated compactness techniques, utilising Young measures and the div-curl Lemma to assert a strong compactness for the pressure gradient. 
In the present work, we consider whether System \eqref{eq:formalintro} also admits a cohesive $\BV$ theory in this setting, with particular regard to the slow-diffusive regime for which the question of $\BV$ regularity has remained unanswered. 
To this question, we provide an answer in the positive and, as a corollary to these findings, supply a new compactness argument with which to guarantee the existence of weak solutions.

\subsubsection*{Non-Uniqueness}
Given the two distinct approaches, it is natural to question whether the segregated and vanishing viscosity solutions coincide.
Indeed, when the drifts are identical across the species, the aggregate density generates a unique flow along which each species is transported, meaning that the two solutions concur.
Surprisingly, however, it has been shown that System \eqref{eq:formalintro} can become ill-posed in the class of weak solutions when the drifts differ from one another, with the segregated and vanishing viscosity solutions yielding distinct profiles. 
The segregated solution preserves all of the inter-species interfaces whilst the vanishing viscosity solution causes sharp interfaces to break down when the two drifts push the phases together. 
This result was proven simultaneously in \cite{carilloyaojungelskrzecz26,elbarparker26}. 
In particular, \cite{carilloyaojungelskrzecz26} proves the result for linear potentials and a symmetric data, investigating the rate at which the two species mix, whereas \cite{elbarparker26} proves a weak non-uniqueness for any choice of segregated data given a pair of potentials which push the two phases together.

\subsection*{Hyperbolic Estimates: The Lagrangian Lens}
To develop a complete understanding of System \eqref{eq:formalintro}, we propose that it is insufficient to study the dynamics from a uniquely Eulerian point of view. 
Rather, our proposal is to study the evolution of the ratio function: 

\medskip 

\[
r\coloneqq \frac{\rho_1}{S},
\]

\medskip 
along the flow generated by the aggregate density:

\[
S \coloneqq \rho_1 + \rho_2.
\]

\medskip 

This strategy works particularly well in one spatial dimensional because $S$ satisfies a continuity equation and, consequently, the flow map of $S$ is characterised precisely through its quantile function, which we denote $X\co (0,+\infty) \times (0,2) \to \R $.
Moving from the Eulerian frame to the Lagrangian frame is then tantamount to changing perspectives from spatial coordinates to cumulative mass coordinates. 
In fact, this Lagrangian perspective was already taken in \cite{santambrogioschulz2026segregated} regarding the construction of segregated solutions.

\medskip 

By considering the evolution of the \emph{Lagrangian} ratio $u\co(0,+\infty) \times (0,2) \to \R $, which is given by 

\medskip 

\[
u(t,m) \coloneqq r(t, X(t,m)),
\]

\medskip 

we show that the ratio is not merely transported, as in the Eulerian frame, but instead satisfies a scalar conservation law, taking the form

\medskip 

\begin{equation}\label{intro:burgers}
\begin{split}
    \partial_t u + \partial_m \Phi(u,m,t)&= 0, \\[5pt]
    & \text{with }\Phi(u,m,t) \coloneqq  -u(1-u)\caW(m,t)
\end{split}
\end{equation}

\medskip 

for a suitably defined weight function $\caW \co (0,+\infty) \times (0,2) \to \R$. 
\subsubsection*{The Ole\u{\i}nik Estimate}

The hyperbolic structure of Equation \eqref{intro:burgers} sets the stage to apply techniques developed specifically for scalar conservation laws.
Particularly, the one-sided Lipschitz estimate developed by Ole\u{\i}nik \cite{oleinik57,ladyzhen56} which, in its original form, establishes that, given a strictly convex flux $\Psi \in C^2([0,+\infty))$, the entropy solution of the law 

\vspace{.5em}

\[
\partial_t u + \partial_x \Psi(u) = 0
\]

\vspace{.5em}
satisfies a one-sided estimate of the form 

\medskip 

\begin{equation}\label{eq:oleinik}
\partial_x u_t \leq \frac{K}{t} 
\end{equation}

\medskip 

for a constant $K$ which is independent of the initial data, depending instead on the positivity of $\Psi''$.

\bigskip 

In our current setting, the weight $\caW$ satisfies the equality

\medskip 

\begin{equation}\label{eq:theweight}
    \begin{split}
        \caW   \coloneqq S \circ X &\cdot \Theta \circ X \\[5pt]
        &\text{with} \quad \Theta  \coloneqq \partial_x \left(U_1-U_2\right)
    \end{split}
\end{equation}

and so Ole\u{\i}nik's original theory does not immediately apply: the flux lacks homogeneity across both time and space. 
Further, and more crucially,
\medskip 

\[
\sgn\left(\partial_{uu}\Phi\right) = \sgn(\caW)
\]

\medskip 

meaning that the strict convexity (or concavity) of the flux can deteriorate and oscillate, either as the aggregate density approaches the vacuum state: $ S \to 0 $, or as the disparity between the drifts associated to each species begins to vanish: $\Theta \to 0$. 

\medskip

Acknowledging this structure, we thus develop a one-sided Lipschitz theory that accommodates for the inherent oscillation and degeneracy of the flux.
Specifically, we prove that, for each $\el,t_0 > 0$, there exists $K >0$ such that

\medskip

\begin{equation}\label{eq:oleinik2}
\one_{\{\caW_t > \el\}}\partial_m u_t \leq K\left(1+\frac{1}{t-t_0}\right) \text{ for } t \in (t_0,+\infty)
\end{equation}

\medskip 

where the size of $K$ is independent of the regularity of the initial densities and, instead, depends only on the choice of $\el$ and $t_0$ along with the choice of prescribed data -- for instance, the potentials and the pressure law.
Moreover, if the sum of the initial densities is Lipschitz continuous, we also prove that $K$ can be chosen independently of $t_0$, thereby recovering classical the $1/t$ decay rate from the hyperbolic theory.

\subsubsection*{Method}

Across the study of hyperbolic conservation laws, several works establish a one-sided regularity framework for scalar laws which exhibit an inhomogeneous flux \cite{dafermos77,CannarsaMennucciSinestrari97,Robyr08}, or a flux which oscillates between convexity and concavity \cite{Cheng86,marconi18,glass08}, as in our current setting. 
However, due to the discontinuous nature of System \eqref{eq:formalintro}, the flux in Equation \eqref{intro:burgers} exhibits a very low regularity and, consequently, it is not clear that any such theory can provide a one-sided estimate without utilising the precise structure of System \eqref{eq:formalintro} more exhaustively. 
In recognition of this, we tailor a new approach which exploits the coupling of the evolution between $u$ and $S$ and, in essence, establishes that the oscillations of the two variables are  correlated in a way which preserves the integrity of a one-sided admissibility condition. 

\medskip

Indeed, in recalling Equation \eqref{intro:burgers}, it is clear that the evolution of $\partial_m u$ depends on second order contributions, such as $\partial_{mm}( S\circ X)$, for which any a priori estimate is lacking.
On the other hand, $S$ itself satisfies a second order parabolic equation.
Consequently, our strategy is to eliminate the unbounded high order contributions present in the evolution of $\partial_m u$ by studying its evolution when multiplied and addended by carefully chosen functions of $u, \Theta$ and $S$ whose combined evolutions produce the same high order contributions but with the opposite sign.
In particular, we examine the evolution of 

\bigskip 
   \begin{equation}\label{eq:hintro}
       \mathcal{H}[\varphi]\coloneqq \varphi^2\left(\Theta^3 \circ X \cdot \partial_m u -\Theta^4 \circ X \cdot u(1-u)\mathcal{N}(S \circ X)\right)
   \end{equation}

\bigskip 
   
for a suitably chosen non-linearity $\mathcal{N}$, and a cut-off function $\varphi$ which allows us to avoid potentially singular behaviour as the flux degenerates at $S \to 0$.
Then, by studying the dissipation of $\mathcal{H}_t[\varphi_t]$ at its maximal point, we derive an inequality of the form 

\bigskip 

\begin{equation}\label{eq:ediintro}
    \frac{d}{dt}\left[\left(\max_{m\in[0,2]}\mathcal{H}[\varphi]\right)_{+}\right]\bigg|_{t} \leq c_1-c_2\left(\max_{m\in[0,2]}\mathcal{H}[\varphi]\right)_{+}^2\bigg|_{t} 
\end{equation}

 \bigskip

which thus facilitates a one-sided bound for $\Theta ^3\partial_mu $ in the spirit of Ole\u{\i}nik's original method.

\subsubsection*{Regularity, Compactness \& Existence}

After returning to the Eulerian frame and further leveraging the parabolic structure of the aggregate density, Inequality \eqref{eq:oleinik2} allows us to prove that solutions of System \eqref{eq:formalintro} instantaneously acquire $\BV$ regularity on the set $\{\caW \neq 0\}$, even beginning from measure data. 
In particular, we show that, for each $\el > 0$ and $t_1 > t_0 > 0$,

\medskip 

\begin{equation}\label{eq:oleinik2.5}
[\partial_x(U_1-U_2)]^3 \cdot \partial_x (\rho_{1,t}-\el)_{+} \leq K\left(1+\frac{1}{t-t_0}\right) \ \mathrm{for} \ t  \in (t_0,+\infty).
\end{equation}

\medskip 

Which, by corollary, yields the regularity 

\begin{align*}
     [\partial_x(U_1-U_2)]^3 (\rho_i-\el)_{+} \in C_{weak*}(t_0,+\infty;\BV(\Omega)) \quad \mathrm{ for } \quad  i \in \{1,2\}.
\end{align*}

\medskip

From the above estimates, it is quite remarkable to observe that $(\rho_{1},\rho_{2})$ produce an instantaneously higher regularity on the set where the two drifts differ, even up to an infinite time horizon. 
Moreover, rather than existing as a technical restriction, the above regularity is genuinely reflected in the dynamics of the system. When the potentials are identical across the two species, the system is
homogeneous with respect to the aggregate density and, as such, no BV regularisation can occur: each density is merely transported along the flow generated by their sum.

\medskip

Furthermore, since $\caW$ only degenerates at a vacuum or when the drifts coincide, this weighted $L^\infty_t\BV_x$ theory
provides enough compactness to identify \eqref{eq:formalintro} as the limiting System of our chosen approximation. 
Indeed, where the
weight approaches zero, System \eqref{eq:formalintro} no longer demands strong compactness for each density since the system
either approaches vacuum or becomes homogeneous with respect to the aggregate density.
Hence, a second application of our one-sided Lipschitz theory is 
to obtain an original method with which to prove the existence of weak solutions for pressure laws of any positive exponent, a result which was first proven in \cite{Skrzeczkowski2026crossdiffusion} by methods involving compensated compactness.

\subsubsection*{Admissible Shocks \& Non-Uniqueness}

The quantity $\Theta$ can be understood as the disparity between the velocity of the two species:
\begin{equation*}
\begin{split}
\Theta = \bs{v}_2 & - \bs{v}_1, \\[5pt]
& \text{ where } \quad \bs{v}_i \coloneqq -\partial_xf'(S) -\partial_xU_i.
\end{split}
\end{equation*}
By proving Inequality \eqref{eq:oleinik2.5}, this manuscript shows that the singular part of the measure

\medskip 

\begin{equation*}
     \partial_x (\rho_1-\el)_{+} \cdot (\bs{v}_{1,t} - \bs{v}_{2,t})
\end{equation*}

\medskip 

is always non-negative.

\bigskip 

Moreover, since our one sided Lipschitz estimate shows that shocks arising from a vanishing viscosity solution can only occur in one direction, a third application of our theory is to establish the non-uniqueness of weak solutions and the instability of inter-species interfaces. 
This result was first proven in \cite{elbarparker26,carilloyaojungelskrzecz26} by studying an entropy which measures the mixing of the two species, however, it also follows readily from our one-sided inequality. 
On the one hand, jump discontinuities which violate the one-sided Lipschitz condition are immediately broken down into a smooth mixing area.
On the other hand, the segregated solutions constructed in \cite{santambrogioschulz2026segregated} preserve discontinuous inter-species interfaces, regardless of their direction of travel, and so the two solutions can not generically coincide.

\subsubsection*{A Vanishing Viscosity Approach}
To produce a smooth approximation of Equation \eqref{intro:burgers}, we add a viscosity in the dynamics of each species density which, when viewed in the the Lagrangian frame, yields the non-linear parabolic equation 

\medskip 

\begin{equation}\label{eq:viscousburgersintro}
\partial_t u +\partial_m \Phi(u,m,t) = \e \partial_m \left([S^2 \circ X] \partial_m u \right).
\end{equation}

\medskip 

The above regularisation reveals an interesting feature: the addition of a linear diffusion in the Eulerian frame does not correspond to the addition of a linear diffusion in Lagrangian coordinates (and vice versa). 
On the one hand, this inconsistency begs the question: is there a more intrinsic choice of regularisation, either between the two or otherwise?
On the other hand, this dichotomy generates a genuine technical difficulty when we try to show that the one-sided Lipschitz inequality holds uniformly with respect to the viscosity. 
Indeed, given a fixed parabolic approximation, the problem of deriving uniform $\BV$ estimates for hyperbolic systems is widely understood to be non-trivial (for instance, see \cite{Bressan24,chenKangVasseur25,BianchiniBressan05,dafermos00}).
Moreover, we can not choose a linear viscosity in Equation \eqref{eq:viscousburgersintro} without damaging the linearity of the regularisation from the Eulerian perspective. 
Not only would doing so destroy the gradient flow structure of the approximating system (see Definition \ref{energy}), it would also lead to a substantial difficulty when we derive the Sobolev estimates for the aggregate density which are needed simultaneously for the derivation of our one-sided Lipschitz theory. 

\medskip 

To navigate the non-linearity of our approximation, we control the rate at which certain high order derivatives of $r$ and $S$ can blow-up in the inviscid limit, establishing a specific quantitative rate in $\e$.
Then, consistent with our philosophy for the low regularity flux, we are able to prove that the one-sided Lipschitz estimate holds uniformly with respect to the viscosity by carefully studying the optimality conditions which are satisfied by $\caH[\varphi]$ at its maximal point.
In doing so, we establish the cancellation of further unbounded contributions which arise from the regularising term on the right hand side of Equation \eqref{eq:viscousburgersintro}.

\medskip

Nevertheless, due to the observed non-uniqueness phenomenon, it appears that a smooth approximation of System \eqref{eq:formalintro} is necessary in order to select the correct notion of solution.
Hence, we emphasise that our results do not hold for all solutions of System \eqref{eq:formalintro}, particularly those which are globally segregated, but, rather, only for those which can be obtained as an inviscid limit.
In fact, it appears that our scalar conservation law \eqref{intro:burgers} also gives rise to an entropy condition which is able to characterise a unique entropy solution for the system i.e. the solution which is observed from the inviscid limit.
This said, we defer the characterisation of such entropy solutions to later work, rather focusing here on the regularity and well-posedness theory that can be derived in a unified framework by consequence of the hyperbolic structure.

\subsubsection*{On The Hyperbolic Structure in Higher Spatial Dimensions}
As an aside to our one-dimensional analysis, we emphasise that the scalar conservation law structure which we discover for the Lagrangian ratio variable holds in any spatial dimension, at least by formal computation. 
Indeed, suppose that $S$ denotes the aggregate density for a solution of System \eqref{eq:formalintro} over $\Om \subset \R^n$, and suppose that there exists a flow map $X\co (0,+\infty)\times [0,2]^n \to \Om $ such that

\medskip 

\[
S_t = {X_t}_{\#} \left(\mathscr{L}^n\big|_{[0,2]^n}\right).
\]

\medskip 

Then, by formal computation, it follows that the Lagrangian ratio variable, which is given by $u = r \circ X$, satisfies the scalar conservation law 

\medskip 

\[
\partial_t u = \nabla \cdot \left(u(1-u) (DX)^{-T}[\nabla(U_1-U_2)] \circ X\right) \quad \text{ on } (0,2)^n \times (0,+\infty).
\]

\medskip 

In the one-dimensional setting, the aforementioned flow map $X$ corresponds exactly to the quantile function of $S$ and thus we recover the structure of Equation \eqref{intro:burgers}. 
Furthermore, in this setting, the regularity of $X$ may be characterised precisely in terms of estimates for $S$.

\medskip 

On the other hand, in higher dimensions, the integrability of the object $DX$, which appears in the flux of the above conservation law, can not simply be determined by estimating the aggregate density. 
Indeed, whilst $S$ can characterise the integrability of $\det(DX)$, a higher dimensional flow may also possess various rotational components which are not so easily quantified, thus rendering unclear the precise regularity of $DX$, especially when $X$ is not the gradient of a potential.
This motivates our focus on the one-dimensional setting in the current manuscript.

\medskip 

\subsection*{Momentum Estimates: The Eulerian Frame}
To facilitate the main one sided estimate, it is insufficient to apply our new Lagrangian perspective on its own. 
On the contrary, proving Inequality \eqref{eq:oleinik2} demands a strong a priori regularity for the aggregate density which must also harness the Eulerian perspective, exploiting the parabolic dynamics of the sum to derive its space-time Sobolev regularity and spatial Lipschitz continuity. 
However, such regularity can not be proven by using existing techniques for advection-diffusion equations, particularly those which have been used to establish an Aronson--B\'enilan inequality \cite{kimzhang21,DavidSchmidtchen24} since they demand at least a third order regularity for the drift. 
Indeed, in our setting, the aggregate density satisfies the drift-diffusion equation

\begin{equation}\label{eq:sum}
\begin{split}
  \partial_t S = \partial_{xx}(g(S)) & + \partial_x(S\bs{v}_S ), \\[5pt]
 & \text{with} \quad \bs{v}_S \coloneqq r\partial_xU_1 + (1-r)\partial_xU_2 \quad \text{and} \quad g(s) \coloneqq \int_0^s rf''(r) \diff r
\end{split}
\end{equation}

\medskip

where, due to the jump discontinuities which can form across the system, the drift term $ \bs{v}_S$ is never generically more regular than $\BV$. In particular, due to this low regularity of $\bs{v}_S$, the application of standard parabolic techniques yields an estimate no better than $ S \in L^p_t W^{1,p}_x$ for $p < + \infty$.

\medskip

Meeting this difficulty, our approach is to study the evolution of the aggregate momentum, thereby deriving a regularity for the sum of the densities which was previously unknown in the study of System \eqref{eq:formalintro}.
In particular, we show that the momentum variable $Q$, given by

\medskip 

\begin{equation}\label{eq:momintro}
  Q \coloneqq S\partial_xf'(S) + \rho_1\partial_xU_1+ \rho_2\partial_xU_2 = \int_0^x \partial_t S(x')\diff x',  
\end{equation}

\medskip 
satisfies the parabolic equation

\medskip 

\begin{equation}\label{eq:momentum}
\begin{split}
   \partial_t Q & = \partial_x(g'(S) \partial_x Q) + \partial_x (\bs{v}_SQ +  r(1-r)S |\partial_x(U_1 - U_2)|^2) \\[5pt]
           & - \left(\partial_{xx}U_2+ r\partial_{xx}(U_1-U_2)\right)Q - r(1-r)S \partial_x(U_1-U_2)\partial_{xx}(U_1-U_2).
\end{split}
\end{equation}

\medskip 

Subsequently, by proving that the coefficients of Equation \eqref{eq:momentum} are uniformly bounded, and by leveraging the divergence form parabolic theory of \cite{Ladyzhenskaya} and \cite{DongKim11}, we establish the boundedness and first order Sobolev regularity of $Q$ on the super-level sets of $S$ which, understood through Equality \eqref{eq:momintro}, yields the estimate

\medskip 

\begin{equation*}
(S-\el)_{+}\in W^{1,\infty}((t_0,+\infty)\times \Omega)\cap W^{1,p}((t_0,t_1)\times\Omega))
\end{equation*}

\medskip 

for every $t_0, \el > 0$ and $p\in [1, +\infty)$.

\medskip 

Hence, equipped with our one-sided Lipschitz theory for $\rho_1,\rho_2$, and the space-time Sobolev regularity of their sum, we obtain a second order regularity for the aggregate density.
In particular, in rearranging Equation \eqref{eq:sum} to isolate the second spatial derivative of $S$ and using Inequality \eqref{eq:oleinik2.5}, one finds that $S$ admits an integral semi-convexity, on the set where the two drifts differ, on each of its super level sets. 

\medskip 

\begin{remark}
Since we would like to consider both the fast and slow regimes of diffusion, the above Sobolev estimates are localised to the strict positivity sets of $S$. 
In particular, when $g(S) = S^\alpha$ and $\alpha > 1$, the function $g'(S)$ -- which is the principal coefficient in Equation \eqref{eq:momentum} -- can vanish as $S \to 0$.
Moreover, at such points, the equation may lose its parabolicity.
To counteract this degeneracy, we prove that the aggregate density is globally H\"older continuous for any choice of $\alpha \in (0,+\infty)$. 
Then, the parabolic estimates established in \cite{Ladyzhenskaya} and \cite{DongKim11} can be localised to the set on which $g'(S)$ is uniformly bounded from above and below. 

\medskip 

More specifically, for $\alpha \in (0,1]$, the density $S$ becomes strictly positive and globally bounded instantaneously after the initial time and hence the desired uniform parabolicity holds globally on $(0,+\infty)\times\Omega$: the estimates do not need to be localised. On the other hand, when $\alpha > 1$, we must localise our analysis to the super level sets $\{S > k\}$ in order to account for the degeneracy of the diffusion as $S\to 0$.

\end{remark}

\subsection*{Related Models}
Strikingly, the choice of pressure law in System \eqref{eq:formalintro} did not appear anywhere in Equation \eqref{intro:burgers}, whose structure instead depends on the disparity of the drifts, except implicitly through the flow map X. 
On the other hand, the non-linear mobility in Equation \eqref{intro:burgers} displays that any segregated solution of System \eqref{eq:formalintro} satisfies $\partial_tu \equiv 0$: segregation is preserved along the flow. 
This invariance under the choice of a common pressure suggests that the dual existence of segregated solutions and vanishing viscosity solutions may not strictly be limited to the model we study here. 
Rather, that an analogous approach might be applied more generally amongst systems whose dynamics are principally governed by a common pressure coupled with disparate drifts. 

\medskip 

For instance, we expect that the analysis carried out in this manuscript may similarly be adapted to the setting where the fixed potentials $U_i$ are replaced with interaction kernels whose presence describes the dynamics induced by inter/intra-species attraction and repulsion, a setting for which the structure of one-dimensional steady states was investigated in \cite{BurgerDifrancesco18,CarrilloHuang-18}. 
It is also interesting to consider whether a similar analysis may be applied to the fourth order system which describes the limiting dynamics of System \eqref{eq:formalintro} when
the advection is induced by short-range interactions \cite{FalcoBakerCarrillo24,carilloespositofalcojimenez24}.

\paragraph{A Note on Recent Results:} 
Shortly before the submission of the present manuscript, I was made aware of the work \cite{makidamurakawa2026} in which the authors present a proof on the existence of weak solutions to System \eqref{eq:formalintro} in arbitrary spatial dimensions, a problem which has been open for quite some time.
In \cite{makidamurakawa2026}, a weak existence is proven by establishing the strong compactness of the pressure gradient along a given family of viscous approximations. 
Notably, this is done without any stronger regularity estimates on the densities or the pressure gradient, rather, building upon the compensated compactness approach developed in \cite{Skrzeczkowski2026crossdiffusion}. 

\medskip 

In notable relation to the present work, the method developed in \cite{makidamurakawa2026} establishes that, for a large class of non-linearities $\phi$, functions of the form $S\phi(r)$ (where $S$ is the aggregate density and $r$ is the ratio between $\rho_1$ and $S$) satisfy a balance law. 
This balance law structure is then deftly utilised to control the oscillations of the pressure gradient as the viscosity vanishes, and thereby conclude its strong compactness in the inviscid limit. 
Remarkably, the structure of these balance laws appears to complement the Lagrangian-hyperbolic structure we present here, further suggesting that the ratio variable possesses an entropy structure.

\addcontentsline{toc}{subsection}{Acknowledgements} 
\paragraph{Acknowledgements:}The author would like to thank Filippo Santambrogio for thought provoking discussions and feedback, thank Alpár R. Mészáros for several helpful suggestions and reference to recent work, and was supported by the European Union via the ERC AdG 101054420 EYAWKAJKOS project.
Part of this manuscript was completed during the IMPAN Simons Semester: "Beyond hydrodynamic equations" and the author also wishes to thank Jakub Skrzeczkowski for the kind invitation and to acknowledge the partial support of the Simons Foundation grant (award no. SFI-MPS-T-Institutes-00010825) and State Treasury funds as part of a task commissioned by the Minister of Science and Higher Education under the project "Organization of the Simons Semesters at the Banach Center - New Energies in 2026-2028" (agreement no. MNiSW/2025/DAP/491).

\paragraph{Statement on the use of AI Tools:} 
In developing this manuscript, the author used the Anthropic, Claude models: Sonnet 5.0 \& 5.5 and Opus 4.8 \& 5.0 to discuss the structure of Equation \eqref{intro:burgers} and to assess and understand relevant state of the art theories on parabolic regularity and scalar conservation laws. 
The author also used these models to search for bibliographic references regarding results which are well-known or commonly attributed to `folklore' (for instance, the Envelope Theorem, Chebyshev's Inequality and the parabolic chain rule). 
The reliability of such references has been independently verified by the author.
Aside from these uses, the content of this manuscript, which includes the mathematical ideas, the results and their proofs, is the author's original work.
Furthermore, the manuscript was written, edited and proof-read without AI assistance and the author admits full responsibility for the content of this paper.

\newpage

\section{Main Results}

\subsubsection*{Standing Hypotheses}
In the sequel, $\Om$ denotes the bounded open interval $\Om\coloneqq (0,L)$ with $L > 0$ and we assume 

\bigskip 

\begin{enumerate}[label=$\arabic*.$, ref = $\arabic*$]
    \item A pressure law: $f\co (0,+\infty)\to\R$ and $\alpha > 0$ such that 
    \[ 
    f = f_\alpha(s) \coloneqq
    \begin{cases}
        s\log(s) - s \text{ if } s=1, \\[5pt]
        \frac{1}{\alpha-1} s^\alpha \text{ otherwise.}
    \end{cases}
    \]
      \label{H2}
    \item Drift potentials: $U_i \in C_0^1(\Omega)\cap C^{2,1}(\overline{\Omega})$ which satisfy 
    \[
    \|U_i\|_{C^{2,1}(\overline{\Omega})} < \beta 
    \]
    for some $\beta > 0$. \label{H3}
    \vspace{.5em}
    \item Initial data: $\rho_{1,0},\rho_{2,0}\in \sP(\Omega)$ with $\gamma > E[\rho_{1,0},\rho_{2,0}]$ for some $\gamma >0 $ (see Definition \ref{energy}). \label{H1}
\end{enumerate}

\bigskip 

We refer to the above three assumptions as our \emph{standing hypotheses}.

\medskip 

\begin{remark}~
    \begin{itemize}
        \item 
        The pressure is chosen as a power law to provide a clear exposition over the fast, linear and slow regimes of diffusion. 
        For more general pressures laws in the fast diffusive regime, details concerning a weak existence theory are given in \cite{MeszarosParker26}.
        \item Since the densities are driven by a common pressure, it is not clear that a solution exists for arbitrary smooth  potentials. 
        In particular, the no-flux conditions suggest that the two potentials must be compatible with one-another at the boundary.
        By enforcing that $U_i \in C_0^1(\Omega)$, the drifts vanish on $\partial\Omega$ and the no-flux condition reduces to $\rho_i\partial_xf'(S) = 0$ on $(0,T)\times \partial\Omega$. 
        This ensures that the boundary condition can always be satisfied in a suitable weak sense.
    \end{itemize}
\end{remark}

\subsubsection*{Notion of Solution}

Given data satisfying our standing hypotheses:

\medskip 

\begin{itemize}
\item $g \in C(0,+\infty)$ denotes the function
\begin{equation}\label{eq:gfunction}
g(s) \coloneqq g_{\alpha}(s)\coloneqq \int_0^s rf''(r) \diff r = s^\alpha
\end{equation}
    \item For $(\rho_1,\rho_2) \in L^1(\Om)\times L^1(\Om)$, the variables $S,r, \Theta$ always denote
\begin{itemize}
    \item the aggregate density: $S\coloneqq \rho_1 +\rho_2$,
    \item the ratio: $r \coloneqq \rho_1/S$,
    \item the velocity disparity: $\Theta \coloneqq \partial_x (U_1-U_2)$.
\end{itemize}
\end{itemize}

\medskip 

\begin{definition}\label{defn:weak}
In our current setting, System \eqref{eq:formalintro} reads
\begin{equation}\label{eq:classicform}
\begin{cases}
        \partial_t \rho_i = \partial_x\left( \rho_i \partial_x\left( f'(S) + U_i \right) \right) & \text{ in } (0,+\infty) \times \Omega, \\[3pt]
        \rho_i \partial_xf'(S) = 0 & \text{ on } (0,+\infty) \times \partial\Omega, \\[3pt]
        \rho_i(0,\cdot) = \rho_{i,0}(\cdot) & \text{ on } \Omega,
\end{cases}
\quad \text{ for } i \in \{1, 2\}.
\end{equation}
and a pair $(\rho_1,\rho_2)$ is a weak solution of System \eqref{eq:classicform} if: 
\begin{itemize}
    \item $\rho_1,\rho_2\in C_{weak^*}([0,+\infty);\sP(\Omega))$;
    \item $g\circ S \in L^1_{loc}([0,+\infty);W^{1,1}(\Omega))$;
\end{itemize} and if the following equality holds for every $\varphi \in C^\infty_c([0,+\infty)\times [0,L])$ and  $i\in \{1,2\}$.

\begin{equation}\label{eq:weakform}
       \begin{split}
   \int_{\Omega} \rho_{i,0}\varphi_0 \diff x & +  \int_0^\infty\int_{\Omega}\rho_i\partial_t\varphi \diff x \diff t \\[5pt]
   & = \int_0^\infty\int_{\Omega} \rho_i\partial_x\left(f'(S)+U_i\right)\cdot\partial_x \varphi\diff x \diff t.
\end{split}
\end{equation}
\end{definition}

\subsection{Results}
For data which satisfies our standing hypotheses, System \eqref{eq:classicform} admits the following results which concern the existence, regularity and non-uniqueness of solutions.

\begin{thm}\label{thm1}
    There exists a weak solution of System \eqref{eq:classicform} in the sense of Definition \ref{defn:weak}. 
    This solution is obtained as the inviscid limit of a viscous approximation.
\end{thm}

\bigskip

\begin{thm}\label{thm2}
Let $(\rho_1,\rho_2)$ denote the solution from Theorem \ref{thm1}.
Then, for each $\el > 0$ and $t_0 > 0$, there exists $K > 0$ such that

\begin{align}
 [\partial_x(U_1-U_2)]^3\partial_x (\rho_{1,t}-\el)_{+}  \leq K\left(1+\frac{1}{t-t_0}\right) \ \mathrm{for} \ t  \in (t_0,+\infty).\label{eq:Oleinik3}
\end{align}

\begin{enumerate}[label=--]
    \item The size of $K$ depends only on $\alpha,\beta,\gamma, L, \el$ and $t_0$. 
    \item Inequality \eqref{eq:Oleinik3} holds analogously for $\rho_2$ by replacing $\leq$ with $\geq$. 
    \item If $\alpha\geq 1$ and $S_0 \in W^{1,\infty}(\Omega)$ then there exists $K > 0$ such that Inequality \eqref{eq:Oleinik3} holds for $t_0 = 0$.
\end{enumerate}

\medskip 

As a consequence of this one-sided estimate, $(\rho_1,\rho_2)$ admits the regularity 

\begin{align}
     [\partial_x(U_1-U_2)]^3 (\rho_i-\el)_{+} \in C_{weak*}(t_0,+\infty;\BV(\Omega)) \quad \mathrm{ for } \quad  i \in \{1,2\}.\label{eq:rhobound}
\end{align}

\end{thm}

\bigskip 

\begin{thm}\label{thm3}
Let $(\rho_1,\rho_2)$ denote the solution from Theorem \ref{thm1}.
Then, for every $ t_1 > t_0 > 0$, $\el > 0$ and $p\in [1,+\infty)$ the aggregate density $S$ admits the regularity 

\begin{align}\label{Holderlimit}
    S \in C^{0,\eta}((t_0, +\infty)\times\Omega) \quad \mathrm{ for \quad some } \quad \eta \in (0,1],
\end{align}

\begin{align}\label{SobolevLimit}
    \left(S-\el\right)_{+} \in L^\infty((t_0, +\infty);W^{1,\infty}(\Omega)) \cap W^{1,p}((t_0,t_1)\times\Omega).
\end{align}

\end{thm}

\medskip

\begin{corollary}\label{cor:nonunique}
    Let $(\bar{\rho}_1,\bar{\rho}_2)$ denote a weak solution of System \eqref{eq:classicform} equipped with our standing hypotheses and suppose that there exists an open set $A\subset(0,+\infty)$, satisfying $\mathscr{L}^1(A)> 0$, along with a curve $t\mapsto \zeta(t)$, a map $t\mapsto \hat{c}(t) > 0  $, and a constant $\el >0 $ for which the equality

    \medskip 
    
    \[
    \partial_x(\bar{\rho}_{1,t}-\el)_{+}= \hat{c}(t) \delta_{\zeta(t)}
    \]

    \medskip 
    
    is satisfied in the sense of distributions on $A$. 
    Further, suppose that 

    \medskip 
    
    \[
    \partial_x(U_1-U_2)(\zeta(t)) > 0 
    \]

    \medskip 
    
    for each $t \in A$.
    In this setting, $(\bar{\rho}_1,\bar{\rho}_2)$ is not the unique solution of System \eqref{eq:classicform} since it does not satisfy Inequality \eqref{eq:Oleinik3}. 
    Moreover, there exists at least one other weak solution which does satisfy Inequality \eqref{eq:Oleinik3}.
\end{corollary}

\bigskip 

\begin{remark}~
\vspace{.5em}
\begin{itemize}     
    \item In Theorem \ref{thm2}, the restriction to super-level sets is made to account for the degeneracy of the diffusion and the flux as $S\to 0$. 
    On the other hand, in the setting $\alpha \in (0,1]$, solutions are strictly positive after the initial time and so the statement also holds without this restriction.
    \item In the case $\alpha =1$, one can use explicit estimates for the heat kernel to estimate the $L^\infty_x$ norm of the momentum.
    Hence, in this setting, one may verify that the Lipschitz constant of $S$ decays like $1/t$.
    Moreover, since the constant $K$ in Theorem \ref{thm2} depends quadratically on the Lipschitz constant of $S$, we expect that $K$ can be chosen independently of $t_0$ if the decay rate in Inequality \eqref{eq:Oleinik3} is chosen like $1/t^3$.
    \item Corollary \ref{cor:nonunique} does not explicitly construct the pair $(\bar{\rho}_1,\bar{\rho}_2)$, however, such solutions readily exist within the literature, particularly for segregated inital data.
    Indeed, segregated solutions which satisfy the assumptions of our corollary are the main construction of \cite{santambrogioschulz2026segregated}. 
    Alternatively, given a partition of the domain $[0,L]$, one may explicitly construct a segregated steady state of System \eqref{eq:classicform} which satisfies the assumptions of Corollary \ref{cor:nonunique} as was done in \cite{elbarparker26}.
    Furthermore, the same non-uniqueness holds if $\partial_x(\bar{\rho}_1-\el)_{+}$ coincides with a negative Dirac measure and  $\partial_x(U_1-U_2) <0 $. 
\end{itemize}

\end{remark}

\vspace{3em}

\subsection{Notation \& Preliminaries}
{\renewcommand{\arraystretch}{1.5}
 \begin{longtable}{l  l }
    $\N$ & The natural numbers: $\{0,1,2,\cdots\}$;\\
    $C^\infty_c(X)$ & Smooth compactly supported functions;\\
    $C^{k}(X), C^{k,\eta}(X)$ & $k$-times continuously differentiable functions, $k\in \N$;\\
    & resp. with uniformly $\eta$-H\"older continuous derivatives, $\eta \in (0,1]$;\\
    $C^{k}_0(X), C^{k,\eta}_0(X)$ &  the closure of $C^\infty_c(X)$ with respect to $C^{k}(X)$ (resp. $C^{k,\eta}(X)$), $k\in \N, \eta \in (0,1)$ ;\\
    $C_{weak}(X;Y), C_{weak*}(X;Y)$ & Functions valued continuously with respect to the weak (resp. weak*) topology on $Y$;\\
    $\mathcal{D}'(X)$ & Distributions in duality with $C^\infty_c(X)$;\\
    $L^p(X)$ & Lebesgue $p$-integrable real valued functions, $p \in [1,+\infty]$; \\
    $L^p(X;Y)$ & Lebesgue $p$-integrable functions valued in $Y$;\\ 
    $W^{s,p}(X)$ & Functions with $p$-integrable distributional derivatives: up to order $s$, if $s \in \N$;
    \\ & Otherwise, if $s \notin \N$, then we refer to the Slobodeckij-- Sobolev space;\\
    $W^{s,p}_0(X)$ & The closure of $C_c^\infty(X)$ with respect to $W^{s,p}(X)$, $p \in [1,+\infty)$;  \\
    $W^{-k,p}(X), W^{-k,p}_0(X)$ & The dual of $W^{k,q}_0(X)$ (resp. $W^{k,q}(X))$, $k \in \N$, $q = p/(p-1) \in [1,+\infty)$;\\
    $W^{-1,1}(X)$ & The pre-dual of $W^{1,\infty}_0(X)$;\\
    $\mathscr{M}(X), \mathscr{M}_{+}(X),\sP(X)$ & Signed finite, (resp. non-negative finite) Radon measures, probability measures;\\
    $\BV(X)$ & Integrable functions of bounded variation; \\
    $\|\cdot\|_{\mathcal{X}}$ & The norm in the topology induced by the space $\mathcal{X}$; \\
    $\mathscr{L}^n(X)$&  The $n$-dimensional Lebesgue measure of $X$; \\
    $\one_X$&  The indicator function of the set $X$;\\
    $X\hookrightarrow Y, \ X \Subset Y$ &  $X$ continuously (resp. compactly) embeds into $Y$.
    
  \end{longtable}}

  \vspace{1.5em}

Formally, System \eqref{eq:formalintro} can be viewed as a gradient flow on the space $\sP(\Omega)\times\sP(\Om)$ when equipped with the canonical product topology induced by the $L^2$-Kantorovich--Rubinstein metric.
For this gradient flow, the associated energy functional can be defined as follows.

\begin{definition}\label{energy}
Given $\rho_1,\rho_2 \in \sP(\Om)$, denote the Lebesgue decomposition of their sum by $\rho_1 +\rho_2 =  S_L + S_c$ so that $\mathscr{L}^1(\Om) \gg S_L $ and $\mathscr{L}^1(\Om) \perp S_c $.
 Then, for a given $\alpha > 0$, the function $E\co \sP(\Om)\times \sP(\Om)\to \R \cup \{+\infty\}$ is defined by

 \medskip 
 
\begin{align*}
    E[\rho_1,\rho_2]\coloneqq  \int_{\Omega} \left(f_\alpha(S_L)  + U_1 \rho_1 + U_2 \rho _2 \right) & \diff x + L_\alpha(\rho_1 + \rho_2) , \\[5pt]
    & \text{ where } \quad 
    L_\alpha(S) \coloneqq \begin{cases}
        + \infty \text{ if } \alpha \geq 1 \text{ and } \mathscr{L}^1(\Om) \not\gg S ;\\[5pt]
        0, \text{ otherwise. }
    \end{cases}
\end{align*}

\end{definition}

\bigskip 
  
Throughout this work, we use the convention that capital constants $C_i$ are global and, in general, defined in the statement of a result. 
On the other hand, lower case constants $c_i$ are usually defined in a local sense, within each proof, and may have varying values and dependencies from one theorem to the next.

\medskip

In addition, throughout the analysis in this manuscript, we frequently study the behaviour of certain functions restricted to the super-level sets of another function. 
For the sake of such analysis,  we make the following definition. 

\medskip 

\begin{definition}\label{defn:levelsets}
Given $\varphi \co (0,+\infty)\times\Omega \to \R$ and $\el\in \R $, let $\{\varphi > \el \}$ denote the set

\[
\{\varphi > \el \} \coloneqq \left\{(t,x)\in (0,+\infty)\times\Omega \ \bigg| \ \varphi (t,x) > \el \right\}.
\]

\medskip 

When $\varphi$ is a measurable function, the set $\{\varphi > \el \}$ is measurable and hence it is meaningful to consider $L^p$ spaces defined over the set $\{\varphi > \el \}$.
Further, where $\varphi$ is continuous, the set $\{\varphi > \el \}$ is necessarily open and hence it is meaningful to consider distributions and Sobolev functions defined over $\{\varphi > \el \}$.

\medskip 

We consider analogous definitions in the case that the strict inequality $>$ is replaced with either $< \ $, a non-strict inequality, or an equality.

\end{definition}
\subsubsection*{A Smooth Approximation}
The rigorous derivation of our estimates necessitates a smooth approximation of System \eqref{eq:classicform} for which the well-posedness theory stands on surer footing.
For this purpose, the following System, which we refer to as the \emph{viscous approximation}, is utilised.

\medskip 

For $\e\in(0,1]$, consider the no-flux boundary value problem
\begin{equation}\label{eq:ecdid}
\begin{cases}
\partial_t\rho_{i,\e} = \e\,\partial_{xx}\rho_{i,\e} + \partial_x\big(\rho_{i,\e}\partial_x(f'({S}_\e)+U_i)\big) & \text{in }(0,+\infty)\times\Om,\\
0 = \e\,\partial_x\rho_{i,\e} + \rho_{i,\e}\partial_xf'({S}_\e) & \text{on }(0,+\infty)\times\partial\Om,\\
\rho_{i,\e}(0,\cdot) = \rho_{i,\e,0}(\cdot)  & \text{on } \Om.
\end{cases}
\end{equation}
The viscous approximation is always considered to be equipped with smooth and strictly positive initial data: $\rho_{1,\e,0}, \rho_{2,\e,0}\in \sP(\Omega)$ and smooth potentials $U_{i,\e}$ which satisfy our standing assumptions. 
For such data, the well-posedness of strictly positive classical solutions for System \eqref{eq:ecdid} was proven in~\cite[Appendix A]{MeszarosParker26}. 

%======================================================================
\section{Parabolic Estimates}
%======================================================================
In this section, we consider a solution of the viscous approximation and derive estimates for the aggregate density which hold independently of the viscosity parameter $\e$, which is assumed to always belong to $(0,1]$.
These estimates are proven by exploiting the parabolic structure of the equations satisfied by the sum and momentum. 
We do not use a subscript $\e$ where reference to the viscous system is clear.

\begin{thm}\label{apriori}
The following estimates hold for any $t_0 > 0$ and any solution of System \eqref{eq:ecdid} equipped with our standing assumptions. 
\begin{enumerate}
    \item
    There exists $C_1 > 0$ such that
   \[
   \| S\|_{L^\infty((t_0, +\infty)\times \Omega)} < C_1.
   \]
    \item 
   If $\alpha \in (0,1]$, there exists $C_2 > 0$ such that
    \[
   C_2 <\inf_{(t,x) \in (t_0,+\infty) \times\Omega}S(t,x).
   \]
   \item 
   There exists $C_{3} > 0$ and $ \eta\in (0,1)$ such that
    \[
    \|S\|_{C^{0,\eta}((t_0,+\infty)\times\Omega)} < C_{3}.
    \] 
    \end{enumerate}
  \begin{enumerate}[label =--]
    \item The sizes of $C_1,C_2,C_3$ and $\eta$ depend only on $t_0,\alpha,\beta,\gamma$ and $L$.
    \end{enumerate}

  \bigskip 
  
    Further, if $\alpha \geq 1$, then: 
    \begin{itemize}
        \item If $S_0 \in L^\infty(\Om)$ then there exists $C_1 > 0$ such that 1. holds independently of $t_0$.
        \item 
        If $S_0 \in C^{0,\varsigma}(\Om)$ for $\varsigma\in (0,1]$ then there exists $C_3 > 0$ and $\eta \in (0,1)$ such that 3. holds independently of $t_0$. 
    \end{itemize} 
    \end{thm}

    \bigskip 
    
    \begin{thm}\label{apriori2}
    The following estimates hold for any $t_1 > t_0 > 0$, $\el > 0$, $p\in (1,+\infty)$, and any solution of System \eqref{eq:ecdid} equipped with our standing assumptions. 
    \begin{enumerate}
    \item  
    There exists $C_4 > 0$ such that 
      \[
    \|(S-\el)_{+}\|_{L^\infty(t_0,+\infty;W^{1,\infty}(\Omega))} < C_{4}.
    \] 
    \item 
     There exists $C_5 > 0$ such that 
    \[
    \|(S-\el)_{+}\|_{W^{1,p}((t_0,t_1)\times\Omega)} < C_{5}.
    \] 
     \end{enumerate}
    \begin{enumerate}[label =--]
        \item   The size of $C_4$ depends only on $t_0, \alpha,\beta,\gamma, L$ and $\el$ whilst $C_5$ further depends on $|t_1-t_0|$ and $p$. 
    \end{enumerate}
    \bigskip 
    Further, if $\alpha \geq 1$ and there exists $\bar{c} > 0$ such that 
    \[
    \| S_0\|_{W^{1,\infty}(\Omega)}, \quad \sqrt{\e} \left\|r_0\right\|_{W^{1,\infty}(\Om)} \leq \bar{c},
    \]
    then there exists $C_4$ such that Estimate 1. holds independently of $t_0$, instead depending on $\bar{c}$.
\end{thm}

\bigskip 

\begin{remark}\label{remark:locality}~
\begin{itemize}
    \item 
        For $\alpha \geq 1$, Theorems \ref{apriori} and \ref{apriori2} show that the a priori estimates hold up to the initial time for suitable initial data.
        Similar estimates are expected in the regime $\alpha < 1$, however, it appears that the global boundedness and continuity of properties of advection-fast-diffusion equations are less established in the literature.

       \item Consider a solution of System \eqref{eq:ecdid} with initial data $\rho_{1,0,\e},\rho_{2,0,\e}$. 
       To preserve the integrity of the a priori estimates uniformly with respect to the viscosity we denote the free energy $E_\e \co \sP(\Omega)\times\sP(\Om) \to \R \cup \{+\infty\}$ by
      
       \medskip 
       
       \[
       E_\e[\rho_{1},\rho_{2}] \coloneqq E[\rho_{1},\rho_{2}] + \e \int_\Om \rho_{1}\log(\rho_{1}) + \rho_{2}\log(\rho_{2}) \diff x,
       \]

       \medskip 
       
       and assume that $E_\e[\rho_{1,\e,0},\rho_{2,\e,0}] $ is bounded by the same $\gamma$ as fixed in the standing hypotheses.
       This is always possible since the initial data can be approximated by a smooth sequence of densities, for which the entropy is finite.
\end{itemize}
\end{remark}

\medskip 

\subsection{Density}

Given a solution of System \eqref{eq:ecdid}, the aggregate density satisfies

\medskip 

\begin{equation}\label{eq:sumeps}
\begin{split}
\partial_t S = \partial_{xx}(\e S & + S^\alpha) + \partial_x(S\bs{v}_S), \\[5pt]
 \bs{v}_S & \coloneqq r\partial_xU_1 + (1-r)\partial_xU_2.
\end{split}
\end{equation}

\medskip 

and is equipped with the no-flux condition $\partial_x (\e S + S^\alpha) = 0$ on $(0,+\infty) \times \partial\Omega$.

\bigskip 

Here, we prove each point of Theorem \ref{apriori}.
To do so, we first derive the energy dissipation estimate which arises from the gradient flow structure.

\bigskip 

\begin{proposition}\label{propn:edi}
Given a solution of System \eqref{eq:ecdid} which satisfies our standing assumptions, there exists $C_0$ such that 
\begin{equation}\label{eq:edi}
\sum_{i=1}^2\int_0^{+\infty}\int_\Omega \left|\e\partial_x\log(\rho_i)+\partial_xf'(S)+\partial_x U_i\right|^2\rho_i \diff x \diff t  \leq C_0.
\end{equation}
The size of $C_0$ depends only on $\beta,\gamma$ and $L$.
\end{proposition}

\bigskip 

\begin{proof}
Fix $T > 0$ and consider the dissipation of $E_\e$ integrated between $0$ and $T$.
\medskip 
\[
- \frac{d}{dt}\int_0^T E_\e[\rho_{1,t},\rho_{2,t}] \diff t= E_\e[\rho_{1,0},\rho_{2,0}] - E_\e[\rho_{1,T},\rho_{2,T}] \leq \gamma - \inf E_\e.
\]
For $\e\in (0,1]$, the quantity $\inf E_\e$ (where the $\inf$ is taken over $\sP(\Om)\times\sP(\Om)$) is bounded uniformly from below by a constant whose size depends only on $\beta$ and $L$.
In particular, the dependence of $\inf E_\e$ on $\beta$ arises from the potential energy term whilst the dependence on $L$ arises from the negative values which may be taken by the internal energy in the regime $\alpha \leq 1$.

\medskip 

Consequently, the right hand side of the above inequality is bounded uniformly from above, depending only on $\beta, \gamma$ and $L$.
We now calculate the dissipation.

\medskip 

Using the definition of $E$, it follows that 
\begin{align*}
   - \frac{d}{dt}\int_0^T E_\e[\rho_{1,t},\rho_{2,t}] \diff t= - \sum_{i=1}^2\int_0^T\int_\Omega \left(\e\log(\rho_i)+f'(S)+U_i\right)\partial_t\rho_i \diff x \diff t .
\end{align*}
Then, using System \eqref{eq:ecdid} to substitute for $\partial_t\rho_i$ and integrating by parts, it follows that 
\begin{align*}
   - \frac{d}{dt}\int_0^T E_\e[\rho_{1,t},\rho_{2,t}] \diff t =  \sum_{i=1}^2\int_0^T\int_\Omega \left|\e\partial_x\log(\rho_i)+\partial_xf'(S)+\partial_x U_i\right|^2\rho_i \diff x \diff t .
\end{align*}
We thus conclude that 
\[
\sum_{i=1}^2\int_0^T\int_\Omega \left|\e\partial_x\log(\rho_i)+\partial_xf'(S)+\partial_x U_i\right|^2\rho_i  \diff x \diff t \leq \gamma -\inf E_\e.
\]
The above inequality holds uniformly respect to $T$ and so taking $T\to +\infty$ yields the desired estimate.
\end{proof}

\subsubsection*{An Upper Bound}
\begin{proof}[Proof of Theorem \ref{apriori}: Point 1.]
    Given bounded initial data, in the setting of the whole space and assuming a finite time horizon, the uniform boundedness of $S$ is proven in \cite[Proposition 3.1]{Skrzeczkowski2026crossdiffusion} where the validity of the estimation only further depends on the choice of pressure law, the time horizon, and the Lipschitz regularity of the potentials.
    Hence, using our current notation, the size of the $L^\infty_{t,x}$ estimate for $S$ derived in \cite[Proposition 3.1]{Skrzeczkowski2026crossdiffusion} depends only on $\alpha, \beta$, the $L^\infty_x$ norm of the initial density, and the time horizon, denoted $T$.

    \bigskip 
    
    To prove the aforementioned bound, an energy dissipation inequality first establishes an $L^\infty(0,T;L^p(\R))$ bound for each $p \in [1,+\infty)$.
    Then, having appropriately tracked the dependence of these bounds with respect to the parameter $p$, the estimate is shown to persist as $p \to +\infty$ by applying a Moser--Alikakos iteration (cf.\cite{alikakosmoser}). 
    We assert that the same result holds in the present setting by applying the same method on a bounded domain. 
    In particular, the no-flux boundary condition facilitates the derivation of the same family of energy dissipation inequalities by which an analogous $L^\infty(0,T;L^p(\R))$ may be established for each $p \in (1,+\infty)$. 
    For instance, in the regime $\alpha \in (0,1]$, these estimates were obtained on a bounded domain in \cite[Theorem 4.2]{MeszarosParker26}. 

    \bigskip 
    
    In light of the above considerations, it follows that, for each $t_1 > t_0 > 0$, there exists $c_1 > 0$, whose size depends only on $\|S_{t_0}\|_{L^\infty(\Omega)}, |t_1-t_0|, \alpha$ and $\beta$, such that 
    \begin{equation}   \label{eq:inftydelta}
    \|S\|_{L^\infty((t_0,t_1)\times \Omega)} < c_1.
    \end{equation}
    In particular, the point-wise quantity $\|S_{t_0}\|_{L^\infty(\Omega)}$ is meaningful for every $t_0 > 0$ since solutions of System \eqref{eq:ecdid} are smooth.

    \bigskip 
    
    To conclude the proof, it is left to show that the above constant $c_1$ can be chosen independently of $|t_1-t_0|$ and that $c_1$ can be chosen to depend on $t_0$ instead of $\|S_{t_0}\|_{L^\infty(\Omega)}$ in the case $t_0 \neq 0$.

    \bigskip 
    
   To begin, for each $\Lambda > 0 $, let $X_\Lambda$ denote the set 
    
    \medskip 
    
    \[
    X_\Lambda \coloneqq \left\{t \geq 0 \ \bigg | \ \sum_{i=1}^2\int_{\Omega} \rho_{i,t} \left| \partial_x f'(S_t) + \e \partial_x \log(\rho_{i,t}) + \partial_x U_i \right |^2 \diff x \geq \Lambda   \right\}
    \]

    \medskip 
    
  Now, we expand and rearrange the expression for the energy dissipation as follows. 

    \medskip 
    
    \begin{alignat*}{2}
           \sum_{i=1}^2 & \int_{\Omega} \rho_{i} && \left| \partial_x f'(S) + \e \partial_x \log(\rho_{i}) + \partial_x U_i \right |^2  \diff x 
          =  \sum_{i=1}^2\int_{\Omega} \rho_{i} \left| \partial_x f'(S)\right|^2 +  \rho_{i} \left| \e\partial_x \log(\rho_{i}) + \partial_x U_i\right|^2 \diff x  \\[5pt]
            & && +  2\sum_{i=1}^2\int_{\Omega} \rho_{i} \partial_x f'(S)\cdot \partial_xU_i +\e \rho_{i}\partial_x \log(\rho_{i}) \cdot\partial_xf'(S) \diff x
            \\[5pt]
            & && \geq 2\sum_{i=1}^2 \int_{\Omega} \rho_{i} \partial_x f'(S)\cdot \partial_xU_i\diff x+ \int_{\Omega} S |\partial_x f(S)|^2 + 2\e Sf''(S)|\partial_xS|^2 \diff x
            \\[5pt]
           & && \geq  \frac{1}{2} \int_{\Omega} S\left|\partial_x f'(S)\right|^2 \diff x- 2\sum_{i=1}^2 \|\partial_x U_i\|_{L^\infty(\Omega)}^2. 
    \end{alignat*}

    \medskip 
    
   Writing the above inequality and then applying Jensen's inequality, we conclude that 

   \medskip 
   
  \begin{equation*}
  \begin{split}
      \sum_{i=1}^2& \int_{\Omega} \rho_{i} \left| \partial_x f'(S) + \e \partial_x \log(\rho_{i}) + \partial_x U_i \right |^2  \diff x + 2 \sum_{i=1}^2 \|\partial_x U_i\|_{L^\infty(\Omega)}^2 \geq \frac{1}{2} \int_{\Omega} S \left|\partial_x f'(S)\right|^2 \diff x\\[5pt]
     =  & \int_{\Omega} \frac{S}{2}\left(\frac{\alpha}{\alpha-1}\partial_x S^{\alpha-1}\right)^2 \diff x \geq \left( \frac{\alpha}{2(\alpha-1)}\int_{\Om}|S\partial_x S^{\alpha-1}| \diff x\right)^2 = \left(\frac{1}{2}\int_{\Om} \left|\partial_x S^{\alpha}\right| \diff x\right)^2.
  \end{split}
  \end{equation*}
  \medskip 
  
  Subsequently, $S$ satisfies the estimate
  
  \vspace{1em}
  
    \begin{equation*}
    2\sqrt{\Lambda} +2\sqrt{2}\sum_{i=1}^2 \|\partial_x U_i\|_{L^\infty(\Omega)} \geq \sup_{t\in [0,+\infty)\setminus X_\Lambda}\left\|\partial_x S^{\alpha}_t\right\|_{L^1(\Omega)}. 
    \end{equation*}
    
     \vspace{1em}
     
    Due to the above inequality, the one dimensional Sobolev embedding $W^{1,1}(\Omega)\hookrightarrow L^\infty(\Omega)$ shows that $S^{\alpha}$ -- and hence $S$ -- is bounded in $L^\infty( ((0,+\infty)\setminus X_\Lambda)\times \Omega)$ by a constant which depends only on $\alpha,\beta$ and $\Lambda$. 
    It is then left to appropriately fix $\Lambda$ and to show that $\|S_t\|_{L^\infty(\Omega)}$ is uniformly bounded for $t \in X_\Lambda \cap [t_0, +\infty)$. 

    \bigskip 

    Applying the Chebyshev-Markov Inequality \cite{Chebyshev1867} to $X_\Lambda$, it follows from Inequality \eqref{eq:edi} that
    
    \medskip 
    \begin{equation}\label{eq:chebyshev2}
         \mathscr{L}^1\left(X_\Lambda\right) \leq \frac{C_0}{\Lambda}.
    \end{equation}

    \medskip 
    
    Subsequently, we fix $\Lambda = \Lambda(t_0) \coloneqq 2C_0/t_0$ such that $X_\Lambda$ satisfies

    \medskip 
    
    \[
    \mathscr{L}^1(X_\Lambda) < \frac{t_0}{2}.
    \]

    \medskip 
    
    Consequently, given any $t \in X_\Lambda \cap [t_0, +\infty)$ we can find $s \in (t-t_0,t) $ which also satisfies $s \in [0,+\infty)\setminus X_\Lambda$.
    Then, due to the above argument, $\left\|S_s\right\|_{L^\infty(\Omega)}$ is bounded by a constant depending only on $\alpha, \beta$ and $\Lambda$ and the boundedness propagates to $\left\|S_t\right\|_{L^\infty(\Omega)}$ by applying Inequality \eqref{eq:inftydelta} across the interval $(s, s+ t_0)$.

    \medskip 

    To conclude, we recall that $C_0$ from Proposition \ref{propn:edi} depends only on $\beta,\gamma$ and $L$. 
    Combined with the above choice of $\Lambda$, this means that our estimate depends only on $\alpha,\beta,\gamma,t_0$ and $L$.
    \end{proof}
\subsubsection*{A Lower Bound}
\begin{proof}[Proof of Theorem \ref{apriori}: Point 2.]
Given a solution of Equation \eqref{eq:sumeps}, consider the extension of $S$ to the set $(0,+\infty)\times (-L,2L)$ which is constructed by reflecting the solution across the spatial boundaries of the domain. 
This extension, which we denote $Z$, is defined

\medskip 

\[
Z(t,x) \coloneqq \begin{cases}
    S(t,-x) &\text{ if } x \in (-L,0), \\
    S(t,x) &\text{ if } x \in [0,L], \\
    S(t,2L-x) &\text{ if } x \in (L,2L). \\
\end{cases}
\]

\medskip 

Since $\bs{v}_S = 0 $ on $\partial\Omega$, it follows from Lemma \ref{lemma:reflection} that $Z$ coincides with the unique classical solution of the system

\medskip 

 \begin{equation}\label{eq:reflected}
\begin{cases}
\partial_tZ =\partial_{xx}(\e Z + Z^\alpha) + \partial_x\big(Z\bs{w}_S\big) & \text{in }(0,+\infty)\times(-L,2L),\\
0 = \partial_{x}(\e Z + Z^\alpha) & \text{on } (0,+\infty)\times \{-L,2L\},\\
Z(0,\cdot) = Z_0(\cdot)  & \text{on } (-L,2L).
\end{cases}
\end{equation}

\medskip 

where the drift term $\bs{w}_S$ is given by

\medskip 

\[
\bs{w}_S(t,x) \coloneqq 
\left\{
\begin{alignedat}{2}
    -&\bs{v}_S(t,-x) &&\text{ if } x \in (-L,0), \\
    &\bs{v}_S(t,x) &&\text{ if } x \in [0,L], \\
    -&\bs{v}_S(t,2L-x) &&\text{ if } x \in (L,2L). 
\end{alignedat}
\right.
\]

\medskip 

Subsequently, to establish the global strict positivity of $S$ on $(t_0, +\infty) \times \Omega$ it suffices to establish the strict positivity of $Z$ on the interior of $(t_0/2, +\infty) \times (-L,2L)$.
We prove this interior positivity by means of the respective Harnack Inequalities which exist for fast and linear diffusions and which can be found in \cite[Section 5, Theorem 3]{AronsonSerrinHarnack} and \cite[26, Proposition 16.1]{DiBenedettoGianazzaVespri12} respectively.

\bigskip 

In particular, such Harnack inequalities establish that, given a set $A \Subset (0,+\infty)\times (-L,2L)$ we can find a set $B \Subset (0,+\infty)\times (-L,2L)$ and a constant $c > 0$, whose size depends only on the data of Equation \eqref{eq:sumeps} and the size of $A$, such that 

\[
\inf_{ A} Z > c\sup_{B} Z
\]

Since $Z$ is a bounded non-negative, non-zero solution, we can always find a set on which the supremum of $Z$ is strictly positive and so the Harnack inequality allows us to find corresponding set on which the infimum of $Z$ must also be strictly positive.
By iterating this argument across the domain, one may thereby conclude the interior strict positivity of $Z$. 
Moreover, since the Harnack inequality is local in nature and our system is autonomous, this positivity holds up to an infinite time horizon.

\medskip 

In the following, we detail precisely how the aforementioned Harnack Inequalities rely on the data of Equation \eqref{eq:sumeps} so that $c$ may always be chosen as a strictly positive constant.

\bigskip 

\textbf{Case 1: $\alpha =1$.} 
To apply the parabolic Harnack Inequality: \cite[Section 5, Theorem 3]{AronsonSerrinHarnack} it is sufficient that the drift term $\bs{w}_S$ is bounded in $L^\infty_{t,x}$.
Consequently, it follows that there exists $c_1 > 0$, whose size depends only on 
\[
t_0, L \text{ and }\|\bs{v}_S\|_{L^\infty((0,+\infty)\times \Omega)},
\]
such that $Z > c_1$ on $(t_0, +\infty) \times (0,L)$.

\bigskip 

\textbf{Case 2: $\alpha < 1$.} 
To apply the Harnack Inequality for fast-diffusions: \cite[26, Proposition 16.1]{DiBenedettoGianazzaVespri12} it is sufficient that the drift term $\bs{w}_S$ is bounded in $L^\infty_{t,x}$ and that the density $S$  is bounded in $L^\infty_{t,x}$ (see also \cite[Proposition 4.7]{elbarparker26}).
Consequently, it follows that there exists $c_2 > 0$, whose size depends only on 

\medskip 

\[
t_0,\alpha, L, \|\bs{v}_S\|_{L^\infty((0,+\infty)\times \Omega)} \text{ and }\|S\|_{L^\infty((t_0/2,+\infty)\times \Omega)}
\] 

\medskip 

such that such that $Z > c_2$ on $(t_0, +\infty) \times (0,L)$.

\medskip 
The drift can be bounded by a constant which depends only on $\beta$ whilst, due to Theorem \ref{apriori}, Point 1, the norm
\[
\|S\|_{L^\infty((t_0/2,+\infty)\times \Omega)}
\]
may be bounded by a constant which depends only on $t_0,\alpha,\beta,\gamma,L$. 
Hence, in both regimes of $\alpha$, we conclude that there exists $C_2$, whose size depends only on $t_0,\alpha,\beta,\gamma,L$ such that $S > C_2$ on $(t_0,+\infty)\times \Omega$.
\end{proof}
\subsubsection*{H\"older Continuity}
\begin{proof}[Proof of Theorem \ref{apriori}: Point 3.]
\textbf{Case 1: $\alpha \geq 1$.} 
In this regime, the H\"older continuity of $S$ follows from the work \cite{Black26} where the respective author develops a H\"older regularity theory for degenerate diffusion equations with a drift that can depend on time or space. 
To apply this theory, we invoke the following properties of the pressure law which are outlined on \cite[Page 4]{Black26}:

\begin{itemize}
    \item The map $s \mapsto g_\e(s) \coloneqq \e s + s^\alpha$ is convex, increasing, and vanishes at the origin.
    \item Further, $g_\e$ satisfies the inequality 
\medskip 
\[
 \alpha(\alpha-1)s^{\alpha-1} = sg_\e''(s) \leq c_1 g_\e'(s) = c_1\e +c_1 \alpha s^{\alpha-1}
\]

for the constant $c_1 = \alpha-1$. 
\end{itemize}

Subsequently, it follows from \cite[Theorem 1.9, Corollary 1.10]{Black26} that there exists $\eta \in (0,1/2]$ and $c_2 > 0$ such that 

\medskip 
    \begin{equation*}
       |S(t_1,x_1) - S(t_2,x_2)| \leq c_2 \left(|x_1 -x_2| +\sqrt{|t_1-t_2|}\right) ^{2\eta} \leq c_2   \left(L^\eta |x_1 -x_2| +|t_1-t_2|\right)^{\eta} 
    \end{equation*}

\medskip 

    for each pair $(t_1,x_1),(t_2,x_2) \in [t_0,+\infty) \times \overline{\Omega}$.

    \medskip

    In particular, the statement of these results (cf. \cite[Theorem 1.3]{Black26}) establishes that the size of $\eta$ may be taken to depend only on 
    
    \[
    \alpha, \|\bs{v}_S\|_{L^\infty((0,+\infty)\times \Omega)} \text{ and }
    \|S\|_{L^\infty((t_0/2,+\infty)\times \Omega)}
    \] 

    \medskip 
    
    whilst the size of $c_2$ may be taken to depend only on these three quantities and $t_0$.

    \bigskip

    By our assumptions, 
    \[
    \|\bs{v}_S\|_{L^\infty((0,+\infty)\times \Omega)}
    \]
    can be dominated by a constant which depends only on $\beta$. 
    Further, by Theorem \ref{apriori}: Point 1, there exists a constant $C_1$, which depends only on $t_0,\alpha,\beta,\gamma$ and $L$ such that 
    \[
    \|S\|_{L^\infty((t_0/2,+\infty)\times \Omega)} < C_1
    \] 
    and so, we conclude that the H\"older norm may be bounded by a constant $C_3 > 0$ which depends only on $t_0,\alpha,\beta,\gamma$ and $L$. 

    \medskip 
    
    Further, to deduce the claim in the setting $t_0 = 0$, recognise that $S_0 \in C^{0,\varsigma}(\Omega)$ implies $S_0 \in L^\infty(\Omega)$.
    Hence, it follows from Theorem \ref{apriori}, Point 1 that 
    \[
    \|S\|_{L^\infty((0,+\infty)\times \Omega)} < C_1
    \]
    where $C_1$ depends only on $\alpha,\beta, \gamma$ and $L$. Thus, applying \cite[Theorem 1.9, Corollary 1.10]{Black26} establishes the existence of an exponent $\eta$ for which the H\"older continuity estimate extends up to the initial time.

    \bigskip 

    \textbf{Case 2: $\alpha < 1$.} 
    In this regime, consider the reflected solution $Z$ which is defined in the proof of Theorem \ref{apriori}: Point 2.
    Then, it follows from Theorem \ref{apriori} Points 1 \& 2 that there exist $C_1,C_2 >0$, which depend only on $t_0,\alpha,\beta,\gamma$ and $L$, such that 
    \[
    C_2 < Z < C_1 \text{ on } (t_0,+\infty)\times (-L,2L).
    \]
    Further, $Z$ satisfies the equation:

    \medskip 
    
    \begin{align*}
    \partial_t Z = \partial_{xx}((\e + A)Z) & + \partial_x(Z\bs{w}_S), \\
    & \quad \text{with} \quad A = Z^{\alpha-1}.
    \end{align*}

    \medskip 
    
    Since $A$ is uniformly bounded from above and below on $(t_0,+\infty)\times (-L,2L)$, the above equation for $Z$ is uniformly parabolic with bounded coefficients. 
    Thus, given $\Omega' \Subset (-L,2L)$, it follows from \cite[Chapter III, Theorem 10.1]{Ladyzhenskaya} that there exists $\eta \in (0,1/2]$ and $c_3 > 0$ such that

\medskip 
    \begin{equation*}
       |Z(t_1,x_1) - Z(t_2,x_2)| \leq c_3 \left(|x_1 -x_2| +\sqrt{|t_1-t_2|}\right) ^{2\eta} \leq c_3   \left(L^\eta |x_1 -x_2| +|t_1-t_2|\right)^{\eta} 
    \end{equation*}

\medskip 

    for each pair $(t_1,x_1),(t_2,x_2) \in [t_0,+\infty) \times \Omega'$.
    In particular, the statement of \cite[Chapter III, Theorem 10.1]{Ladyzhenskaya} establishes that the size of $\eta,c_3$ may be taken to depend only on $ C_1, C_2, L$ and $t_0$ along with
    
    \begin{align*}
    \|\bs{v}_S\|_{L^\infty((0,+\infty)\times \Omega')} \text{ and } \dist(\{-L,2L\},\partial\Omega').  
    \end{align*} 

    \medskip 
    
   Hence, by choosing $\Omega' = \Omega$, we conclude that
    \[
        \|S\|_{C^{0,\eta}((t_0,+\infty)\times \Omega)} = \|Z\|_{C^{0,\eta}((t_0,+\infty)\times \Omega)} < c_1.
    \]

    \medskip 
    
   Moreover, since the norm 
   \[
    \|\bs{v}_S\|_{L^\infty((0,+\infty)\times \Omega)}
   \]
   may be controlled by a constant depending only on $\beta$, and since $C_1,C_2 > 0$ depend only on $t_0,L, \alpha,\beta$ and $\gamma$, we conclude the claim.
\end{proof}

\begin{remark}
    Within the referenced works: \cite[Theorem 1.3]{Black26} and \cite[Chapter III, Theorem 10.1]{Ladyzhenskaya}, the statements of H\"older continuity are only provided up to a finite time horizon $T$.
    However, in each instance, the dependence of the H\"older norm estimate on $T$ is only implicit through its dependence on 
    
    \[
    \|S\|_{L^\infty((t_0/2,T)\times \Omega)}.
    \]

    \medskip 
    
    Moreover, since it was established in Theorem \ref{apriori}: Point 1, that $\|S\|_{L^\infty((t_0/2,+\infty)\times \Omega)}$ is uniformly bounded, the aforementioned estimates hold uniformly in the limit as $T\to+\infty$.
\end{remark}

\bigskip

\subsection{Momentum}\label{subsec2.2}
Here, we prove each point of Theorem \ref{apriori2}.
As outlined in the introductory exposition, these estimates arise by studying the equation satisfied by the momentum, which we denote $Q$.
To study the equation satisfied by the momentum of the viscous approximation, we first let $g_\e\co [0,+\infty] \to \R$ denote the non-linearity
   \[
   g_\e(s) \coloneqq \int_{0}^s \e + sf''(r) \diff r = \e s + s^\alpha.
   \]
Subsequently, given a solution of System \eqref{eq:ecdid}, we define
\[
Q_t \coloneqq \partial_x g_\e(S_t) + \sum_{i=1}^2 \rho_{i,t} \partial_x U_{i} = \int_0^x \partial_ tS_t(x') \diff x'.
\]
\begin{proposition}\label{prop:momentum}
    Given a solution of System \eqref{eq:ecdid}, the variable $Q$ satisfies the equality
    
    \medskip 
    \begin{equation}\label{eq:momentumeq}
       \begin{split}
          \partial_t Q & = \partial_x(g'_\e(S) \partial_x Q) + \partial_x (\bs{v}_SQ +  r(1-r)S |\partial_x(U_1 - U_2)|^2) \\[5pt]
           & - \left(\partial_{xx}U_2+ r\partial_{xx}(U_1-U_2)\right)Q - r(1-r)S \partial_x(U_1-U_2)\partial_{xx}(U_1-U_2)\\[5pt]
           & + \e \partial_x\left( S \partial_x(U_1-U_2)\partial_xr \right) -\e S\partial_x r \partial_{xx}(U_1-U_2).
           \end{split}
           \quad \mathrm{in} \quad (0,+\infty)\times \Om
   \end{equation} 

   \medskip 
   
   %rewrite the viscosity terms using Q
   equipped with the zero boundary condition $Q = 0$ on $(0,+\infty)\times \partial\Om$.
\end{proposition}
\begin{proof}
    Recall the equation for the sum: 
  \[
\partial_t S = \partial_{xx}(g_\e(S)) + \sum_{i=1}^2\partial_x(\rho_i\partial_x U_i).
\]
Differentiating the above equation with respect to time yields the equality 
 \begin{align*}
\partial_t (\partial_xQ) = \partial_t (\partial_tS) & = \partial_{xx}(g_\e'(S)\partial_t S)  + \sum_{i=1}^2\partial_x(\partial_t\rho_i\partial_xU_i)\\
& = \partial_{xx}(g_\e'(S)\partial_x Q) + \sum_{i=1}^2\partial_x(\partial_t\rho_i\partial_xU_i).
\end{align*}
Then, after integrating with respect to space over the interval $[0,x]$, it follows that 
 \[
\partial_t Q = \partial_{x}(g_\e'(S)\partial_x Q) + \sum_{i=1}^2\partial_t\rho_i\partial_xU_i.
\]
In particular, integrating up to the boundary point $0$ does not produce any contribution to the above equation since our standing hypotheses assumes that $U_{i} \in C^1_0(\Omega)$ and, further, by using the boundary condition satisfied in Equation \eqref{eq:sumeps} and the strict positivity of the smooth approximation, it follows that

\medskip 

\[
\partial_xg'_\e(S_t(0)) = 0 \text{ and }
\partial_{xx}(Q_t(0)) = \partial_{t}(\partial_xS_t(0)) = 0 \text{ for }t \in (0,+\infty).
\]

\medskip

To derive Equation \eqref{eq:momentumeq}, it is left to substitute the expressions for $\partial_t\rho_i$.
In particular, $\partial_t\rho_1$ satisfies the equality 

\medskip 

\begin{equation}\label{eq:rho_i}
\begin{split}
   \partial_t\rho_1 & = \e\partial_{xx}\rho_1 + \partial_x(\rho_1\partial_x(f'(S)+U_1)) \\[5pt]
   & = \e\partial_{xx}\rho_1 + \partial_x(\rho_1\partial_x(f'_\e(S)+U_1)) - \e \partial_x(\rho_1\partial_x\log(S)) \\[5pt]
   & = \e \partial_{xx}(rS) + \partial_x(r\partial_xg_\e(S)+rS\partial_x U_1)) - \e \partial_x(r\partial_xS)  \\[5pt]
   & = \e \partial_{x}(S \partial_x r) + \partial_x(rQ + r(1-r)S\partial_x(U_1-U_2)).
\end{split}
\end{equation}

\medskip 

Similarly, reversing the roles of $r$ and $(1-r)$ and of $U_1$ and $U_2$ in the above equality, it follows that $\partial_t\rho_2$ satisfies

\medskip 

\begin{equation*}
   \partial_t\rho_2 = -\e \partial_{x}(S\partial_x r)  + \partial_x((1-r)Q -r(1-r)S\partial_x(U_1-U_2)).
\end{equation*}

\medskip 

By substituting the equalities for $\partial_t\rho_1, \partial_t\rho_2 $ within the priori equation for $\partial_t Q$, it follows that 

\begin{align*}
\partial_t Q & = \partial_{x}(g_\e'(S)\partial_x Q) + \partial_x(rQ)\partial_xU_1 +  \partial_x((1-r)Q)\partial_x U_2 \\[5pt]
&+ \partial_x(U_1-U_2)\partial_x(Sr(1-r)\partial_x(U_1-U_2)) \\[5pt]
& + \e \partial_{x}(S\partial_x r)\partial_x(U_1-U_2).
\end{align*}

\medskip 

Given the above equality, we then write all of the terms which are of first or second order in $r$ in divergence form so that 

\medskip 

\begin{align*}
  \partial_t Q & = \partial_x(g'_\e(S) \partial_x Q) + \partial_x ((r\partial_x(U_1-U_2) +\partial_x U_2)Q +  r(1-r)S |\partial_x(U_1 - U_2)|^2) \\[5pt]
           & - \left(\partial_{xx}U_2+ r\partial_{xx}(U_1-U_2)\right)Q - r(1-r)S \partial_x(U_1-U_2)\partial_{xx}(U_1-U_2)\\[5pt]
           & + \e \partial_x\left( S \partial_x(U_1-U_2)\partial_xr\right)
           -\e S\partial_x r \partial_{xx}(U_1-U_2).
\end{align*}

\medskip 

Now, recall the definition of $\bs{v}_S$ from Equation \eqref{eq:sumeps} and substitute this expression in place of the term
\[
(r\partial_x(U_1-U_2) +\partial_x U_2)
\]
which features in the first  line of the above equality.
This yields the desired expression for the evolution of $Q$.

\medskip 

Finally, the boundary regularity is verified by recognising that the no-flux condition in Equation \eqref{eq:sumeps} corresponds to enforcing the equality $Q=0$ on $(0,+\infty)\times \partial\Om$.

\end{proof}

Since Equation \eqref{eq:momentumeq} is parabolic, we can use the theory developed in \cite{Ladyzhenskaya} to derive $L^\infty$ estimates for $Q$ independently of the viscosity. 
Indeed, the aforementioned monograph provides a general framework with which to establish regularity for a general class of parabolic equations with discontinuous coefficients, contingent on the integrability of the coefficients and the forcing terms.

\bigskip 

Hence, in the following proofs of Theorem \ref{apriori2} Point 1 and Point 2, when we refer to \emph{coefficients}, we refer to the components of Equation \eqref{eq:momentumeq} which either multiply $Q$ or $\partial_x Q$ in  expressions of divergence or non-divergence form.
On the other hand, when we refer to \emph{forcing terms}, we refer to the components of Equation \eqref{eq:momentumeq} which stand alone in expressions of divergence or non-divergence form.
In particular, for Equation \eqref{eq:momentumeq}, by \emph{coefficients} we denote the objects
\begin{equation}\label{coeff}
    g'_\e(S), \quad \bs{v}_S, \quad \partial_{xx}U_2+ r\partial_{xx}(U_1-U_2) 
\end{equation}
\medskip 

where $g'_\e(S)$ will be referred to as the principal coefficient. 
Meanwhile, \emph{forcing term} denotes the objects 

\begin{equation}\label{forcing}
 \begin{split}
    r(1-r)S |\partial_x(U_1 - U_2)|^2,\quad & r(1-r)S \partial_x(U_1-U_2)\partial_{xx}(U_1-U_2),\quad \\[5pt] &\e \partial_x S \partial_x(U_1-U_2)\partial_xr,
    \quad \e\partial_x r S\partial_{xx}(U_1-U_2).
    \end{split}
\end{equation}
\subsubsection*{Momentum Estimates with Viscosity}
In formal consideration of the regime $ \e = 0$, Equation \eqref{eq:momentumeq} reads as a parabolic equation with bounded coefficients -- contingent on the $L^\infty_{t,x}$ bound established for $S$ in Theorem \ref{apriori}. 
Moreover, if one can localise the study of $Q$ to the set on which Equation \eqref{eq:momentumeq} is uniformly parabolic, that is to say, where $g'(S)$ is uniformly bounded from above and below, then well-known parabolic estimates establish the desired boundedness and Sobolev regularity for $Q$.

\medskip 

In producing a rigorous argument, the derivation of such estimates is complicated by the presence of the additional terms which arise from the viscosity.
Specifically, Equation \eqref{eq:momentumeq} features a term of the form

\[
\e\partial_x(S\partial_x(U_1-U_2)\partial_xr)
\]

\medskip 
which poses a challenge since the aforementioned parabolic theory demands that $\e S\partial_x(U_1-U_2)\partial_xr$ - which is inside the derivative of the above term - is bounded in $L^{q,r}_{t,x}$ uniformly in $\e$.
Specifically, one finds in \cite[Chapter III, Theorem 8.1]{Ladyzhenskaya} that the exponents $r$ and $q$ must satisfy $q \in [2,+\infty]$, $r > 2$ and 
\[
\frac{1}{r}+\frac{1}{2q} < 1.
\]
In the case that $r=q$, this means that $\e S\partial_x(U_1-U_2)\partial_xr$ must be bounded in $L^{q}_{t,x}$ for some $q > 3$.

\medskip 

Such integrability can not be derived by considering the dissipation of $r^2$: this arguments only produces an estimate for $\e \partial_xr$ in $L^2_{t,x}$.
Instead, the desired integrability will be easier to prove once we have moved to the Lagrangian frame and hence we defer the proof of this result to $\mathsection$ \hyperref[sec:four]{4}, providing here the statement of the relevant result.

\begin{proposition}\label{propdxr}
    Given a solution of System \eqref{eq:ecdid}, $q \in (2,+\infty), t_1 >t_0 > 0$ and $\el > 0$, there exists $C_6 > 0$ such that

    \bigskip 
    
    \[
    \left\|\one_{\{S > \el \}}\partial_xr\right\|_{L^q((t_0,t_1)\times\Omega)} < \frac{C_6}{\e}.
    \]

\bigskip 

    The size of depends $C_6 > 0$ only on $\alpha,\beta,\gamma, \el, q, t_0, |t_1-t_0|$ and $L$.
    
    \vspace{1em}

    Further, if $\alpha \geq 1$, and there exists $\bar{c} > 0, \sigma \in (0,1]$ such that 
    \[
    \|S_0\|_{C^{0,\eta}(\Omega)}, \quad \e^{1-\frac{1}{q}} \left\|r_0\right\|_{W^{1,q}(\Om)} \leq \bar{c},
    \]
    then $C_6$ can be chosen to depend on $\bar{c}$ and $\eta$ instead of $t_0$.
\end{proposition}
\begin{proof}
See $\mathsection$ \hyperref[subsec4.2]{4.2}.
\end{proof}

\bigskip

Lastly before establishing the boundedness of $Q$, we make the following estimation on its integrability.

\begin{proposition}\label{propQL2}
    Given a solution of System \eqref{eq:ecdid} and $ t_0 > 0$, there exists $C_7 > 0$ such that 

    \medskip 
    
    \[
    \left\|Q\right\|_{L^2((t_0,+\infty)\times\Omega)} < C_7.
    \]

    \medskip 
    The size of $C_7$ depends only on $\alpha,\beta,\gamma, t_0$ and $L$.
    Further, if $S_0 \in L^\infty(\Omega)$ then $C_7$ may be chosen independently of $t_0$.
\end{proposition}
\begin{proof}
We write 
\begin{align*}
\int_{t_0}^{+\infty} \int_{\Omega}|Q|^2 \diff x \diff t =
&\sum_{i=1}^2\int_0^{+\infty}\int_\Omega \left|\e\partial_x\log(\rho_i)+\partial_xf'(S)+\partial_x U_i\right|^2\rho_i^2 \diff x \diff t \\[5pt]
\leq \|S\|_{L^\infty((t_0,+\infty)\times\Omega)}&\sum_{i=1}^2\int_0^{+\infty}\int_\Omega \left|\e\partial_x\log(\rho_i)+\partial_xf'(S)+\partial_x U_i\right|^2\rho_i \diff x \diff t.
\end{align*}
Then, applying Proposition \ref{propn:edi} and Theorem \ref{apriori}, Point 1. it follows that 

    \[
    \left\|Q\right\|_{L^2((t_0,+\infty)\times\Omega)}^2 < C_1\cdot C_0.
    \]
Moreover, recalling the dependence of $C_1$ and $C_0$ on $\alpha,\beta,\gamma, t_0$ and $L$ from the aforementioned propositions yields the claim.
\end{proof}

\subsubsection*{Lipschitz Continuity}
\begin{proof}[Proof of Theorem \ref{apriori2}: Point 1]
The result \cite[Chapter III, Theorem 8.1]{Ladyzhenskaya} provides a local $L^\infty_{t,x}$ for weak energy solutions of divergence form parabolic equations where the size of the estimate depends only on:

\medskip
\begin{itemize}
    \item The upper and lower bounds of the principal coefficient,
    \item The distance between the boundary of a chosen domain on which the equation is satisfied and a nested set on which the estimate is made,
    \item The $L^2_{t,x}$ norm of the solution being estimated,
    \item A suitable integrability of the coefficients and forcing terms as specified in \cite[Chapter III, Equation 7.1]{Ladyzhenskaya}.
    In particular, in our one-dimensional setting and since $\Omega$ is bounded, it is sufficient if every such coefficient and forcing term  belongs to $L^{r}_{t,x}$ for an $r > 3$. 
\end{itemize}

\medskip 

Translating the above dependencies into the current setting, we let $Q$ denote a solution of System \eqref{eq:momentumeq} and fix $t_1 > t_0 > 0$, $\el > 0$. 
Then we choose the set $\{t_1 > t > t_0\}\cap \{S > \el\}$ on which to bound $|Q|$ and the set $\{2t_1 > t > t_0/2\}\cap \{S > \el/2\}$ to be the larger set on which Equation \eqref{eq:momentumeq} is solved. 
Consequently, it follows from \cite[Chapter III, Theorem 8.1]{Ladyzhenskaya} that there exists $c_1 > 0$ such that 

\medskip

\[
 \left\| \one_{\{S > \el \}}Q\right\|_{L^\infty((t_0,t_1)\times\Omega)} < c_1
\]

\medskip 

and such that $c_1$ may be chosen to depend only on:

\bigskip 

\begin{enumerate}[label = $\Roman*$.,ref = $\Roman*$]
    \item  $\left\| \one_{\{S > \el/2\}}Q\right\|_{L^2((t_0/2,2t_1)\times\Omega)} \quad \left\| \one_{\{S > \el/2\}}g'_\e(S)\right\|_{L^\infty((t_0/2,2t_1)\times\Omega)}  \quad \left\| \one_{\{S > \el/2\}}\left[g'_\e(S)\right]^{-1}\right\|_{L^\infty((t_0/2,2t_1)\times\Omega)}$ \label{LineI}
    
    \medskip 
    
    \item The distance between the set $\{t_0/2 = t\} \cup \{2t_1 = t\} \cup\{S = \el /2\}$ and the set $\{t_1 > t > t_0 \}\cap \{S > \el \}$,\label{LineII}
    
    \medskip 
    
    \item The integrability of the coefficients and forcing terms of Equation \eqref{eq:momentumeq} in $L^r((t_0/2,2t_1)\times\Omega)$ for $r > 3$.
   
    \label{LineIII}
\end{enumerate}

\medskip 

\begin{itemize}
    \item 
As an aside to our current analysis, we recall that, in the regime $\alpha \in (0,1]$, the localisation to the sets $\one_{\{S > \el \}}$ is not required.
Indeed, $S$ is uniformly strictly positive on $(t_0,+\infty)\times\Omega$ by consequence of Theorem \ref{apriori}.
\end{itemize}

\medskip 

\textbf{Line \ref{LineI}}: Due to Proposition \ref{propQL2}, $Q$ satisfies the estimate 

\medskip 

\[
\left\| \one_{\{S > \el /2\}}Q\right\|_{L^2\left((t_0/2,2t_1)\times\Omega \right)} \leq \left\|Q\right\|_{L^2((t_0/2,+\infty)\times\Omega)} < C_7
\] 

\medskip 

Further, $S$ is bounded by $C_1$ due to Theorem \ref{apriori}, Point 1, and hence the following inequality for $g'_\e(S)$ is satisfied on $\{2t_1 > t > t_0/2 \}$.

\medskip 

\begin{align*}
 &\alpha\min\left\{\left(\frac{\el}{2}\right)^{\alpha-1},C_1^{\alpha-1}\right\} \leq\alpha\min\left\{\left(\frac{\el}{2}\right)^{\alpha-1}, \left(\|S\|_{L^\infty((t_0/2,+\infty)\times\Omega)}\right)^{\alpha-1}\right\} \leq \one_{\{S > \el/2\}} (\e + \alpha S^{\alpha-1}) \\[5pt]
 &= \one_{\{S > \el/2\}}  g'_\e(S) \leq\alpha\max\left\{\left(\frac{\el}{2}\right)^{\alpha-1}, \left(\|S\|_{L^\infty((t_0/2,+\infty)\times\Omega)}\right)^{\alpha-1}\right\}  +1\leq\alpha \max\left\{\left(\frac{\el}{2}\right)^{\alpha-1},C_1^{\alpha-1}\right\}  +1.  
\end{align*}

\medskip 

Since $C_1$ and $C_7$ depend only on $\alpha,\beta,\gamma,L$ and $\min\{t_0,1\}$, it then follows that each of the quantities listed in line \ref{LineI} depend only on these quantities and $\el$.

\bigskip

\textbf{Line \ref{LineII}}:
Consider a point 

\[
(s,y) \in \{t = 2t_1\} \cup \{S = \el /2\} \cup  \{t = t_0/2\} .
\]

\medskip 

Then one of the following three cases holds:
\[
 S(s,y) = \frac{\el}{2}, \quad  \quad s=t_0/2, \quad  \quad  s= 2t_1.
\]

\medskip 

In the first instance, it follows from Theorem \ref{apriori}: Point 3, that $S$ is H\"older continuous on $(t_0,+\infty)\times \Omega$ with an exponent $\eta \in (0,1]$ and a constant $C_3$.
Moreover, any point in $(r,z) \in \{t_1 > t > t_0\}\cap \{S > \el \}$ must satisfy $S(r,z)> \el$ which means that

\medskip 

\[
\left(\frac{\el}{2C_3}\right)^\frac{1}{\eta} \leq C_3^{-\frac{1}{\eta}}\left|S(s,y)-S(r,z)\right|^\frac{1}{\eta} \leq \left|(t,y)-(r,z)\right|.
\]

\medskip

Meanwhile, in the second instance, it follows that 

\[
\frac{1}{2}\min\left\{t_0,1\right\} \leq \frac{t_0}{2} \leq \left|(t_0/2,y)-(t_0,z)\right| \leq \left|(t,y)-(r,z)\right|,
\]
\medskip 
and, in the third instance, it follows that 

\[
\min\left\{t_0,1\right\} + |t_1-t_0| \leq t_0 + |t_1-t_0|  = t_1 \leq \left|(2t_1,y)-(t_1,z)\right|\leq \left|(t,y)-(r,z)\right|.
\]

\medskip 

Moreover, since $C_3$ and $\eta$ depend only on $\min\{t_0,1\},\alpha,\beta,\gamma$ and $L$, it follows that the distance between the two sets is bounded uniformly below, depending only on the aforementioned constants.

\bigskip

\textbf{Line \ref{LineIII}}:
Observe that a number of the coefficients and forcing terms listed in \eqref{coeff} and \eqref{forcing} are bounded in $L^\infty((t_0/2,+\infty)\times\Omega)$ by a constant whose size depends only on $\beta$ and the constant $C_1$.
The coefficients and forcing terms in question are given by

\begin{align*}
    \bs{v}_S, \quad & r(1-r)S |\partial_x(U_1 - U_2)|^2, \quad \partial_{xx}U_2+ r\partial_{xx}(U_1-U_2), \quad  r(1-r)S \partial_x(U_1-U_2)\partial_{xx}(U_1-U_2)
\end{align*}

\medskip 

and so it is left to address the terms

\medskip

\[
-\e\partial_x r S\partial_{xx}(U_1-U_2) \text{ and }\e S \partial_x(U_1-U_2)\partial_xr,
\]

\medskip 

which arise from the viscosity. 
To do so, we defer to Proposition \ref{propdxr} which supplies a sufficient integrability by choosing any $q > 3$.

\bigskip

In summary, we have shown that, for each $\el > 0, t_1 > t_0 >0 $, there existence of a constant $c_1$, whose value depends only on $\min\{1,t_0\},\alpha,\beta,\gamma,L,|t_0-t_1|$ and $\el$, such that
\[
\sup_{\{t_1 > t > t_0\}\cap \{S > \el \}} \left|Q\right| < c_1.
\]
Hence, by taking arbitrary $n \in \N$ and considering the above estimate iteratively for the choice $t_0 = n+1, t_1 = n+2$, we deduce that $|Q|$ is bounded uniformly on the set $\{t > t_0 \}\cap \{S > \el\}$ for each $\el, t_0 > 0$.

\medskip 

Then, to conclude, we recall that 
\[
Q = \partial_x g_\e(S) + \sum_{i=1}^2 \rho_{i} \partial_x U_{i}, 
\]
and that $g'_\e(S)$ is uniformly bounded from above and below on $\{t > t_0 \}\cap \{S > \el\}$ . 
Thus, by rearranging the above expression, the $L^\infty$ bound for $Q$ yields the desired Lipschitz continuity of $(S-\el)_{+}$ which, by consequence of the chain rule for Lipschitz functions, satisfies the equality 

\medskip 

\[
\partial_x(S_t-\el)_{+} = \one_{\{S_t>\el\}}\partial_x S_t
\]

\medskip 
almost everywhere on $\Omega$.
\end{proof}

\vspace{1em}

\begin{remark}~
\begin{itemize}
    \item 
    The preceding proof did not estimate the distance between the sets $\{t > t_0 \}\cap \{S > \el\}$ and $\{t_1 > t > t_0 \} \times \partial\Omega$ . 
    This omission is permitted due to the boundary extension part of Theorem \cite[Chapter III, Theorem 8.1]{Ladyzhenskaya} which allows us to use the condition $Q = 0$ on $(0,+\infty)\times\partial \Omega$ to extend the $L^\infty_{t,x}$ estimate for $Q$ up to the boundary segment $(t_0,t_1)\times \partial\Omega$.
    \item Similarly, \cite[Chapter III, Theorem 8.1]{Ladyzhenskaya} allows the estimate to extend to the choice $t_0 = 0$, assuming boundedness of the initial data and suitable integrability of the coefficients up to the initial time. 
    To recognise the estimate in this setting, it is sufficient to repeat the above proof for the choice $t_0 = 0, t_1 = 1$.
    Due to Theorem \ref{apriori}, Proposition \ref{propdxr}, and Proposition \ref{propQL2}, all the bounds used in the above proof can be obtained for the choice $t_0=0$ and $t_1=1$, contingent on the assumptions:  $\alpha \geq 1$ and 
    \[
    \|S_0\|_{W^{1,\infty}(\Omega)}, \  \e^{1-\frac{1}{q}}\|r_0\|_{W^{1,q}(\Omega)} \leq \bar{c}
    \] 
    for some $q \in (3,+\infty)$.
\end{itemize}
\end{remark}
\subsubsection*{Further Sobolev Regularity}
\begin{proof}[Proof of Theorem \ref{apriori2}: Point 2]
Due to our standing assumptions and Theorem \ref{apriori}, the coefficients listed in \eqref{coeff} are uniformly bounded in $L^\infty((t_0,t_1)\times\Om)$ by a constant which depends only on $\alpha,\beta,\gamma$ and $\el$ and $L$ and $t_0$.
Further due to Theorem \ref{apriori}, $S$ is H\"older continuous on $(t_0,+\infty)\times\Omega$ with its H\"older exponent and constant depending only on $\alpha,\beta,\gamma,L $ and $t_0$. 
Hence, the principal coefficient of the parabolic operator, which is given by $g'_\e(S)$, is uniformly H\"older continuous on  $\{S > \el\}$ for each $\el > 0$.

\bigskip 

Subsequently, the divergence form parabolic theory established in \cite[Theorem 8.1]{DongKim11} (see also \cite[Theorem 2.4]{Krylov07VMO} or \cite[Theorem 1.6]{byun07}) yields the desired estimate.
In particular, these results state that, given bounded coefficients, the solutions of a divergence form parabolic equation with a uniformly continuous principal coefficient admits an estimate in $L^p_tW^{1,p}_x$ which can be bounded by the $L^p_{t,x}$ regularity of the forcing terms.

\bigskip 

Applying the above theory to our current setting it follows that, for each $p \in (1,+\infty)$ and $t_1 > t_0 > 0$, there exists $c_1 > 0$, whose size depends only on $\alpha,\beta,\gamma,L,\el, |t_1 -t_0| ,p $ and $t_0$ such that the subsequent inequality between $Q$ and the forcing terms listed in \eqref{forcing} holds. 

\medskip 

\begin{align*}
   \frac{1}{c_1} \left\| \one_{\{S > \el \}}\partial_tS \right \|_{L^p((t_0,t_1)\times\Omega))} & = \frac{1}{c_1} \left\|\one_{\{S > \el \}}\partial_x Q \right\|_{L^p((t_0,t_1)\times\Omega))}\\[5pt]
     \leq & \|\one_{\{S > \el/2\}}r(1-r)S |\partial_x(U_1 - U_2)|^2\|_{L^p((t_0/2,2t_1)\times\Omega))} \\[5pt]
    + & \|\one_{\{S > \el/2\}}r(1-r)S \partial_x(U_1-U_2)\partial_{xx}(U_1-U_2)\|_{L^p((t_0/2,2t_1)\times\Omega))}  \\[5pt]
    + \e & \|\one_{\{S > \el/2\}}\partial_x S \partial_x(U_1-U_2)\partial_xr\|_{L^p((t_0/2,2t_1)\times\Omega))}\\[5pt]+
\e & \|\one_{\{S > \el/2\}}\partial_x r S\partial_{xx}(U_1-U_2)\|_{L^p((t_0/2,2t_1)\times\Omega))} + 1.
\end{align*}

\bigskip

Due to the bounds established across Theorem \ref{apriori} and Proposition \ref{propdxr}, we further conclude that there exists $c_2 > 0$ whose size depends only on  $\alpha,\beta,\gamma,L,\el, p, |t_1 - t_0|$ and $t_0$ such that the above right hand side of the above inequality is bounded by $c_2$ and hence

\medskip 

\[
 \left\|\partial_t (S-\el)_{+}\right \|_{L^p((t_0,t_1)\times\Omega))}  =  \left\| \one_{\{S > \el \}}\partial_tS \right \|_{L^p((t_0,t_1)\times\Omega))} < c_1c_2.
\]
\end{proof}

\begin{remark}
Although \cite[Theorem 8.1]{DongKim11} holds for a Dirichlet boundary condition, it does not immediately provide local estimates.
We outline in Lemma \ref{lemma:localisation} how a smooth cut-off function can be used to localise the inequality so as to provide the estimate of $\partial_x Q$ on the set $\{S > \el\}\cap \{t_1 > t > t_0\}$ in terms of the integrability of the forcing terms on $\{S\ > \el/2\}\cap  \{2t_1 > t > t_0/2\}$, as has been stated above. 
For further demonstrations of this localisation argument, see the proofs of Proposition \ref{propdxr}, \ref{propn:squareddecay} and  \ref{lemma:polynomialdecay}.
\end{remark}

\bigskip

\section{Hyperbolic Estimates}\label{sec:four}
Recall that $r$ denotes the ratio between $\rho_1$ and $S$.
Hence, given a solution of System \eqref{eq:ecdid}, it follows from the product rule that $r$ satisfies the evolution

\medskip 

\begin{equation}\label{eq:dtr}
\begin{split}
\partial_t r = \e \partial_{xx}r + \partial_x r \cdot (2\e \partial_x \log(S) & + \partial_{x}f'(S) + r \partial_x U_2 + (1-r)\partial_x U_1) \\[5pt]
& + r(1-r)\left(\partial_{xx}(U_1-U_2) + \partial_x(U_1-U_2) \cdot \partial_x \log(S)\right) 
\end{split} \quad
\text{ on } \quad (0,T) \times \Omega
\end{equation}

\medskip 

which is equipped with the Neumann boundary condition $\partial_xr = 0$  on $(0,+\infty) \times \partial\Omega$ (cf.~\cite[Proposition 3.8]{MeszarosParker26}).

\bigskip

Using Equation \eqref{eq:dtr}, we derive the corresponding evolution for the Lagrangian ratio $u \coloneqq r\circ X$ recalling that the composition is made with $X$ -- which is the quantile function of $S$.
In particular, it is shown that the addition of viscosity in System \eqref{eq:ecdid} produces a non-linear parabolic approximation of Equation \eqref{intro:burgers} in the Lagrangian frame.
Following this, we derive the evolution equation for the aggregate density in the Lagrangian frame and then establish its H\"older continuity. 

\medskip 

Given a solution of System \eqref{eq:ecdid}, this section uses the following notation:

\begin{enumerate}[label = --]
    \item  $X$ denotes the quantile function of $S$;
    \item  $\caS$ denotes the composition $\caS\coloneqq S \circ X$;
    \item $u$ denotes the composition $u \coloneqq r\circ X$.
\end{enumerate}
\begin{proposition}\label{propn:ulagrange}
Given a solution of System \eqref{eq:ecdid}, $u$ satisfies.
\begin{equation}\label{eq:u}
\partial_t u +\partial_m \Phi(u,m,t) = \e \partial_m \left(\caS^2 \partial_m u \right) \quad \mathrm{ on } \quad (0,+\infty)\times (0,2) 
\end{equation}
\end{proposition}
where 
\begin{align*}
    \Phi(u,m,t) \coloneqq -u(1-u)&\caW(m,t) \\[5pt]
& \text{ and } \caW \coloneqq \caS\cdot \Theta\circ X .
\end{align*}
The evolution is equipped with the boundary condition $\partial_mu = 0 $ on  $(0,+\infty)\times \{0,2\}$.
\begin{proof}
Let $F$ denote the cumulative distribution of $S$ given by 
\[
F_t(x) \coloneqq \int_0^x S(x') \diff x'.
\]
Then, as the inverse of $F_t$, $X_t$ satisfies the equalities
\[
\frac{d}{dt} \left( X \circ F  \right) =  \partial_t X \circ F +\partial_m X \circ F \cdot \partial_t F =0 \quad \text{ and } \quad 
\partial_m X \circ F = \frac{1}{\partial_x F} = \frac{1}{S}.
\]
In particular, $F_t$ is invertible on $\Omega$ since $S_t$ is strictly positive on $\Om$ for $t,\e > 0$.

\medskip 

It hence follows that 
\begin{equation}\label{eq:dtX}
\partial_t X \circ F = - \frac{\partial_t F}{S} = - \partial_x (\e \log(S) + f'(S)) - r\partial_xU_1 -(1-r)\partial_x U_2.
\end{equation}
On the other hand, the composition $u = r\circ X $ satisfies 

\medskip 

\begin{equation*}
    \partial_t u = \partial_t r \circ X + \partial_x r \circ X \cdot \partial_t X.
\end{equation*}

\medskip 

After substituting Equation \eqref{eq:dtr} and Equality \eqref{eq:dtX} into the above expression for $\partial_t u$, it follows that

\medskip 

\begin{align*}
   \partial_tu & =
    \e \partial_{xx}r \circ X  +  \left[\partial_x r \cdot (2\e \partial_x \log(S) + \partial_{x}f'(S) + r \partial_x U_2 + (1-r)\partial_x U_1)\right] \circ X   \\[5pt] 
    & + u(1-u)\left[\partial_{xx}(U_1-U_2)
    + \partial_x(U_1-U_2) \cdot \partial_x \log(S)\right] \circ X \\[5pt]
   &-\left[\partial_x r \cdot \left( \e \partial_x \log(S) +\partial_xf'(S)\right) \right] \circ X - \left[\partial_x r \cdot \left(r\partial_x U_1 + (1-r)\partial_x U_2)\right)\right] \circ X. 
   \end{align*}

\medskip 

Then, by cancelling like terms,  it holds that 

\begin{align*}
\partial_t u &=  \e \partial_{xx}r \circ X + \e \left[\partial_x r \cdot \partial_x \log(S)\right] \circ X + \left[\partial_xr \cdot (1-2r)\partial_x(U_1-U_2)\right]\circ X\\[5pt]
     & + u(1-u)\left[\partial_{xx}(U_1-U_2)
    + \partial_x(U_1-U_2) \cdot \partial_x \log(S)\right] \circ X.
\end{align*}

\medskip 

Moreover, by realising that

\begin{align*}
     \partial_xr &\cdot (1-2r)\partial_x(U_1-U_2)  + r(1-r)\partial_{xx}(U_1-U_2)
    + r(1-r)\partial_x(U_1-U_2) \cdot \partial_x \log(S) \\[5pt]
   &=   \frac{\partial_x(r(1-r)\partial_x(U_1-U_2)S)}{S } 
\end{align*}

\medskip 

we arrive at the equality 

\[
\partial_t u = \e \partial_{xx}r \circ X + \e \left[\partial_x r \cdot \partial_x \log(S)\right] \circ X + \frac{\left[\partial_x(r(1-r)\partial_x(U_1-U_2)S)\right] \circ X}{S\circ X }.
\]

\medskip 

Now, since $X_t$ denotes the quantile function for $S$, it also follows from the chain rule that
\medskip 

\begin{equation}\label{eq:lagrangechain}
    \partial_m (\varphi(X_t)) = \partial_x \varphi \circ X \cdot \partial_m X_t = \frac{\partial_x \varphi \circ X_t}{ S \circ X_t}
\end{equation}
for any $\varphi \in C^1(\Omega)$.

\bigskip 

Thus, $u$ satisfies

\begin{align*}
\partial_t u & =  \e \partial_{xx}r \circ X + \e \left[\partial_x r \cdot \partial_x \log(S)\right] \circ X  + \partial_m \left(\Theta \circ X \cdot \caS u(1-u)\right) \\
 & = \e \partial_{xx}r \circ X + \e \left[\partial_x r \cdot \partial_x \log(S)\right] \circ X  + \partial_m \left( u(1-u)\caW \right).
\end{align*}

\medskip 

By using Equation \eqref{eq:lagrangechain} to expand the term $\partial_m \left(\caS^2 \partial_m u \right)$, one similarly observes the equality

\medskip 

\[
 \partial_m \left(\caS^2 \partial_m u \right) = \partial_{xx}r \circ X +  \left[\partial_x r \cdot \partial_x \log(S)\right]\circ X 
\]

\medskip 

 and hence, by substituting this expression into the above, we obtain the desired evolution for $u$.

\bigskip

To establish the corresponding boundary condition, first recall that, due to the viscosity, $S$ is strictly positive on $(0,+\infty)\times\Omega$.
In mass coordinates, this means that $m= 0$ if and only if $x=0$ whilst $x=L$ if and only if $m=2$.
Now, recall the boundary condition

\medskip 

\[
\partial_xr= 0 \text{ on }(0,+\infty)\times\{0,L\}.
\]

\medskip 

This boundary condition reads

\[
\caS \partial_m u =  0\text{ on }(0,+\infty)\times\{0,2\}
\]

\medskip 

in the Lagrangian frame.
However, due to the strict positivity of $\caS$, the above boundary condition is equivalent to enforcing $\partial_m u = 0$ on $(0,+\infty)\times\{0,2\}$.
\end{proof}

\begin{proposition}\label{propSlagrange}
    Given a solution of System \eqref{eq:ecdid}, $\caS \coloneqq S \circ X $ satisfies

    \medskip 
    
\begin{equation}\label{eq:caS}
\partial_t \caS = \caS^2\left(\partial_{mm}g_\e(\caS) + \partial_m (\bs{v}_S\circ X)\right)\quad \mathrm{ on } \quad (0,+\infty)\times (0,2) 
\end{equation}

\medskip 

equipped with the boundary condition $\caS \partial_m g_\e (\caS)= 0 $ on  $(0,+\infty)\times \{0,2\}$.
\end{proposition}
\begin{proof}
   We write:
   \begin{align*}
       \partial_t \caS = \frac{d}{dt} S \circ X & = \left[\partial_x(S(\partial_x f'_\e (S)+ \bs{v}_S))\right] \circ X - \left[\partial_x S \cdot (\partial_x f'_\e (S)+ \bs{v}_S)\right] \circ X \\[5pt]
       & =  \left[S \partial_x(\partial_x f'_\e (S)+ \bs{v}_S)\right] \circ X.
   \end{align*}
Then, using Equality \eqref{eq:lagrangechain}, it holds that 

\begin{align*}
       \partial_t \caS & = \caS^2 \partial_m (\caS \partial_m f'_\e (\caS)+ \bs{v}_S\circ X ) \\[5pt] 
       & = \caS^2\left(\partial_{mm}g_\e(\caS) + \partial_m (\bs{v}_S\circ X)\right).
   \end{align*}
Similarly, the boundary relation $\partial_x g_\e(S) = 0$ on $(0,+\infty)\times \partial\Omega$ becomes $\caS \partial_m g_\e(\caS) = 0 $ on $(0,+\infty)\times\{0,2\}$.
\end{proof}

\bigskip 

\begin{remark}\label{chainruleremark}
    Consequent to Equation \eqref{propSlagrange}, the reciprocal $1/\caS$ satisfies an ultra-fast diffusion equation with a divergence form forcing. 
    In particular: 

    \medskip 
    
    \[
    \partial_t \left(1/\caS\right) = \partial_{mm}\Tilde{g}_\e\left(1/\caS\right)+ \partial_m (\bs{v}_S\circ X)
    \]

    \medskip 
    
    where $\Tilde{g}_\e(s) \coloneqq - g_\e \circ \frac{1}{s} $.

    \medskip 
    
    This observation corroborates the structure recognised in \cite{santambrogioschulz2026segregated}: the quantile function $X$ satisfies a $p$-Laplace equation with a negative exponent $p$.
\end{remark}

\bigskip 

\begin{proposition}\label{prop:lagrangeholder}
    The following estimate holds for any solution of System \eqref{eq:ecdid} equipped with our standing assumptions.

     \bigskip
     Let $t_0 > 0$ and let $S$ satisfy Theorem \ref{apriori}, Point 3 with H\"older exponent $\eta$ and constant $C_3 > 0$ then:
\begin{enumerate}[label =--]
   \item 
   There exists $C_{8} > 0$ and $\bar{\eta} \in (0,1]$ such that
    \[
    \|\caS\|_{C^{0,\bar{\eta}}((t_0,+\infty)\times(0,2))} < C_{8}.
    \] 
    \item The size of $C_8 >0$ depends only on $C_3$ and $L$ and the size of $\bar{\eta}$ depends only on $\eta$.
\end{enumerate}
\end{proposition}

\begin{proof}
Given $\caS = S \circ X$, we first prove uniform continuity in space, taking points $(t,m_1), (t,m_2) \in (t_0,+\infty)\times(0,2)$.
To do so, we consider an arbitrary $k > 0$ and make the following application of the triangle inequality. 

\medskip 

\begin{equation}\label{eq:3triangles}
\begin{split}
     \left|S(t,X(t,m_1))- S(t,X(t,m_2))\right| 
   & \leq \left|S(t,X(t,m_1))- \left(S(t,X(t,m_1))- k\right)_{+}\right| 
   \\[5pt]
    & +  \left|\left(S(t,X(t,m_1))- k\right)_{+}- \left(S(t,X(t,m_2))- k\right)_{+}\right| \\[5pt]
    & +  \left|S(t,X(t,m_2))- \left(S(t,X(t,m_2))- k\right)_{+}\right|
     \\[5pt]
    &\leq 2k  + \left|\left(S(t,X(t,m_1))- k\right)_{+}- \left(S(t,X(t,m_2))- k\right)_{+}\right|.
    \end{split}
\end{equation}

\medskip 

Now, to bound the final term in the above inequality, we consider the following three cases.

\medskip 

\underline{Case 1}: Suppose that both $S(t,X(t,m_1))$ and $S(t,X(t,m_2))$ are less than or equal to $k$, then the final term in the above inequality vanishes. 

\medskip 

\underline{Case 2}: In this case, suppose, without loss of generality, that both $S(t,X(t,m_1)) > k$ and $S(t,X(t,m_2)) \leq k$ and that $m_2 > m_1$. 
For our viscous approximation, the density $S$ is smooth and strictly positive for any $t> 0$ which means that the quantile function $X$ is also smooth after the initial time. 
Moreover, for any $\e > 0$, the composition $S\circ X $ is continuous.

\medskip 

Consequently, in this setting, there must exist an intermediate point $m_1^{\ast} \in (m_1,m_2)$ such that
$ S(t,X(t,m_1^{\ast})) = k $ and such that $S(t,X(t,m)) > k$ for any  $m \in (m_1,m_1^{\ast})$. 
In particular, for any  $m \in (m_1,m_1^{\ast})$, the quantile function satisfies the estimate 

\[
\left|\partial_m X\right| = \frac{1}{S\circ X(m)} \leq \frac{1}{k}
\]

\medskip 

which means that $X$ is uniformly Lipschitz continuous on the interval 
$(m_1,m_1^{\ast})$ with Lipschitz constant at most $k^{-1}$.
Moreover, on this interval, the $\eta$-H\"older constant of the composition $m\mapsto S(t,X(t,m))$ must be $C_3/k$, where $C_3$ is the H\"older constant established in Theorem \ref{apriori}, Part 3 and $\eta$ is its respective H\"older exponent. 
Hence, the following inequality is satisfied. 

\begin{align*}
\left|\left(S(t,X(t,m_1))- k\right)_{+}- \left(S(t,X(t,m_2))- k\right)_{+}\right| & = \left|S(t,X(t,m_1)) - k \right| \\[5pt]
&= \left|S(t,X(t,m_1)) - S(t,X(t,m_1^\ast)) \right|\\[5pt] 
&\leq \frac{C_3}{k}|m_1-m_1^\ast|^\eta \leq \frac{C_3}{k}|m_1-m_2|^\eta.
\end{align*}

\medskip 

\underline{Case 3}: In the third case, suppose, without loss of generality, that $S(t,X(t,m_1)),S(t,X(t,m_2)) > k$ and that $m_2 > m_1$. 
Then, if the map $m\mapsto S(t,X(t,m))$ is greater than or equal to $k$ on the whole interval $(m_1,m_2)$, we may argue as in Case 2, using the uniform $1/k$-Lipschitz continuity of $m\mapsto X(t,m)$ on the interval $(m_1,m_2)$ together with the H\"older continuity of $S$ to establish the desired modulus of continuity.

\medskip 

On the other hand, suppose that there exists $\bar{m}\in (m_1,m_2) $ such that $S(t,X(t,\bar{m})) < k$. 
Then, by continuity, there must exist $m_1^\ast < \bar{m} < m_2^\ast$ such that 
$ S(t,X(t,m_1^{\ast})) = S(t,X(t,m_2^{\ast})) = k $ and such that $S(t,X(t,m)) > k$ for any  $m \in (m_1,m_1^{\ast})\cup(m_2^\ast,m_2) $. 
In particular, for any  $m \in (m_1,m_1^{\ast})\cup(m_2^\ast,m_2)$, the quantile function must satisfy

\medskip 

\[
\left|\partial_m X\right| = \frac{1}{S\circ X(m)} \leq \frac{1}{k}
\]

\medskip 

and thus, by the same argument as presented in Case 2, the map $m\mapsto S(t,X(t,m))$ is $\eta$-H\"older continuous over the set $(m_1,m_1^{\ast})\cup(m_2^\ast,m_2)$ with H\"older constant at most $C_3/k$.

\medskip 

In particular, the following inequality is satisfied.

\begin{align*}
\left|\left(S(t,X(t,m_1))- k\right)_{+}- \left(S(t,X(t,m_2))- k\right)_{+}\right| & \leq  \sum_{i=1}^2\left|S(t,X(t,m_i)) - S(t,X(t,m_i^\ast)) \right| \\[5pt]
&\leq   \sum_{i=1}^2\frac{C_3}{k}|m_i-m_i^\ast|^\eta \leq \frac{2C_3}{k}|m_1-m_2|^\eta.
\end{align*}

\bigskip 

Since the three cases we have considered encompass all the possible values of $S(t,X(t,m_1))$ and $S(t,X(t,m_2))$ (up to swapping the roles of $m_1$ and $m_2$) we conclude that the final line of Equation \eqref{eq:3triangles} satisfies the further estimate 

\begin{equation*}
    \begin{split}
         \left|S(t,X(t,m_1))- S(t,X(t,m_2))\right| 
   & \leq 2k  + \left|\left(S(t,X(t,m_1))- k\right)_{+}- \left(S(t,X(t,m_2))- k\right)_{+}\right|\\[5pt]
   &\leq 2k + \frac{2C_3}{k}|m_1-m_2|^\eta.
    \end{split}
\end{equation*}

Thus, to conclude the argument of the spatial H\"older continuity, we recognise that the above estimate holds for any $k > 0 $.
Specifically, in choosing $k = \sqrt{C_3}|m_1-m_2|^\frac{\eta}{2}$, we obtain the following estimate which establishes the desired modulus of continuity.

\begin{equation}\label{eq:spatialholder}
    \begin{split}
         \left|S(t,X(t,m_1))- S(t,X(t,m_2))\right| 
   & \leq 4\sqrt{C_3}|m_1-m_2|^\frac{\eta}{2}.
    \end{split}
\end{equation}

To achieve the bound in the $t$ variable, consider points $(t_1,m), (t_2,m) \in (t_0,+\infty)\times(0,2)$.
Then, by the triangle inequality and Theorem \ref{apriori}, Point 3. it follows that

\medskip 

\begin{align*}
   & C_3|t_1-t_2|^\eta + \left|S(t_2,X(t_1,m)) -S(t_2,X(t_2,m)) \right|\\[5pt]
   & \quad \geq \left|S(t_1,X(t_1,m)) -S(t_2,X(t_1,m)) \right| + \left|S(t_2,X(t_1,m)) -S(t_2,X(t_2,m)) \right| \\[5pt]
    & \quad \geq \left|S(t_1,X(t_1,m)) -S(t_2,X(t_2,m)) \right|.
\end{align*}

\medskip 

Now, $S_t$ is strictly positive and hence the quantile function $X_t$ is bijective from $(0,2)$ to $\Omega$.
In particular, for each $\tau > 0 $ and $\bar{x}\in \Omega $, there exists a unique $\bar{m} \in (0,2)$ such that $X(\tau,\bar{m}) = \bar{x}$.

\medskip 

We apply this principle for the choice $\tau = t_2$ and $\bar{x} = X(t_1,m)$ to find $\bar{m} $ such that $X(t_1,m) = X(t_2,\bar{m})$.
Then, the above inequality reads 
\begin{align*}
   & C_3|t_1-t_2|^\eta + \left|S(t_2,X(t_2,\bar{m})) -S(t_2,X(t_2,m)) \right|\\[5pt]
    & \quad \geq \left|S(t_1,X(t_1,m)) -S(t_2,X(t_2,m)) \right|.
\end{align*}

Moreover, due to the established spatial H\"older regularity, it follows that 

\begin{align*}
   & C_3|t_1-t_2|^\eta +  4\sqrt{C_3}|m-\bar{m}|^\frac{\eta}{2}\\[5pt]
    & \quad \geq \left|S(t_1,X(t_1,m)) -S(t_2,X(t_2,m)) \right|.
\end{align*}

To conclude, recall that $m $ and $\bar{m}$ satisfy
\[
m = \int_0^{X(t_1,m)} S(t_1,x) \diff x ,\quad \bar{m} = \int_0^{X(t_2,\bar{m})} S(t_2,x) \diff x =  \int_0^{X(t_1,m)} S(t_2,x) \diff x
\]
and so 

\[ 
\left|m-\bar{m}\right| \leq \int_0^{X(t_1,m)}\left|S(t_1,x)- S(t_2,x) \right|\diff x  \leq C_3L|t_1-t_2|^\eta.
\]

By substituting the above estimate into the preceding inequality, it follows that
\begin{align*}
   & C_3|t_1-t_2|^\eta +  4L^\frac{\eta}{2}C_3^\frac{\eta+1}{2}\left|t_1-t_2\right|^\frac{\eta^2}{2}  \geq \left|S(t_1,X(t_1,m)) -S(t_2,X(t_2,m)) \right|
\end{align*}
which proves the desired time H\"older continuity, uniformly in space.

\bigskip

To conclude the claim, consider points $(t_1,m_1),(t_2,m_2)$.
Then, by introducing the intermediate point $(t_1,m_2)$, we control the modulus of continuity between $(t_1,m_1),(t_2,m_2)$ by using the spatial H\"older estimate between $(t_1,m_1)$ and $(t_1,m_2)$ and the temporal H\"older estimate between $(t_1,m_2)$ and $(t_2,m_2)$.
The total modulus of continuity may then by bounded by means of the triangle inequality. 
\end{proof}

\subsection{The Ole\u{\i}nik Estimate}
Here, we derive the dissipation inequality which facilitates the one-sided Lipschitz estimate for $u$.
Then, by showing that the subsequent differential inequality is a sub-solution to a Riccati equation and applying a comparison principle, we prove that Inequality \eqref{eq:oleinik2} holds uniformly with respect to the viscosity for solutions of System \eqref{eq:ecdid}.
In doing so, we use the following notation.
\begin{definition}
    Given a solution of System \eqref{eq:ecdid}:
      \begin{enumerate}[label = --]
    \item 
    Let $\text{\TH} \coloneqq \Theta\circ X $;
    \item 
   For each $\el > 0$, let $\mathcal{N}_\el\co [0,+\infty)\to\R $ denote a choice of map satisfying
   \[
  \mathcal{N}'_\el(s) = \frac{1}{ s^2g'(s)} = \frac{1}{ s^3f''(s)} = \frac{1}{\alpha s^{\alpha+1}}
   \]
   and $\caN_\el > 0$ on $(\el/2 , +\infty)$.
    \item 
    Let $\mathcal{H}\co C^1([0,+\infty) \times [0,2])\times  (0,+\infty) \times (0,2)\to \R$ denote the map given by
    \[
    \mathcal{H}[\varphi]\coloneqq \varphi^2\left(\tho ^3\partial_m u -\tho^4 u(1-u)\mathcal{N}_\el(\caS)\right).
    \]
    \end{enumerate}
\end{definition}

As presented in the introductory discussion, our plan is to study the dissipation of 

\medskip 

\[
\left(\max_{m\in [0,2]}\caH[\varphi]\right)_{+}
\]

\medskip 

for a suitably chosen cut-off function $\varphi$. 

\medskip 

To study this dissipation, we apply the so called \emph{envelope theorem} (for instance, see \cite[Lemma 3.5]{envelopehamilton}) and use the smoothness of $\caH$ to show that

\medskip 

\begin{align*}
\frac{d}{dt}
\left(\max_{m\in [0,2]}\caH[\varphi]\right)_{+}\bigg|_{t}
 \leq \frac{d}{dt}
\max\{\caH[\varphi],0\}\bigg|_{(t,m^*(t))}
\end{align*}

\medskip 

where $m^*(t)\in [0,2]$ denotes a choice of point which realises the maximum of $\caH[\varphi]_{+}(t)$.

\medskip 

Here, the function $\varphi = \varphi(t,m) $ will be chosen to act as a cut-off to avoid the degeneracy of the argument as $S\to 0$.
In particular, due to the uniform H\"older continuity of $S \circ X$, which was established in Proposition \ref{prop:lagrangeholder}, we can always choose $\varphi$ to be smooth function by applying a type of smooth Urysohn's lemma (for instance, see Lemma \ref{lemma:cutoff}).

\bigskip 

Furthermore, a key part of our argument is to utilise the optimality conditions satisfied by $\caH[\varphi]$ at an interior maximal point $(t,m^*(t))$ in order to bound the terms $\partial_{mm} u $ and $\partial_{mmm} u$, which appear in the dissipation, by lower order quantities.
The relevant bounds are as follows.

\subsubsection*{Optimality Conditions}

\begin{proposition}\label{prop:optimality}
    Let $\el,t_0 > 0$. 
   Consider a solution of System \eqref{eq:ecdid}, and let $\varphi \in  C^2([0,+\infty) \times [0,2];[0,1])$ satisfy
   \begin{enumerate}[label = --]
       \item $\varphi \equiv 0$ on the set $\{\caS < \el/2\}\cup \{t< t_0/2\}$,
        \item $\varphi \equiv 1$ on the set $\{\caS > \el \} \cap \{t > t_0\}$.
    \end{enumerate}
    Then, if $m\mapsto \caH [\varphi](t,m)$ achieves a maximum at $m^*(t) \in (0,2)$, there exists $C_9 > 0$ such that

    \medskip 
    
    \begin{align} 
    |\tho ^3\varphi^2\partial_{mm}u|\bigg|_{(t,m^*(t))} &\leq C_9\left(|\partial_m(\varphi^2 \tho^3)| +|\varphi^2\tho^3|\right)\left(1 + | \partial_m u|\right)\bigg|_{(t,m^*(t))}\label{opt1} \\[20pt]
    \tho ^3\varphi^2\partial_{mmm}u\bigg|_{(t,m^*(t))} & \leq C_9\left(|\partial_{mm}(\varphi^2 \tho^3)|+|\partial_m(\varphi^2 \tho^3)| +|\varphi^2\tho^3| +\frac{|\partial_m(\tho ^3\varphi^2)|^2}{|\tho ^3\varphi^2|} \right)\left(1 + | \partial_m u|\right)\bigg|_{(t,m^*(t))} \\[5pt]
    & + \varphi^2\tho^4u(1-u)\caN'_\el(\caS)\partial_{mm}\caS\bigg|_{(t,m^*(t))}.\label{opt2}
    \end{align}

    \medskip 
    
    \begin{enumerate}[label = --]
      \item 
   The size of $C_{9} > 0$ may be taken to depend only on $\alpha,\beta,\gamma,L,\el$ and $t_0$.
\end{enumerate}

\medskip 
Further, if $\alpha\geq 1$ and there exists $\Tilde{C}> 0$ such that 
\[
\e \|\partial_x r_0\|_{W^{1,\infty}(\Omega)} ,\quad \|S_0\|_{W^{1,\infty}(\Omega)} < \Tilde{C}
\]
then there exists $C_9 > 0$ such that the above optimality conditions hold independently of $t_0$, instead depending on $\Tilde{C}$.
\end{proposition}
\begin{proof}
Throughout the argument, we tacitly assume that all the functions are evaluated at the critical point $(t,m^*(t))$.

\medskip 

Since $m^*\in(0,2)$, $\caH$ satisfies the first order optimality condition:

\begin{align*}
    0 = \ & \partial_m \mathcal{H}[\varphi](t,m^*(t)) \\[5pt]
     = \ & \partial_m(\tho ^3\varphi^2)\left(\partial_m u - \tho u(1-u)\mathcal{N}_\el(\caS)\right) + \tho ^3\varphi^2\partial_{mm} u -\tho ^3\varphi^2\partial_m( \tho u(1-u)\mathcal{N}_\el(\caS)).
\end{align*}

\medskip 

Recall from Equality \eqref{eq:lagrangechain} that differentiation in the Lagrangian frame satisfies the chain rule $\partial_m = 1/\caS \cdot \partial_x$.
Then, by rearranging the first order optimality condition, it follows that 

\medskip 

\begin{equation}\label{eq:1dmmu}
\begin{split}
    \tho ^3\varphi^2\partial_{mm}u & = \tho ^3\varphi^2\partial_m( \tho u(1-u)\mathcal{N}_\el(\caS)) -  \partial_m(\tho ^3\varphi^2)\left(\partial_m u - \tho u(1-u)\mathcal{N}_\el(\caS)\right) \\[5pt]
    & =\tho ^3\varphi^2 u(1-u)\mathcal{N}_\el(\caS) \frac{\partial_x \Theta \circ X }{\caS} +  \tho ^4\varphi^2(1-2u)\mathcal{N}_\el(\caS)\partial_mu \\[5pt]
    & +  u(1-u)\tho^4\varphi^2\mathcal{N}'_\el(\caS)\frac{\partial_xS\circ X}{\caS} - \partial_m(\tho ^3\varphi^2)\left(\partial_m u - \tho u(1-u)\mathcal{N}_\el(\caS)\right).
\end{split}
\end{equation}

\medskip

Further, recognising that $ u \in (0,1)$ and that $\varphi$ is supported on the set $\{\caS \geq \el/2\}$ yields 

\medskip 

\begin{align*}
    |\tho ^3\varphi^2\partial_{mm}u| &
 \leq  (2/\el)|\tho ^3\varphi^2\mathcal{N}_\el(\caS)\partial_x \Theta \circ X| + \tho ^4\varphi^2|\mathcal{N}_\el(\caS)\partial_mu| \\[5pt]
    & +  (2/\el)\tho^4\varphi^2\mathcal{N}'_\el(\caS)|\partial_x S\circ X|
    + |\partial_m(\tho ^3\varphi^2)|\left(|\partial_m u| + |\tho\mathcal{N}_\el(\caS)|\right).
\end{align*}

\medskip 

Now, since $\caN_\el \in C^\infty(0,+\infty)$, it follows that there exists $c_1 > 0$, which depends only on $\el$ and the $L^\infty$ bound for $S$ derived in Theorem \ref{apriori}, Point 1. such that 
\[
\caN_\el(\caS), \mathcal{N}'_\el(\caS) < c_1
\]
on the support of $\varphi$.

\medskip 

Similarly, due to  Theorem \ref{apriori2}, Point 2, we can find $c_2 > 0 $ such that 
\[
|\partial_x S\circ X| < c_2
\]
on the support of $\varphi$.

\medskip 

In particular, by recalling Theorems \ref{apriori}  and \ref{apriori2}, it follows that $c_1,c_2 >0 $ may be taken to depend only on $\alpha,\beta,\gamma, L,\el$ and $t_0$, where, thanks to Theorem \ref{apriori2}, the dependence on $t_0$ may be replaced with $\Tilde{C}$ for suitably regular data.
Moreover, using these bounds to dominate the right hand side of Equality \eqref{eq:1dmmu} thus yields $c_3 > 0$ for which

\medskip 

\begin{equation}\label{eq:preopt1}
    |\tho ^3\varphi^2\partial_{mm}u| 
 \leq  c_3\left(|\partial_m(\varphi^2 \tho^3)| +|\varphi^2\tho^3|\right)\left(1 + | \partial_m u|\right).
\end{equation}

\medskip 

This is the first of the desired inequalities.
The second inequality arises from the second order optimality condition.
This reads:

\medskip 
\begin{align*}
     0 \geq \ & \partial_{mm} \mathcal{H}[\varphi](t,m^*(t)) \\[5pt]
     = \ & \partial_{mm}(\tho ^3\varphi^2)\left(\partial_m u - \tho u(1-u)\mathcal{N}_\el(\caS)\right) + 2 \partial_m(\tho ^3\varphi^2)\partial_{mm} u - 2\partial_m(\tho ^3\varphi^2)\partial_m( \tho u(1-u)\mathcal{N}_\el(\caS)) 
     \\[5pt]
     + \ &  \tho ^3\varphi^2\partial_{mmm} u -  \tho ^3\varphi^2\partial_{mm}( \tho u(1-u)\mathcal{N}_\el(\caS)).
\end{align*}

As before, we rearrange the inequality:
\medskip

\begin{align*}
 \tho ^3\varphi^2\partial_{mmm} u & \leq - \partial_{mm}(\tho ^3\varphi^2)\left(\partial_m u - \tho u(1-u)\mathcal{N}_\el(\caS)\right) - 2 \partial_m(\tho ^3\varphi^2)\partial_{mm} u     \\[5pt]
   & + 2\partial_m(\tho ^3\varphi^2)\partial_m( \tho u(1-u)\mathcal{N}_\el(\caS)) +  \tho ^3\varphi^2\partial_{mm}( \tho u(1-u)\mathcal{N}_\el(\caS)) 
\end{align*}

and expand the final term:

\medskip 

\begin{equation}\label{eq:2dmmmu}
\begin{split}
 \tho ^3\varphi^2\partial_{mmm} u & \leq - \partial_{mm}(\tho ^3\varphi^2)\left(\partial_m u - \tho u(1-u)\mathcal{N}_\el(\caS)\right) - 2 \partial_m(\tho ^3\varphi^2)\partial_{mm} u     \\[5pt]
   &  + 2\partial_m(\tho ^3\varphi^2)\partial_m( \tho u(1-u)\mathcal{N}_\el(\caS)) 
    \\[5pt]
    & + (1-2u) \tho ^4\varphi^2\mathcal{N}_\el(\caS) \partial_{mm}u  -  2\tho ^4\varphi^2\mathcal{N}_\el(\caS) |\partial_{m}u |^2    \\[5pt]
    & + u(1-u)\tho ^4\varphi^2\mathcal{N}_\el'(\caS)\partial_{mm}\caS + u(1-u)\tho ^4\varphi^2\mathcal{N}_\el''(\caS)|\partial_{m}\caS|^2  
    \\[5pt]
    & + 2\tho ^3\varphi^2(1-2u)\mathcal{N}_\el(\caS)\partial_{m}\tho \cdot \partial_m u  + 2\tho^3\varphi^2u(1-u)\mathcal{N}_\el'(\caS)\partial_{m}\caS \cdot \partial_m \tho
     \\[5pt]
     & + 2\tho ^4\varphi^2(1-2u)\mathcal{N}_\el'(\caS)\partial_{m}\caS \cdot \partial_m u + \tho ^3\varphi^2 u(1-u)\mathcal{N}_\el(\caS)\partial_{mm}\tho.
\end{split}  
\end{equation}

\medskip 

Recall from our estimation of the first order optimality condition that 
\[
\caN_\el(\caS), \mathcal{N}'_\el(\caS) < c_1
\]
on the support of $\varphi$. 
Similarly, we can choose a larger $c_1$ to further satisfy $\caN_\el''(\caS) < c_1$ on the support of $\varphi$. 

\bigskip 

Further, recall that 

\medskip

\[
\one_{\{\varphi > 0\}}|\partial_m \caS|\leq (2/\el)\one_{\{\varphi > 0\}}|\partial_x S\circ X| < (2/\el)c_2
\]

\medskip 

whilst 
\begin{equation}\label{eq:dmmtho}
\one_{\{\varphi > 0\}}|\partial_{mm}\tho| = \one_{\{\varphi > 0\}}\left|\frac{\partial_{xx}\Theta\circ X}{\caS^2}- \frac{\partial_x\Theta \circ X \cdot \partial_x S\circ X }{\caS^3}\right|.
\end{equation}

\medskip 

In particular, it follows from the above equality that exists $c_4> 0$, which depends only on $\el, c_2$ and $\beta$ such that 

\[
|\tho|, \quad \one_{\{\varphi > 0\}}|\partial_{m}\tho|, \quad \one_{\{\varphi > 0\}}|\partial_{mm}\tho|  < c_4.
\]
\medskip 

Using these constants to dominate the right hand side of Inequality \eqref{eq:2dmmmu}, it follows that
\begin{align*}
 \tho ^3\varphi^2\partial_{mmm} u & \leq |\partial_{mm}(\tho ^3\varphi^2)|\left(|\partial_m u| +  c_4c_1\right) + 2 |\partial_m(\tho ^3\varphi^2)||\partial_{mm} u|     \\[5pt]
   &  + 2c_4c_1|\partial_m(\tho ^3\varphi^2)|\left(|\partial_mu|+ 1 +2c_2/\el\right)
    \\[5pt]
    & + c_1\tho ^4\varphi^2|\partial_{mm}u| - \tho ^4\varphi^2\mathcal{N}_\el(\caS) |\partial_{m}u |^2    \\[5pt]
    & +u(1-u)\tho ^4\varphi^2\mathcal{N}_\el'(\caS)\partial_{mm}\caS  +(2/\el)^2c_2^2c_1\tho ^4\varphi^2 
    \\[5pt]
    & + (4/\el)c_1c_4c_2|\tho ^3\varphi^2|\left(|\partial_m u|+ c_4\right) + 3c_1c_4|\tho ^3\varphi^2|.
\end{align*}

 \medskip 
 
Now, recall that $\caN_\el$ was defined so that $\caN_\el > 0 $ on $(\el/2, +\infty)$ whilst, simultaneously $\varphi$ was chosen such to vanish for $\{\caS < \el/2\}$.
Consequently, the term 
\[
 - \tho ^4\varphi^2\mathcal{N}_\el(\caS) |\partial_{m}u |^2 
\]
which features in the above inequality is non-positive and can be discarded.
Moreover, by grouping terms and aggregating the constants in the above inequality, we find $c_5> 0$ (which depends only on $c_1,\dots,c_4$ and $\el$) such that

\medskip 

\begin{align*}
 \tho ^3\varphi^2\partial_{mmm} u & \leq c_5\left(|\partial_m(\tho ^3\varphi^2)| +|\partial_{mm}(\tho ^3\varphi^2)|+ |\tho ^3\varphi^2|\right)\left(|\partial_m u| +1\right) \\[5pt] &+ c_5\left(|\tho ^4\varphi^2| + |\partial_m(\tho ^3\varphi^2)|\right)|\partial_{mm} u|     \\[5pt]
    & +u(1-u)\tho ^4\varphi^2\mathcal{N}_\el'(\caS)\partial_{mm}\caS \\[5pt]
    & = c_5\left(|\partial_m(\tho ^3\varphi^2)| +|\partial_{mm}(\tho ^3\varphi^2)|+ |\tho ^3\varphi^2|\right)\left(|\partial_m u| +1\right) \\[5pt] &
    + c_5\left(|\tho| + \frac{|\partial_m(\tho ^3\varphi^2)|}{|\tho ^3\varphi^2|}\right)|\tho ^3\varphi^2||\partial_{mm} u| \\[5pt]
    & +u(1-u)\tho ^4\varphi^2\mathcal{N}_\el'(\caS)\partial_{mm}\caS.
\end{align*}

\medskip 

Lastly, we use Inequality \eqref{eq:preopt1} to bound the expression $|\tho ^3\varphi^2||\partial_{mm} u| $ which appears in the penultimate line of the above inequality.
\begin{align*}
     \tho ^3\varphi^2\partial_{mmm} u & \leq c_5\left(|\partial_m(\tho ^3\varphi^2)| +|\partial_{mm}(\tho ^3\varphi^2)|+ |\tho ^3\varphi^2|\right)\left(|\partial_m u| +1\right) \\[5pt] &
    + c_3c_5\left(|\tho| + \frac{|\partial_m(\tho ^3\varphi^2)|}{|\tho ^3\varphi^2|}\right) \left(|\partial_m(\varphi^2 \tho^3)| +|\varphi^2\tho^3|\right)\left( | \partial_m u|+1\right) \\[5pt]
    & +u(1-u)\tho ^4\varphi^2\mathcal{N}_\el'(\caS)\partial_{mm}\caS.
    \end{align*}
We thereby conclude the proof by aggregating the constants in the above, by which we deduce that
\begin{align*}
     \tho ^3\varphi^2\partial_{mmm} u & \leq c_5\left((1+c_3 + c_4)|\partial_m(\tho ^3\varphi^2)| +|\partial_{mm}(\tho ^3\varphi^2)|+ (1+ c_4)|\tho ^3\varphi^2| + c_3\frac{|\partial_m(\tho ^3\varphi^2)|^2}{|\tho ^3\varphi^2|}\right)\left(|\partial_m u| +  1 \right)  \\[5pt]
    & +u(1-u)\tho ^4\varphi^2\mathcal{N}_\el'(\caS)\partial_{mm}\caS.
    \end{align*}
In particular, our choice of $c_1,\dots,c_5$ depended only on $\alpha,\beta,\gamma,L,\el$ and $t_0$ with the appropriate extension to the case $t_0 = 0$ being facilitated by applying Theorem \ref{apriori2} and assuming regular initial data as specified in the statement of the proposition.
\end{proof}

\bigskip

\subsubsection*{The Dissipation Inequality}

Now, we are ready to prove the main dissipation inequality.
To do so, our guiding methodology is precisely in the spirit of the method for homogeneous scalar laws and can be described as follows: 

\begin{itemize}
    \item Dissipating $\caH[\varphi]$ will produce a coercive term which is comparable to $-(\caH[\varphi])^2$ along with several other terms which are comparable to $\caH[\varphi]$, $ \partial_m\caH[\varphi]$ and $\partial_{mm}\caH[\varphi]$.
    \item The dissipation is evaluated at the specific point which realises the maximum of $\caH[\varphi]$ and so it is possible to use the first and second order optimality conditions derived in the previous proposition to control the terms which are comparable to $\partial_m\caH[\varphi]$ and $\partial_{mm}\caH[\varphi]$.
    \item  
By applying an $L^2$-Young's Inequality, the terms which are comparable $\caH[\varphi]$ can then be dominated by the coercive term (which we recall behaves like $-\caH[\varphi]^2$).
\end{itemize}

\medskip 

Secondly, in deriving this dissipation inequality, we assume that the quantities 
  \[ 
  \left\|\sqrt{\e |\partial_x(U_1-U_2)|}\right\|_{W^{1,\infty}(\Om)}  
    \]
and 
\[
\sqrt{\e} \|\partial_x r_0\|_{W^{1,\infty}(\Omega)} 
\]
are bounded independently of $\e$.

\medskip 

Moreover, since each of these quantities is weighted by the viscosity parameter $\e$, we can find an approximating sequence of data such that the above quantities vanish in the limit as $\e \to 0$ for any choice of data which satisfies our standing hypotheses.
In essence, these bounds are for free.

\medskip

\begin{thm}\label{thm:Hinequality}
   Let $\el, t_0 > 0$, consider a solution of System \eqref{eq:ecdid}, and let $\varphi \in  C^2([0,+\infty) \times [0,2];[0,1])$ be a cut-off function such that
   \begin{enumerate}[label = --]
       \item $\varphi \equiv 0$ on the set $\{\caS < \el/2\}\cup \{t < t_0/2\}$,
        \item $\varphi \equiv 1$ on the set $\{\caS > \el \} \cap \{t > t_0\}$,
        \item 
        The norms $\|\varphi\|_{C^2([0,+\infty) \times [0,2])}$ and $\|\sqrt{\varphi}\|_{C^2([0,+\infty) \times [0,2])}$
        depend only on the distance between the sets 
        \[
        \{\caS = \el/2\}\cup \{t = t_0/2\}
        \text{ and } 
        \{\caS > \el \} \cap \{t > t_0\}.\]
   \end{enumerate}
For the construction of such a cut-off function, see Lemma \ref{lemma:cutoff}.

\medskip 

    Further, assume that 

    \[
    \left\|\sqrt{|\partial_x(U_1-U_2)|}\right\|_{W^{1,\infty}(\Om)}  < \frac{\beta}{\sqrt{\e}}
    \]

    \medskip 
    
    for the same $\beta > 0 $ as chosen in our standing hypotheses.
   \medskip 
   
   Then there exist $C_{10},C_{11} > 0$ and $\xi \in L^2_{loc}([t_0,+\infty))$ such that
   
   \bigskip 
   \begin{equation}\label{eq:Hdissipation}
        \frac{d}{dt}\left[\left(\max_{m\in[0,2]}\mathcal{H}[\varphi]\right)_{+}\right]\bigg|_{t} \leq C_{10}(1 +\e|\xi|^2(t)) -C_{11}\left(\max_{m\in[0,2]}\mathcal{H}[\varphi]\right)_{+}^2\bigg|_{t}
   \end{equation}

   \bigskip 
   
   for every $t > t_0$.
\begin{enumerate}[label = --]
    \item 
   The size of $C_{10},C_{11} > 0$ may be taken to depend only on $\alpha,\beta,\gamma,L,\el$ and $t_0$.
    \item 
   For each $t_1 > t_0 > 0$, the size of $\|\xi\|_{L^2(t_0,t_1)}$  may be taken to depend only on $\alpha,\beta,\gamma,L,\el,t_0,$ and $|t_0-t_1|$. 
\end{enumerate}

\medskip 
Further, if $\alpha\geq 1$ and there exists $ \Tilde{C} > 0,$ such that 
\[
\sqrt{\e} \|\partial_x r_0\|_{W^{1,\infty}(\Omega)} ,\quad \|S_0\|_{W^{1,\infty}(\Omega)} < \Tilde{C}
\]
then $C_{10}$ and $C_{11} > 0$ may be taken to depend on $\Tilde{C}$ instead of $t_0$.

\medskip

\end{thm}
\begin{proof}
To begin, we recall the \emph{Envelope Theorem} (for instance, see \cite[Lemma 3.5]{envelopehamilton}) which states that, given $\zeta \in C^1((0,+\infty)\times[0,2])$, the map
\[
t\mapsto \max_{m\in[0,2]}\zeta(t,m)
\]
is Lipschitz continuous and satisfies the inequality 
\[
\frac{d}{dt} \max_{m\in[0,2]}\zeta(t,m) \leq \sup_{m^*\in M_t}\partial_t \zeta(t,m^*),  \quad \quad M_t \coloneqq \left\{m^*\in [0,2]\ \bigg| \  \zeta(t,m^*)  =  \max_{m\in[0,2]}\zeta(t,m) \right\}
\] 
for almost every $t > 0$.

\medskip 

Further, given $\zeta_1,\zeta_2\in C^{0,1}(0,+\infty)$, we recall that the map
\[
t\mapsto \max\{\zeta_1(t),\zeta_2(t)\}
\]
is also Lipschitz continuous 
and satisfies the following equality for almost every $t > 0$.
\[
\frac{d}{dt}\max\{\zeta_1,\zeta_2\} = \one_{\{\zeta_1 \geq\zeta_2\}}\frac{d}{dt}\zeta_1 + \one_{\{\zeta_2 > \zeta_1\}}\frac{d}{dt}\zeta_2.
\]

\medskip 

Subsequently, we apply the envelope Theorem to the function $\caH[\varphi]$. 
In particular, for almost every $t > 0$, there exists $m^*(t)$ which realises the maximum of $\caH_t[\varphi_t]$ such that 
\[
\frac{d}{dt} \max_{m\in[0,2]}\caH[\varphi](t,m) \leq \partial_t \caH[\varphi](t,m^*(t))  
\] 
Next, we use the aforementioned result concerning the derivative of the maximum to assert that the positive part of the maximum of $\caH[\varphi]$ is differentiable for almost every $t > 0$ and satisfies 
\begin{equation}\label{eq:envelope}
    \frac{d}{dt} \left[\max_{m\in[0,2]}\caH[\varphi](t,m)\right]_{+} \leq \partial_t \caH[\varphi](t,m^*(t))  \one_{\{ \caH[\varphi](t,m^*(t)) > 0\}}
\end{equation}

at almost every point of differentiability.

\medskip 

Due to the above formula, one need only consider the setting for which $m^*(t) \in (0,2)$ - that is to say, where the maximum is achieved in the interior.
This is important since it allows us to use the optimality inequalities proven in Proposition \ref{prop:optimality}.
Indeed, suppose by contradiction that $m^*(t) \in \{0,2\}$ and that 
\[
\caH[\varphi](t,m^*(t))  > 0.
\]
Then, by the boundary condition established in Proposition \ref{propn:ulagrange} we know that $\partial_m u(t,m^*(t)) = 0 $.
Moreover, since we assumed that $\caN_\el > 0$ on $(\el/2, +\infty)$ and that $\varphi$ vanishes on $\{\caS \leq \el/2\}$ it follows that 

\medskip 

\[
    \mathcal{H}[\varphi](t,m^*(t)) = -\varphi^2\tho^4 u(1-u)\mathcal{N}_\el(\caS)  \leq 0
\]

\medskip 

which contradicts our assumed strict positivity of $\caH[\varphi](t,m^*(t)) $. 
Thus, we conclude that a strictly positive maximum of $\caH[\varphi]$ can only be achieved on the interior of the domain.

\bigskip

Proceeding with Equality \eqref{eq:envelope} in mind, we now calculate the time derivative of $\caH[\varphi]$.

\medskip 

\begin{align*}
   \partial_t\mathcal{H}[\varphi] & = \partial_t \left[\varphi^2\left(\tho ^3\partial_m u -\tho^4 u(1-u)\caN_{\el}(\caS)\right)\right] \\[5pt]
   & = 2  \varphi\partial_t \varphi\left(\tho ^3\partial_m u -\tho^4 u(1-u)\caN_{\el}(\caS)\right) + \varphi^2\left(\partial_t\tho ^3\partial_m u -\partial_t\tho^4 u(1-u)\caN_{\el}
   (\caS)\right)
   \\[5pt]
   & + \varphi^2\left(\underbrace{\tho ^3\partial_t\partial_m u}_{\eqqcolon I} -\underbrace{\tho^4 u(1-u)\caN_{\el}'(\caS)\partial_t\caS}_{\eqqcolon II}  - \underbrace{\tho^4 (1-2u)\caN_{\el}(\caS)\partial_tu}_{\eqqcolon III}   \right).
\end{align*}

\medskip 

To begin, we focus on estimating the three numeraled terms which feature in the last line of the above equality, using Proposition \ref{propn:ulagrange} to express $\partial_t u$.

\begin{align*}
    I =\tho ^3\partial_t\partial_m u &= \tho ^3\partial_{mm}(u(1-u)\caS \tho) + \e \tho^3\partial_{mm}(\caS^2\partial_m u)\\[5pt]
    &=\tho^4u(1-u)\partial_{mm}\caS  + 2\tho^3u(1-u)\partial_{m}\caS\cdot\partial_m\tho + 2(1-2u)\tho^4\partial_{m}\caS\cdot \partial_m u\\[5pt]
    &+(1-2u)\caS\tho^4\partial_{mm}u -2\caS\tho^4|\partial_{m}u|^2 + 2(1-2u)\caS\tho^3\partial_{m}u \cdot\partial_m\tho 
    \\[5pt]
   & +\tho^3u(1-u)\caS\partial_{mm}\tho   \\[5pt]
   & +\e \caS^2\tho^3\partial_{mmm}u + 2\e\tho^3 \partial_m\caS^2\cdot \partial_{mm}u  + \e\tho^3 \partial_m u \cdot \partial_{mm}\caS^2.
\end{align*}

\medskip 

In the above expansion, the term $-2\caS\tho^4|\partial_{m}u|^2 $ has a negative sign. 
This is the term that which allows us to close the energy dissipation argument.
On the other hand, by evaluating the expression $\caH$ at its maximum and exploiting the optimality conditions from Proposition \ref{prop:optimality}, we will be able to express the second order term $(1-2u)\caS\tho^4\partial_{mm}u$ and the third order term $\e \caS^2\tho^3\partial_{mmm}u$ using only first order quantities. 

\bigskip

We now expand term $II$, using Proposition \ref{propSlagrange} to express $\partial_t \caS$.

\begin{align*}
    II & = \tho^4 u(1-u)\caN_{\el}'(\caS)\partial_t\caS \\[5pt]
    & = \tho^4u(1-u)\caN_{\el}'(\caS) \left[\caS^2\left(\partial_{mm}g_\e(\caS) + \partial_m (\bs{v}_S\circ X)\right)\right]
     \\[5pt]
    & = \tho^4u(1-u) \caN_{\el}'(\caS) \caS^2g'_\e(\caS)\partial_{mm}\caS + \tho^4u(1-u)\caN_{\el}'(\caS) \caS^2g''_\e(\caS) |\partial_{m}\caS|^2  \\[5pt]
    & + \tho^4u(1-u)\caN_{\el}'(\caS) \caS^2 \partial_m(u\tho + \partial_x V_2\circ X).
\end{align*}

\medskip 

By using our choice of $\caN_{\el}$ along with the equality $g'_\e = g' + \e $, we have

\medskip 

\begin{align*}
    II &  = \tho^4u(1-u)\partial_{mm}\caS + \e \tho^4u(1-u) \caN_{\el}'(\caS) \caS^2\partial_{mm}\caS +  (\alpha-1)(1 /\caS)\tho^4u(1-u)|\partial_{m}\caS|^2  \\[5pt]
    & + \tho^5u(1-u)\caN_{\el}'(\caS)\caS^2\partial_mu + \tho^4u^2(1-u)\caN_{\el}'(\caS) \caS^2\partial_m\tho  + \tho^4u(1-u)\caN_{\el}'(\caS)\caS\partial_{xx} U_2\circ X.
\end{align*}

\medskip 

Upon subtraction, the second order term $\tho^4u(1-u)\partial_{mm}\caS $ in $II$ will cancel with the matching term in $I$. 
The remaining second order contribution will be absorbed by using the optimality conditions. 

\bigskip 

Thirdly, we expand $III$.

\begin{align*}
    III &= \tho^4 (1-2u)\caN_{\el}(\caS)\partial_tu\\[5pt]
    &= \tho^4 (1-2u)\caN_{\el}(\caS)\partial_m(u(1-u)\caS\tho) + \e \tho^4 (1-2u)\caN_{\el}(\caS)\partial_m(\caS^2\partial_m u)
    \\[5pt]
    & = \tho^5 (1-2u)^2\caN_{\el}(\caS)\partial_m u + \tho^5 (1-2u)u(1-u)\caN_{\el}(\caS)\partial_m \caS + \tho^4 (1-2u)u(1-u)\caN_{\el}(\caS)\caS\partial_m\tho\\[5pt]
    &+ \e \tho^4 (1-2u)\caN_{\el}(\caS)\partial_m\caS^2\cdot \partial_m u + \e \tho^4 (1-2u)\caN_{\el}(\caS)\caS^2\partial_{mm} u.
\end{align*}

\bigskip 

As in the proof of Proposition \ref{prop:optimality}, we recognise that, consequent to Theorem \ref{apriori2}, there exists a constant $c_1$, whose size depends only on $\alpha,\beta,\gamma,L,\el$ and $t_0$ such that 
\[
|\partial_xS \circ X| < c_1.
\]
Further, due to Theorem \ref{apriori2}, the dependence of $c_1$ on $t_0$ can also be replaced with $\Tilde{C}$ if the initial data is appropriately regular. 

\medskip

Also, since $\varphi$ vanishes on the set $\{\caS < \el/2\} \cup \{t < t_0/2\} $, we can choose a larger $c_1 > 0$ (which has the same dependence) such that all the following quantities are bounded uniformly by $c_1$ on the support of $\varphi$.
\[
|\caS|, \quad |\caN_\el(\caS)|, \quad |\caN_\el'(\caS)|, \quad |\caN_\el''(\caS)|,\quad  |\partial_m\caS|, \quad |\tho|, \quad |\partial_m\tho|, \quad |\partial_{mm}\tho|, \quad |\partial_{xx}U_2 \circ X|.
\]
In particular, we recall that the term $|\partial_{mm}\tho|$ can be bounded by using Equation \eqref{eq:dmmtho}.

\bigskip 

Now: using $c_1$ to estimate the aforementioned quantities; using $\el/2$ as a lower bound for $\caS$ on the support of $\varphi$; and using that $u \in [0,1]$, it follows that $\varphi^2I$ satisfies the upper bound:

\begin{align*}
    \varphi ^2 I 
    &\leq \varphi^2\tho^4u(1-u)\partial_{mm}\caS  + 2c_1^2\varphi^2|\tho^3| + 2c_1^2\varphi^2|\tho^3||\partial_m u|\\[5pt]
    &+c_1\varphi^2\tho^4|\partial_{mm}u| -\el\varphi^2\tho^4|\partial_{m}u|^2 + 2c_1^2\varphi^2|\tho^3||\partial_{m}u|
    \\[5pt]
   & +c_1^2\varphi^2|\tho^3|  \\[5pt]
   & +\e \varphi^2\caS^2\tho^3\partial_{mmm}u + 2\e\varphi^2\tho^3 \partial_m\caS^2\cdot \partial_{mm}u  + \e\varphi^2\tho^3 \partial_m u \cdot \partial_{mm}\caS^2
    \\[5pt]
   & =  \varphi^2\tho^4u(1-u)\partial_{mm}\caS  + 3c_1^2\varphi^2|\tho^3| + 4c_1^2\varphi^2\tho^3|\partial_m u|\\[5pt]
    &+c_1\varphi^2\tho^4|\partial_{mm}u| -\el\varphi^2\tho^4|\partial_{m}u|^2 \\[5pt]
   & +\e \varphi^2\caS^2\tho^3\partial_{mmm}u + 2\e c_1^2\tho^3\varphi^2|\partial_{mm}u| + \e\tho^3\varphi^2 \partial_m u \cdot \partial_{mm}\caS^2.
\end{align*}

\medskip 

Similarly, $\varphi^2 II$ satisfies the lower bound:

\begin{align*}
   - \varphi^2II  & \leq  -\varphi^2\tho^4u(1-u)\partial_{mm}\caS - \e \varphi^2\tho^4u(1-u) \caN_{\el}'(\caS) \caS^2\partial_{mm}\caS \\[5pt]
    & +  c_1^2\varphi^2\tho^4 |\alpha-1|(2 /\el) + c_1^3\varphi^2|\tho^3||\partial_mu| + 3c_1^4\varphi^2\tho^4,
\end{align*}

\medskip

and $\varphi^2 III$ admits the lower bound:

\begin{align*}
 -\varphi^2III &\leq c_1^3\varphi^2\tho^3 |\partial_m u| + c_1^2\tho^4\varphi^2 +c_1^3\varphi^2\tho^4 \\[5pt]
    & +\e c_1^3\varphi^2\tho^3 |\partial_m u| + \e c_1^3\tho^4\varphi^2|\partial_{mm} u|.
\end{align*}

 \medskip 

 By considering the summation of the above three inequalities, one observes that the term 
 \[
 \varphi^2\tho^4u(1-u)\partial_{mm}\caS,
 \]
 which appears in both $I$ and $II$, cancels out.
 Hence, in summing the above inequalities and collecting like terms, we surmise that there exists  $c_2 > 0$, which depends only on $\alpha, \el $ and $c_1$, such that

 \begin{align*}
     \varphi^2(I -II - III) &\leq c_2\varphi^2|\tho^3|(1 + |\partial_m u |) -\el\varphi^2\tho^4|\partial_{m}u|^2  +c_2\varphi^2\tho^3|\partial_{mm}u| \\[5pt]
      &+\e \varphi^2\caS^2\tho^3\partial_{mmm}u + \e\varphi^2\tho^3 \partial_m u \cdot \partial_{mm}\caS^2 \\[5pt]
      &- \e \varphi^2\tho^4u(1-u) \caN_{\el}'(\caS) \caS^2\partial_{mm}\caS.
 \end{align*}

\medskip 

So far we have not used that the optimality conditions for $\caH[\varphi]$, we do this now.
In particular, for the remainder of the proof we tacitly consider that our expressions will be evaluated at $(t,m^*(t))$ which is the point that realises Inequality \eqref{eq:envelope} for almost every $t  > 0$.
Then, thanks to the optimality conditions, Inequality \eqref{opt1} and Inequality \eqref{opt2}, we obtain the bounds

\medskip 

\[
c_2\varphi^2\tho^3|\partial_{mm}u| \leq c_2C_9\left(|\partial_m(\varphi^2 \tho^3)| +|\varphi^2\tho^3|\right)\left(1 + | \partial_m u|\right)
\]
and 
\begin{align*}
\e \varphi^2 \caS^2\tho^3\partial_{mmm}u & \leq \e \caS ^2 C_9\left(|\partial_{mm}(\varphi^2 \tho^3)|+|\partial_m(\varphi^2 \tho^3)| +|\varphi^2\tho^3|  +\frac{|\partial_m(\tho ^3\varphi^2)|^2}{|\tho ^3\varphi^2|} \right)\left(1 + | \partial_m u|\right) \\[5pt]
& + \e \varphi^2\tho^4u(1-u)\caN'_\el(\caS)\caS^2\partial_{mm}\caS.
\end{align*}

\medskip 

Substituting the above inequalities into the above bound for $\varphi^2(I -II - III)$ we observe that the term 
\[
\e \varphi^2\tho^4u(1-u)\caN'_\el(\caS)\caS^2\partial_{mm}u\]
cancels out. 
Moreover, in collecting the constants, it follows that there exists $c_3 > 0$ which depends only on $C_9,c_2$ and $c_1$ such that 

\begin{equation}\label{eq:I-II-III}
\begin{split}
     \varphi^2(I -II - III) &\leq c_3\left(|\varphi^2\tho^3|+|\partial_m(\varphi^2 \tho^3)|+ \e|\partial_{mm}(\varphi^2 \tho^3)|  +\e \frac{|\partial_m(\tho ^3\varphi^2)|^2}{|\tho ^3\varphi^2|} \right)\left(1 + | \partial_m u|\right) \\[5pt]
       &-\el\varphi^2\tho^4|\partial_mu|^2 + \e\varphi^2\tho^3 \partial_m u \cdot \partial_{mm}\caS^2.
\end{split}
\end{equation}
Further in the proof, we apply an $L^2$-Young's Inequality to the above expression so that the the first order term in the first line can be absorbed by the coercive term 
\[
- \el\varphi^2\tho^4|\partial_mu|^2.
\]
Thus, to establish the desired bound for the term $\varphi^2(I - II -III)$, it is left to address the object

\medskip 

\[
\e\varphi^2\tho^3 \partial_m u \cdot \partial_{mm}\caS^2 =  2\e\underbrace{\varphi^2\tho^3 \partial_m u |\partial_{m}\caS|^2}_{\eqqcolon IV}  + 2\e \underbrace{\varphi^2\tho^3 \partial_m u \cdot \caS\partial_{mm}\caS}_{\eqqcolon V} 
\]

\medskip 

which has arisen due to the non-linearity of the diffusion.

\medskip 

First, due to the previously established estimate for $\partial_m\cas$, it follows that 

\medskip

\begin{equation}\label{eq:IV}
    2 \e IV \leq 2\e c_1^2\varphi^2|\tho^3||\partial_m u|.
\end{equation}

\medskip 

Then, we recall Proposition \ref{propSlagrange} which allows us to write 

\medskip 

\[
\partial_t \caS = \caS^2\left(\partial_{mm}g_\e(\caS) + \partial_m (\bs{v}_S\circ X)\right)
\]

\medskip 

and hence, by rearranging the above inequality and using our established bounds, it follows that 

\medskip 

\begin{align*}
\tho^3\varphi^2 \partial_{mm}\caS\cdot\partial_m u & = \tho^3\varphi^2\left(\frac{\partial_t \caS}{\caS^2 g'_\e(\caS)} - \frac{g''(\caS)}{g'_\e(\caS)}|\partial_m\caS|^2 -\frac{1}{g'_\e(\caS)}\left(\partial_m u \tho + u \partial_m \tho + (1/\caS)\partial_{xx} U\circ X\right)\right)\cdot \partial_m u
\\[5pt] & \leq \varphi^2(2/\el)^2c_1|\tho^3||\partial_t \caS||\partial_m u | + c_1^3\varphi^2|\tho^3||\partial_m u | -\frac{1}{g'_\e(\caS)}|\partial_m u |^2\tho^4 \varphi^2 + c_1^2(1+(2/\el))\varphi^2|\tho^3||\partial_m u |.
\end{align*}

\medskip

In particular, since $g_\e$ is an increasing function, the contribution 
\[
-\frac{1}{g'_\e(\caS)} \varphi^2\tho^4|\partial_m u|^2
\]

which features in right hand side of the above inequality is non-positive.

\medskip 

On the other hand, we bound the term $|\partial_t \caS |$ on the support of $\varphi$ by using Proposition \ref{lemma:polynomialdecay}.
Specifically, this proposition asserts that there exists $\xi\in L^2_{loc}([t_0,+\infty))$, such that 

\medskip 

\[
\e \|\partial_t \caS(t) \one_{\{\caS_t > \el/2 \}} \|_{L^\infty(\Omega)}\leq \sqrt{\e}\xi(t).
\]

and hence 

\begin{equation}\label{eq:annoyingterm}\begin{split}
   2\e V & \leq  2\varphi^2|\tho^3|c_1\left(\sqrt{\e} (2/\el)^2\xi|\partial_m u | + 2\e(c_1^2+(c_1/\el))|\partial_m u |\right).  
\end{split}
\end{equation}

\medskip 

In particular, due to Proposition \ref{lemma:polynomialdecay}, we remark that, for each $t_1 > t_0 > 0$, the quantity
\[
\|\xi\|_{L^2(t_0,t_1)}
\]
is independent of $\e$, depending only on $t_0, \alpha,\beta,\gamma, L, \el$ and $|t_1-t_0|$.

\medskip 

Subsequently, aggregating Inequalities \eqref{eq:IV} and \eqref{eq:annoyingterm} with Inequality \eqref{eq:I-II-III}, we conclude that there exists $c_4 > 0 $, which depends only on $c_1,c_3$ and $\el$, such that

\begin{equation*}
\begin{split}
     \varphi^2(I -II - III) &\leq c_4\left(\left(1+ \sqrt{\e}|\xi|\right)|\varphi^2\tho^3|+|\partial_m(\varphi^2 \tho^3)|  + \e|\partial_{mm}(\varphi^2 \tho^3)| +\e \frac{|\partial_m(\tho ^3\varphi^2)|^2}{|\tho ^3\varphi^2|}\right)\left(1 + | \partial_m u| \right) \\[5pt]
       &-\el\varphi^2\tho^4|\partial_mu|^2
\end{split}
\end{equation*}

\medskip 

whereby applying an $L^2$-Young's Inequality to bound the linear first order term by the negative quadratic term will facilitate our desired estimate. 
Moreover, by recalling the dependencies of $c_1$ and $c_3$ it follows that $c_4$ can be chosen to depend only $\alpha,\beta,\gamma,L,\el$ and $t_0$ with the dependency on $t_0$ replaced with $\tilde{C}$ for appropriately regular initial data.
That said, before making this calculation, we work to establish similar inequalities for the other two terms which were produced in calculating $\partial_t\caH[\varphi]$.

\medskip 

In particular, for these terms, it holds that  
 \medskip 
 
\begin{equation}\label{eq:phidtphi}
    2  \varphi\partial_t \varphi\left(\tho ^3\partial_m u -\tho^4 u(1-u)\caN_{\el}(\caS)\right)  \leq 2|\partial_t\varphi||\varphi\tho^3|\left(|\partial_m u| + c_1^2\right).
\end{equation}
 
\medskip 

and

\[
 \varphi^2\left(\partial_t\tho ^3\partial_m u -\partial_t\tho^4 u(1-u)\caN_{\el}
   (\caS)\right) \leq 3\varphi^2\tho^2|\partial_t\tho| \left(|\partial_m u| + c_1^2\right).
\]

\medskip

Moreover, the object $\partial_t\tho$ satisfies 

\medskip 

\[
\partial_t\tho = \partial_t X \cdot \partial_{x}\Theta \circ X = -\frac{Q \circ X }{\caS } \cdot \partial_{x}\Theta \circ X
\]

\medskip 

and so, by the bound established for $Q$ in Theorem \ref{apriori2}, it follows that there exists $c_5$ depending only on $\alpha,\beta,\gamma,\el,L$ and $t_0$ (where we can replace $t_0$ with $\tilde{C}$ for regular inital data)
such that 

\medskip 

\[
 \varphi^2\left(\partial_t\tho ^3\partial_m u -\partial_t\tho^4 u(1-u)\caN_{\el}
   (\caS)\right) \leq 3\varphi^2\tho^2|\partial_t\tho| \left(|\partial_m u| + c_1^2\right) \leq c_5\varphi^2\tho^2\left(|\partial_m u| + c_1^2\right).
\]

\medskip 

Finally then, by summing the above with \eqref{eq:I-II-III} and \eqref{eq:phidtphi}, it follows that 

\vspace{1em}

\begin{equation}\label{eq:tosubstitute}
\begin{split}
\partial_t\caH[\varphi]\bigg|_{(t,m^*(t))} & \leq c_6\left(\left(1+ \sqrt{\e}|\xi|\right)|\varphi^2\tho^3|+|\partial_t\varphi||\varphi\tho^3|+|\varphi^2\tho^2| + |\partial_m(\varphi^2 \tho^3)|\right)\left(1 + | \partial_m u| \right) \\[5pt]
&+\e c_6 \left(\frac{|\partial_m(\tho ^3\varphi^2)|^2}{|\tho ^3\varphi^2|} + |\partial_{mm}(\varphi^2 \tho^3)|\right) \left(1 + | \partial_m u| \right)  -\el\varphi^2\tho^4|\partial_mu|^2
\end{split}
\end{equation}

for a constant $c_6 > 0$ which depends only on $c_1,c_4$ and $c_5$. 

\bigskip 

We now use an $L^2$-Young's Inequality to bound the two first order terms in the previous inequality. 
To bound the first order term in the first line of Inequality \eqref{eq:tosubstitute}, we write 

\medskip 

\begin{align*}
     & \frac{2c_6}{\sqrt{\el}\varphi\tho^2} \left(\left(1+ \sqrt{\e}|\xi|\right)|\varphi^2\tho^3|+|\partial_t\varphi||\varphi\tho^3|+|\varphi^2\tho^2| + |\partial_m(\varphi^2 \tho^3)|\right)\cdot \frac{1}{2}\sqrt{\el}\varphi\tho^2 | \partial_m u|
    \\[5pt]
    &
    \leq \frac{2c_6^2}{\el\varphi^2\tho^4} \left(\left(1+ \sqrt{\e}|\xi|\right)|\varphi^2\tho^3|+|\partial_t\varphi||\varphi\tho^3|+|\varphi^2\tho^2| + |\partial_m(\varphi^2 \tho^3)|\right)^2 + \frac{1}{8}\el\varphi^2\tho^4|\partial_mu|^2
    \\[5pt]
    &
    = \frac{2c_6^2}{\el} \left(\left(1+ \sqrt{\e}|\xi|\right)|\varphi\tho|+|\partial_t\varphi||\tho|+|\varphi| + 2|\tho\partial_m\varphi| + 3|\varphi \partial_m\tho|\right)^2 + \frac{1}{8}\el\varphi^2\tho^4|\partial_mu|^2
\end{align*}

\medskip 

Then, we recall that $\varphi$ was chosen such that 
\[
\|\varphi\|_{C^2((0,+\infty)\times\Omega)}
\]
depends only on the distance between the sets $\{\caS = \el/2\}\cup \{t = t_0/2\} $ and  $\{\caS > \el \} \cap \{t > t_0\}$. 
In particular, it follows from the H\"older continuity of $\caS$ which was established in Proposition \ref{prop:lagrangeholder} that this distance can be bounded uniformly from below.
Hence, there exists a constant $c_7 > 0$, whose size depends only on $\alpha,\beta,\gamma,L$ and $t_0$ (or $\Tilde{C}$ for regular initial data), such that 
\[
\|\varphi\|_{C^2((0,+\infty)\times\Omega)} < c_7.
\]

Moreover, in bounding the final line of the above inequality, we can find $c_8 > 0$ depending only on $c_1,c_6,c_7$ and $\el$ such that 

\medskip 

\begin{align*}
     & \frac{2c_6}{\sqrt{\el}\varphi\tho^2} \left(\left(1+ \sqrt{\e}|\xi|\right)|\varphi^2\tho^3|+|\partial_t\varphi||\varphi\tho^3|+|\varphi^2\tho^2| + |\partial_m(\varphi^2 \tho^3)|\right)\cdot \frac{1}{2}\sqrt{\el}\varphi\tho^2 | \partial_m u|
    \\[5pt]
    &
    \leq c_8 \left(1+ \sqrt{\e}|\xi|\right)^2 + \frac{1}{8}\el\varphi^2\tho^4|\partial_mu|^2
\end{align*}
and, consequently, substituting the above Inequality into Equation \eqref{eq:tosubstitute}, it holds that 

\begin{equation}\label{eq:tosubstitute2}
\begin{split}
\partial_t\caH[\varphi]\bigg|_{(t,m^*(t))} & \leq  c_8 \left(1+ \sqrt{\e}|\xi|\right)^2 \\[5pt]
&+\e c_6 \left(\frac{|\partial_m(\tho ^3\varphi^2)|^2}{|\tho ^3\varphi^2|} + \left|\partial_{mm}(\varphi^2 \tho^3)\right|\right) \left(1 + | \partial_m u| \right)  -\frac{7}{8}\el\varphi^2\tho^4|\partial_mu|^2.
\end{split}
\end{equation}

We similarly apply an $L^2$-Young's Inequality to bound the $\e$-first order term on the second line of Inequality \eqref{eq:tosubstitute2}, however, we first expand the derivatives:

\medskip 

\begin{equation}\label{eq:expanded}
\begin{split}
   \frac{|\partial_m(\tho ^3\varphi^2)|^2}{|\tho ^3\varphi^2|} + \left|\partial_{mm}(\varphi^2 \tho^3)\right| & =  \left(2|\partial_m\varphi| |\tho|^\frac{3}{2}+ 3\sqrt{|\tho|}|\partial_m\tho\varphi|\right)^2 + 2|\partial_m\varphi|^2|\tho^3| + 2|\tho^3\varphi\partial_{mm}\varphi| \\[5pt]
    & +
    12|\varphi\partial_m\varphi\cdot \tho^2\partial_m\tho| + 6|\partial_m\tho|^2|\varphi^2\tho| + 3|\tho^2\partial_{mm}\tho\varphi^2|.
\end{split}
\end{equation}

\medskip 

Subsequently, by applying an $L^2$-Young's Inequality to bound the $\e$-first order term on the second line of Equation \eqref{eq:tosubstitute2}, we obtain the inequality

\medskip 

\begin{align*}
    & \frac{2\e c_6 }{\sqrt{\el}\varphi\tho^2} \left(\frac{|\partial_m(\tho ^3\varphi^2)|^2}{|\tho ^3\varphi^2|} + \left|\partial_{mm}(\varphi^2 \tho^3)\right|\right) \cdot \frac{1}{2}\sqrt{\el}\varphi\tho^2 | \partial_m u| 
     \\[5pt]
    \leq
    & \frac{2\e^2 c_6^2 }{\el\varphi^2\tho^4} \left(\frac{|\partial_m(\tho ^3\varphi^2)|^2}{|\tho ^3\varphi^2|}+ \left|\partial_{mm}(\varphi^2 \tho^3)\right|\right)^2 + \frac{1}{8}\el\varphi^2\tho^4|\partial_mu|^2.
\end{align*}
Then, by substituting with the expanded derivatives from Equality \eqref{eq:expanded} and applying a Jensen's inequality, it follows that
\begin{align*}
& \frac{2\e c_6 }{\sqrt{\el}\varphi\tho^2} \left(\frac{|\partial_m(\tho ^3\varphi^2)|^2}{|\tho ^3\varphi^2|} + \left|\partial_{mm}(\varphi^2 \tho^3)\right|\right) \cdot \frac{1}{2}\sqrt{\el}\varphi\tho^2 | \partial_m u| 
     \\[5pt]
    \leq
    & \frac{4\e^2 c_6^2 }{\el\varphi^2\tho^4} \left( \left(2|\partial_m\varphi \tho^\frac{3}{2}| + 3|\sqrt{\tho}\partial_m\tho\varphi|\right)^2 + 2|\partial_m\varphi|^2|\tho^3| + 2|\tho^3\varphi\partial_{mm}\varphi|\right)^2
    \\[5pt]
    + & \frac{4\e^2 c_6^2 }{\el\varphi^2\tho^4} \left( 12|\varphi\partial_m\varphi\cdot \tho^2\partial_m\tho| + 6|\partial_m\tho|^2|\varphi^2\tho| + 3|\tho^2\partial_{mm}\tho\varphi^2|\right)^2
    + \frac{1}{8}\el\varphi^2\tho^4|\partial_mu|^2
    \\[5pt]
    =
    & \frac{4\e^2 c_6^2 }{\el} \left(  \left(4|\partial_m\sqrt{\varphi}| \sqrt{|\tho|} + 6\partial_m\sqrt{|\tho|}\sqrt{\varphi}\right)^2 + 8|\partial_m\sqrt{\varphi}|^2|\tho| + 2|\tho\partial_{mm}\varphi|\right)^2
    \\[5pt]
    + & \frac{4\e^2 c_6^2 }{\el} \left( 12|\partial_m\varphi\cdot \partial_m\tho| + 24|\partial_m\sqrt{|\tho|}|^2|\varphi| + 3|\partial_{mm}\tho\varphi|\right)^2
    + \frac{1}{8}\el\varphi^2\tho^4|\partial_mu|^2.
\end{align*}
In bounding the above inequality, we recall that the potentials were assumed to satisfy 
    
    \medskip 
    
    \[
    \sqrt{\e}\left\|\sqrt{|\partial_x(U_1-U_2)|}\right\|_{W^{1,\infty}(\Om)}  < \beta
    \]

    \medskip 
    
    for the same $\beta > 0 $ as chosen in our standing hypotheses and hence  
    \[
    \sqrt{\e}|\partial_m\sqrt{|\tho|}|
    \]
    is bounded on the support of $\varphi$ by a constant which depends only on $\beta$ and $\el$.

    \medskip 

    Furthermore, it was assumed that size of the norm
    \[
     \|\sqrt{\varphi}\|_{C^2([0,+\infty) \times [0,2])}
    \]
    depends only on the distance between $\{\caS = \el/2\}\cup \{t = t_0/2\} $ and  $\{\caS > \el \} \cap \{t > t_0\}$ and so, as above, this quantity can be bounded by a constant which depends only on $\alpha,\beta,\gamma,L$ and $t_0$ by means of the H\"older continuity of $\caS$.
    Subsequently, there exists $c_9 > 0$
    whose size depends only on $\alpha,\beta,\gamma,L, \el$ and $t_0$ (or $\Tilde{C}$), such that 

\medskip 

\begin{align*}
  & \frac{2\e c_6 }{\sqrt{\el}\varphi\tho^2} \left(\frac{|\partial_m(\tho ^3\varphi^2)|^2}{|\tho ^3\varphi^2|} + \left|\partial_{mm}(\varphi^2 \tho^3)\right|\right) \cdot \frac{1}{2}\sqrt{\el}\varphi\tho^2 | \partial_m u| 
    \leq c_9 + \frac{1}{8}\el\varphi^2\tho^4|\partial_mu|^2.
\end{align*}

Substituting this inequality within Equation \eqref{eq:tosubstitute2} thus yields 

\begin{equation}\label{eq:tosubstitute3}
\begin{split}
\partial_t\caH[\varphi]\bigg|_{(t,m^*(t))} & \leq  c_8 \left(2+ \sqrt{\e}|\xi|\right)^2 + c_9 -\frac{3}{4}\el\varphi^2\tho^4|\partial_mu|^2.
\end{split}
\end{equation}

To conclude the proof we recall that 
\[
    \mathcal{H}[\varphi] = \varphi^2\left(\tho ^3\partial_m u -\tho^4 u(1-u)\mathcal{N}_\el(\caS)\right)
\]
and so by Jensen's Inequality:
\begin{align*}
     (\mathcal{H}[\varphi])^2 \leq 2\varphi^4\tho ^6|\partial_m u|^2 + 2\tho^8\varphi^4|\mathcal{N}_\el(\caS)|^2 \leq (8/3\el)\|\varphi\tho\|_{L^\infty([0,+\infty]\times\Omega)}^2\cdot (3/4)\el \varphi^2\tho^4|\partial_m u|^2 + 2\tho^8\varphi^4|\mathcal{N}_\el(\caS)|^2.
\end{align*}

\medskip 
By the smoothness of $\varphi$ and the boundedness of $\tho,\caN_\el(\caS)$ on the support of $\varphi$ we hence conclude that there exist $c_{10}, c_{11}  > 0$, whose size depends only on $\alpha,\beta,\gamma,L, \el$ and $t_0$ (or $\Tilde{C}$), such that 

\medskip 

\[
 \frac{3}{4}\el\varphi^2\tho^4|\partial_mu|^2 + c_{10} > c_{11}(\caH[\varphi])^2.
\]

\medskip 

Thus, by Inequality \eqref{eq:tosubstitute3}, we have 

\begin{equation*}
\begin{split}
\partial_t\caH[\varphi]\bigg|_{(t,m^*(t))}  & \leq  c_8 \left(2+ \sqrt{\e}|\xi|\right)^2 + c_9 + c_{10} - c_{11}(\caH[\varphi])^2\bigg|_{(t,m^*(t))}\\[5pt]
& \leq  c_8 (8+ 2\e|\xi|^2) + c_9 + c_{10} - c_{11}(\caH[\varphi])^2\bigg|_{(t,m^*(t))}.
\end{split}
\end{equation*}

By recalling the dependence of the function $\xi$ and the constants $c_8,\dots,c_{11}$ on the data, we conclude the claim.
\end{proof}

Now, we are ready to prove the main estimate of this section, which establishes Inequality \eqref{eq:oleinik2} uniformly in the viscous approximation, modulo a remainder term which vanishes as $\e \to 0$.

\begin{thm}\label{thm:Hdissipation}
Consider a solution of System \eqref{eq:ecdid} which satisfies our standing hypothesis and for which 

\medskip 

 \[
  \left\|\sqrt{|\partial_x(U_1-U_2)|}\right\|_{W^{1,\infty}(\Om)}  < \frac{\beta}{  \sqrt{\e}}.
 \]

\medskip 

Then, for every $\el > 0$ and $t_1 > t_0 > 0$, there exist $C_{12},C_{13} > 0$ such that 

\medskip 
\begin{equation}\label{eq:epsoleinik}
    \sup_{\{\caS_t >\el\}}\left(\Theta^3 \circ X_t \cdot \partial_m u_t \right)\leq C_{12}\left(
\frac{1}{t-t_0} + 1\right) + \e C_{13} \quad \mathrm{ for  \ every } \quad t \in (t_0,t_1).
\end{equation}

\medskip 

The size of $C_{12} > 0$ may be taken to depend only on $\alpha,\beta,\gamma,L,\el$ and $t_0$ whilst $C_{13}$ further depends on the choice of $t_1$.

\medskip 

Further, if $\alpha\geq 1$ and there exists $ \Tilde{C} > 0$ such that 
\[
\sqrt{\e} \|\partial_x r_0\|_{W^{1,\infty}(\Omega)} ,\quad \|S_0\|_{W^{1,\infty}(\Omega)} < \Tilde{C},
\]
then $C_{12}$ may be chosen to depend on $\Tilde{C}$ instead of $t_0$.
\end{thm}
\begin{proof}
Consider a cut-off function $\varphi$ as specified in Theorem \ref{thm:Hinequality} and recall Inequality \eqref{eq:Hdissipation}. Since Inequality \eqref{eq:Hdissipation} shows that the dissipation of $\caH$ is dominated by its square, it is permissible to apply the Riccati comparison argument derived in Proposition \ref{propn:nlg}, from which we deduce that

\medskip 

\[
\left(\max_{m\in[0,2]}\mathcal{H}[\varphi]\right)_{+} \bigg|_{t} \leq \frac{1}{C_{11}}\cdot\left( \frac{1}{t-t_0} + 1\right) + 2C_{10} + \e \sup_{s \in [t_0,t_1]} \int_s^{s+2}|\xi|^2(r)\diff r.
\]

\medskip 

for each $t \in (t_0,t_1)$.
Now, since 

\[
\mathcal{H}[\varphi] = \varphi^2\left(\tho ^3\partial_m u -\tho^4 u(1-u)\mathcal{N}_\el(\caS)\right)
\]

\medskip 

and since $\varphi =1$ on the set $\{\caS >\el\} \cap \{t_1 > t > t_0\}$ it follows that

\medskip 

\begin{align*}
  \left(\max_{m\in[0,2]}\mathcal{H}[\varphi]\right)_{+} \bigg|_{t}  &\geq \sup_{\{\caS_t >\el\}}\left(\tho ^3\partial_m u -\tho^4 u(1-u)\mathcal{N}_\el(\caS)\right)_{+} \bigg|_{t} \\[5pt]  
  & \geq \sup_{\{\caS_t >\el\}}\left(\tho_t ^3\partial_m u_t \right)-\sup_{\{\caS_t >\el\}}\left(\tho^4_t u_t(1-u_t)\mathcal{N}_\el(\caS_t)\right)
\end{align*}

\medskip 

for each $t \in (t_0,t_1)$.
Hence, by using the above inequality in conjunction with the first, it follows that

\medskip 

\[
\sup_{\{\caS_t >\el\}}\left(\Theta^3 \circ X_t \cdot \partial_m u_t \right) \leq \frac{1}{C_{11}}\cdot\left( \frac{1}{t-t_0} + 1\right) + 2C_{10} + \e\sup_{s \in [t_0,t_1]} \int_s^{s+2}|\xi|^2(r)\diff r + \sup_{\{\caS_t >\el\}}\left(\tho^4_t u_t(1-u_t)\mathcal{N}_\el(\caS_t)\right).
\]

\medskip 

However, due to our standing assumptions, the quantity $\tho^4_t$ can be bounded by a constant $c_1 > 0$ depending only on $\beta$ and similarly, by Theorem \ref{apriori}, the quantity $\mathcal{N}_\el(\caS_t)$ can be bounded by a constant $c_2$ which depends only on $\alpha,\beta,\gamma, \el, L $ and $t_0$ (or $\|S_0\|_{L^\infty(\Omega)}$ instead of $t_0$ for suitable initial data).
Hence, it follows that 

\medskip 

\[
\sup_{\{\caS_t >\el\}}\left(\Theta^3 \circ X_t \partial_m u_t \right) \leq \frac{1}{C_{11}}\cdot\left( \frac{1}{t-t_0} + 1\right) + 2C_{10} + \e \sup_{s \in [t_0,t_1]} \|\xi\|_{L^2(s,s+2)}^2 + c_1c_2.
\]

\medskip 

To conclude the claim, we recall the dependence on $C_{10}$ and $C_{11}$ from Theorem \ref{thm:Hinequality} and from Proposition \ref{lemma:polynomialdecay} that the size of
\[
\sup_{s \in [t_0,t_1]} \|\xi\|_{L^2(s,s+2)}^2
\]
may be taken to depend only on $\alpha,\beta,\gamma,L,\el,t_0$  and $|t_1-t_0|$.
\end{proof}

\bigskip

\subsection{Quantitative Blow Up in the Inviscid Limit}\label{subsec4.2}
In this section, we establish the controlled blow-up of certain quantities in the inviscid limit, providing an explicit rate with which norm grows with respect to $\e$. 
Such estimates are necessary in Proposition \ref{propdxr} and across the proof of Theorem \ref{thm:Hdissipation}. 

\bigskip 

First, we prove Proposition \ref{propdxr}, establishing a uniform control for the norm
   
    \[
    \e \left\|\one_{\{S > \el \}}\partial_xr\right\|_{L^q((t_0,t_1)\times\Omega)}.
    \]

Then, in the proof of Theorem \ref{thm:Hdissipation}, it was asserted that 

\[
\sqrt{\e}\left\|\one_{\{\caS  > \el \}}\partial_t\caS\right\|_{L^2(t_0,t_1;L^\infty((0,2))}
\]
admits a uniform bound
Here, we prove that this is the case.
\begin{proof}[Proof of Proposition \ref{propdxr}]
    Let $\mathcal{U}$ denote the cumulative distribution function of $u$, given by 
    \[
    \mathcal{U}_t(m) \coloneqq \int_0^m u(m') \diff m'.
    \]
    Then, by integrating Equation \eqref{eq:u} over the interval $[0,m]$, it follows that $\mathcal{U}$ satisfies 
    
    \medskip 
    
    \[
    \partial_t\mathcal{U} = \e \caS ^2 \partial_{mm}\mathcal{U} - \Phi(u,m,t) \quad \text{ on } (0,+\infty) \times (0,2).
    \]
    
    \medskip 
    Since $u$ conserves mass, this evolution is
    equipped with the boundary conditions
    $\caU_t(0) = 0, \quad \caU_t(2) =  \caU_0(2) $.

    \medskip 

    In particular, integrating up to the boundary point $0$ does not produce any contribution in the evolution of $\caU$ since 

    \medskip 
    
    \[
    \partial_{mm}\caU =  \partial_{m}u = \Phi(u,m,t) = 0 \text{ on } (0,+\infty)\times \{0,2\}.
    \]

    \vspace{1em}

    Now, fix $t_1 > t_0 \geq 0$ , $\el > 0$ and let $\zeta \in C_c^\infty([0,+\infty)\times[0,2];[0,1])$ denote a smooth cut-off function such that:
    \begin{enumerate}[label=--]
        \item $\zeta \equiv 0$ on the set $\{\caS < \el/2\}\cup \{t < t_0/2\}\cup\{t > 2t_2\}$,
        \item $\zeta \equiv 1$ on the set $\{\caS > \el \} \cap \{t_1 >  t > t_0 \}$,
        \item and such that 
        \[
         \|\zeta \|_{C^2([0,+\infty]\times[0,2])} \leq c_1
     \] 
    for a constant $c_1$ which depends only on the distance between $\{\caS = \el/ 2\} \cup \{t = 2t_1\} \cup   \{t = t_0/2\}$ and the set $\{\caS > \el \} \cap \{t_1 >  t > t_0  \}$ -- unless $t_0 = 0$, in which case, we are not concerned with the distance to the set $\{t = t_0/2 \}$.

    \end{enumerate}

    For the construction of such a cut-off function, see Lemma \ref{lemma:cutoff}.
    
    \medskip

    Then, $\zeta\caU$ satisfies the following.

    \medskip

    \begin{equation*}
         \partial_t\left(\zeta \caU\right) = \e \caS ^2 \partial_{mm}\left(\zeta \caU\right) -\zeta\Phi(u,m,t) - \e 2\caS^2 u \partial_m\zeta - \e \caS^2\caU \partial_{mm}\zeta - \caU\partial_t\zeta  \quad \text{ on } (0,+\infty) \times (0,2).
    \end{equation*}

    \medskip

    By using the H\"older regularity of $\caS$ proven in Proposition \ref{prop:lagrangeholder}, it follows that the distance between 
    
    \[
    \{\caS = \el/ 2\} \cup \{t = 2t_1\} \cup   \{t = t_0/2\}
    \]
    (excluding $ \{t = t_0/2\}$ if $t_0 = 0$) and 
    \[
    \{\caS > \el \} \cap \{t_1 >  t > t_0 \}
    \]
    may be taken to depend only on $\el,\alpha,\beta,\gamma,t_0$ and $L$. 
    
    \medskip 
    
    This point follows by the same argument as in the proof of Theorem \ref{apriori2}, Point 1 - Part II. 
    Moreover, since $c_1$ was taken to depend only on the distance between these sets, it may similarly be bounded by the aforementioned parameters.

    \vspace{1em}

    Now, having bounded the norm
    \[
    \|\zeta \|_{C^2([0,+\infty]\times[0,2])},
    \]
    \vspace{.5em}
    
    uniformly in $\e$, let $\Tilde{\caU},\Tilde{\zeta},\Tilde{\caS}$ be given by 
   \[
    \Tilde{\caU}(t,\cdot) \coloneqq {\caU}(t/\e,\cdot), \quad 
    \Tilde{\zeta}(t,\cdot) \coloneqq {\zeta}(t/\e,\cdot), \quad 
   \Tilde{\caS}(t,\cdot) \coloneqq {\caS}(t/\e,\cdot),
  \]
    then, since 
    \[ \partial_t\left(\Tilde\zeta(t,\cdot) \Tilde\caU(t/\e)\right) =\frac{1}{\e} \partial_t\left(\zeta(t/\e,\cdot) \caU(t/\e,\cdot)\right) 
    \]
    
    it follows that 
    \begin{equation}\label{eq:localu}
       \begin{split}
         \partial_t\left(\Tilde\zeta \Tilde\caU\right) = \Tilde\caS^2\partial_{mm}\left(\Tilde\zeta \Tilde{\caU}\right) & -\frac{1}{\e}\Tilde\zeta\Phi(u(t/\e,\cdot),m,t/\e) - 2\Tilde\caS^2 u(t/\e,\cdot)\partial_m\Tilde\zeta \\[5pt]
         & - \Tilde\caS^2\Tilde \caU \partial_{mm}\Tilde\zeta - \Tilde\caU\partial_t\Tilde\zeta  \quad \text{ on } (0,+\infty) \times (0,2).      
       \end{split}
    \end{equation}

    \medskip 
    Then,  for each $q \in (2,+\infty)$ and $T > 0$, applying \cite[Chapter IV, Theorem 9.1]{Ladyzhenskaya} to Equation \eqref{eq:localu} yields the existence of $c_2 > 0$ such that the following estimate holds.

    \medskip 
    
    Specifically, the result of \cite[Chapter IV, Theorem 9.1]{Ladyzhenskaya} is the well-known maximal regularity theory for parabolic equations which says that, under suitable integrability assumptions of the coefficients and boundary data, the time derivative and the second derivatives of a uniformly parabolic operator admit a bound in $L^p_{t,x}$ if the forcing term also belongs to $L^p_{t,x}$.

    \medskip 
    
    \begin{align*}
    \left\|\Tilde\zeta \Tilde\caU\right\|_{L^q(0,T;W^{2,q}(0,2))} & \leq     c_2 \left(\left\|\Tilde\zeta_0 \Tilde\caU_0\right\|_{W^{2-\frac{2}{q},q}(0,2)} + \left\|\Tilde\zeta_t(2)\Tilde\caU_t(2)\right\|_{L^q(0,T)}\right)\\[5pt]
     & + c_2\left(\frac{1}{\e}\left\| \Tilde\zeta\Phi(u(t/\e,\cdot),\cdot,t/\e)\right\|_{{L^q((0,T)\times (0,2))}}  +  \left\| 2\Tilde\caS^2 u(t/\e,\cdot)\partial_m\Tilde\zeta\right\|_{L^q((0,T)\times (0,2))}\right)\\[5pt]
     & + c_2\left(  \left\| \Tilde\caS^2\Tilde \caU \partial_{mm}\Tilde\zeta \right\|_{{L^q((0,T)\times (0,2))}}+ \left\| \Tilde\caU\partial_t\Tilde\zeta \right\|_{L^q((0,T)\times (0,2))}\right)
    \end{align*}

    \medskip 
    
    In particular, the size of $c_2$ depends only on $q, c_1$, $\el,T$ and
    \[
   \|\caS\|_{C^{0,\eta}(\{\caS > \el/2 \}\cap \{t > t_0/2  \}) }.
    \]
    Then, due to the above discussion concerning the size of $c_1$ and the H\"older regularity of $\caS$, $c_2$ can be chosen to depend only on $\el,\alpha,\beta,\gamma,t_0,T,q$ and $L$.

    \vspace{1em}
    
    Revisiting the previous inequality, we apply H\"older's inequality and use the regularity of $\zeta$ to further bound the right hand side:

    \begin{align*}
    \left\|\Tilde\zeta \Tilde\caU\right\|_{L^q(0,T;W^{2,q}(0,2))} & \leq     c_2 \left(\left\|\Tilde\zeta_0 \Tilde\caU_0\right\|_{W^{2-\frac{2}{q},q}(0,2)} + 2c_1 T^{\frac{1}{q}}\right)\\[5pt]
     & + 2c_1c_2 T^{\frac{1}{q}}\left(\frac{1}{\e} \left\|\caW(\cdot ,t/\e)\right\|_{{L^\infty((\e t_0/2,T)\times (0,2))}} +  \left\| \Tilde\caS\right\|_{L^\infty((\e t_0/2,T)\times (0,2))}^2\right)\\[5pt]
     &+ 2 c_2 T^{\frac{1}{q}} \left(  c_1\left\| \Tilde\caS\right\|_{{L^\infty((\e t_0/2,T)\times (0,2))}}^2+ \left\|\partial_t\Tilde\zeta \right\|_{L^\infty((0,T)\times (0,2))}\right).
    \end{align*}

    \medskip 
    
    Then, we use that the left hand side satisfies the estimate 
    \[
   \e^\frac{1}{q}\left\|\one_{\{\caS > \el\}}\partial_m u\right\|_{L^{q}((t_0,T/\e)\times(0,2))} = \left\|\partial_m u(t/\e,\cdot)\one_{\{\caS(t/\e,\cdot) > \el\}}\right\|_{L^{q}((\e t_0,T)\times\Om)} \leq \left\|\Tilde\zeta \Tilde\caU\right\|_{L^q(0,T;W^{2,q}(0,2))}.
    \]
    which means that, by fixing $T = \e t_1$, we have
    
    \begin{align*}
     \e^\frac{1}{q}\left\|\one_{\{\caS > \el\}}\partial_m u\right\|_{L^{q}((t_0,t_1)\times(0,2))} & \leq c_2 \left\|\Tilde\zeta_0 \Tilde\caU_0\right\|_{W^{2-\frac{2}{q},q}(0,2)} +2\e^{\frac{1}{q} -1} c_1t_1\left\|\partial_t\zeta \right\|_{L^\infty((t_0/2,t_1)\times (0,2))}
     \\[5pT]
     &+ 4c_1c_2 \e^\frac{1}{q} t_1\left(1+ \e^{-1} \left\|\caW\right\|_{{L^\infty((t_0/2,t_1)\times (0,2))}} +  \left\| S\right\|_{L^\infty((t_0/2,t_1)\times \Omega)}^2\right).
    \end{align*}
    Finally, by changing from Lagrangian to Eulerian coordinates, we realise the equality 

    \medskip 
    
    \begin{align*}
     \int_{\{\caS > \el\}\cap \{t_1 > t > t_0  \}}|\partial_m u|^q \diff m \diff t & =   \int_{\{S > \el\}\cap \{t_1 > t > t_0  \}}|\partial_x r| ^q S^{1-q} \diff x \diff t \\[5pt]
    &\geq \|S\|_{L^\infty((t_0,+\infty)\times\Omega)}^{1-q} \int_{\{S > \el\}\cap \{t_1 > t > t_0 \}}|\partial_x r|^q \diff x \diff t  
    \end{align*}
    which, in conjunction with the prior inequality, means that 
    
\begin{align*}
   \e^\frac{1}{q}\|S\|_{L^\infty((t_0,+\infty)\times\Omega)}^{\frac{1}{q}-1} & \left\|\one_{\{S > \el\}}\partial_x r\right\|_{L^{q}((t_0,t_1)\times\Om)}\leq c_2 \left\|\Tilde\zeta_0 \Tilde\caU_0\right\|_{W^{2-\frac{2}{q},q}(0,2)} +2\e^{\frac{1}{q} -1} c_1t_1\left\|\partial_t\zeta \right\|_{L^\infty((t_0,t_1)\times (0,2))}
     \\[5pt]
     &+ 4c_1c_2 \e^\frac{1}{q} t_1\left(1+ \e^{-1} \left\|\caW\right\|_{{L^\infty((t_0,t_1)\times (0,2))}} +  \left\| S\right\|_{L^\infty((t_0,t_1)\times \Omega)}^2\right).
\end{align*}

\medskip 

The $L^\infty$ norms of $S$ and $\caW$ which appear in the above inequality can be bounded by a constant which depends only on $\alpha,\beta,\gamma,L$ and $t_0$ due to Theorem \ref{apriori}, Point 1.

\medskip 

Moreover, in multiplying through by $\e^{1-\frac{1}{q}}$ and aggregating all the dependencies in the above inequality, it follows that there exists $c_3 > 0$, depending only on $\alpha,\beta,\gamma,L,t_0, \el,q $ and $|t_1-t_0|$ such that 
\begin{align*}
   \e & \left\|\one_{\{S > \el\}}\partial_x r\right\|_{L^{q}((t_0,t_1)\times\Om)}   \leq     c_3\left(\e ^{1-\frac{1}{q}}\left\|\Tilde\zeta_0 \Tilde\caU_0\right\|_{W^{2-\frac{2}{q},q}(0,2)} +1\right).
\end{align*}

\medskip 

If $t_0 \neq 0 $ then we know that $\zeta_0 = 0$ and we conclude the claim. 
Otherwise, if $\zeta = 0$, we recognise that 

\medskip 

\[
\partial_m\Tilde\caU_0 = u_0 = r_0\circ X_0
\]

\medskip

and hence, we have 
\[
\left\|\Tilde\zeta_0 \Tilde\caU_0\right\|_{W^{2-\frac{2}{q},q}(0,2)} \lesssim \left\|\Tilde\zeta_0 \Tilde\caU_0\right\|_{W^{2,q}(0,2)} \lesssim \left\|\partial_m u_0\right\|_{L^{q}(\{\caS > \el/2 \})} + c_1 \lesssim \el^{1-\frac{1}{q}}\left\|\partial_x r_0\right\|_{L^{q}(\Omega)} + c_1
\]
 from which we conclude that:
 \begin{align*}
   \e &  \left\|\one_{\{S > \el\}}\partial_x r\right\|_{L^{q}((t_0,t_1)\times\Om)}  \lesssim \e ^{1-\frac{1}{q}}\left(\left\|\partial_x r_0\right\|_{L^q(\Om)} + c_1\right). 
\end{align*}
\end{proof}

Now, we establish the uniform boundedness of
\[
\sqrt{\e}\left\|\one_{\{\caS  > \el \}}\partial_t\caS\right\|_{L^2(t_0,t_1;L^\infty((0,2))}
\]
across two propositions.
First, in the spirit of the previous proof, we establish the uniform boundedness of 
\[
    \e^2\|\one_{\{S >\el\}} \partial_{xx}r\|_{L^q((t_0,t_1)\times\Om)}
\]
for $q \in [1,+\infty)$.
Secondly, we dissipate $\partial_t S$ in $L^2$ to obtain an estimate for $\partial_{tx}S$ and then, using the Gagliardo--Nirenberg Inequality in conjunction with the $L^p$ estimates for $\partial_t (S-\el)_{+}$ from Theorem \ref{apriori2}, we establish the desired bound.
\begin{proposition}\label{propn:squareddecay}
Given a solution of System \eqref{eq:ecdid}, $q \in (1,+\infty), t_1 >t_0 > 0$ and $\el > 0$, there exists $C_{14}> 0$ such that

    \bigskip 
    
    \[
    \e^2\left\|\one_{\{S > \el \}}\partial_{xx}r\right\|_{L^q((t_0,t_1)\times\Omega)} < C_{14}.
    \]

\bigskip 

    The size of depends $C_{14} > 0$ only on $\alpha,\beta,\gamma, \el, q, t_0, |t_1-t_0|$ and $L$.
\end{proposition}

\medskip 

\begin{proof}
    
As in the previous Lemma,  fix $t_1 > t_0 \geq 0$ , $\el > 0$ and let $\zeta \in C_c^\infty([0,+\infty)\times[0,2];[0,1])$ denote a smooth cut-off function such that:
    \begin{enumerate}[label=--]
        \item $\zeta \equiv 0$ on the set $\{\caS < \el/2\}\cup \{t < t_0/2\}\cup \{t > 2t_1 \} $,
        \item $\zeta \equiv 1$ on the set $\{\caS > \el \} \cap \{t_1 >  t > t_0  \}$,
        \item $\partial_m\zeta = 0 $ on $(0,+\infty)\times\{0,2\}$,
        \item and such that 
        \[
         \|\zeta \|_{C^2([0,+\infty]\times[0,2])} \leq c_1
     \] 
    for a constant $c_1$ which depends only on the distance between $\{\caS = \el/ 2\} \cup \{t = 2t_1 \} \cup   \{t = t_0/2  \}$ and the set $\{\caS > \el \} \cap \{t_1 >  t > t_0  \}$.
    \end{enumerate}

    \bigskip 

    In particular, due to the H\"older regularity of $\caS$ established in Proposition \ref{prop:lagrangeholder}, this distance is bounded uniformly from below and hence $c_1$ may be taken depend only on $\alpha,\beta,\gamma,L$ and $t_0$.

    \medskip 

    Now, recalling that $u$ satisfies Equation \eqref{eq:u}, we write the evolution for $\zeta u $ which is given by 

    \medskip 

    \[
    \partial_t(u\zeta) = \e \caS^2 \partial_{mm}(u\zeta) - \e u \caS ^2\partial_{mm} \zeta - 2\e \caS^2\partial_m \zeta \cdot \partial_m u + \e\zeta \partial_m\caS^2 \cdot \partial_m u + u \partial_t \zeta - \zeta \partial_m \Phi.
    \]
    
    \medskip 

    We then make the same time rescaling as in the previous lemma, so that $\tilde{u},\Tilde{\zeta},\Tilde{\caS}$ are given by 
   \[
    \tilde{u}(t,\cdot) \coloneqq u(t/\e,\cdot), \quad 
    \Tilde{\zeta}(t,\cdot) \coloneqq {\zeta}(t/\e,\cdot), \quad 
   \Tilde{\caS}(t,\cdot) \coloneqq {\caS}(t/\e,\cdot),
  \]

  and hence

    \medskip 
  
    \[
    \partial_t(\tilde{u}\tilde{\zeta}) = \tilde{\caS}^2 \partial_{mm}(\tilde{u}\tilde{\zeta}) - \tilde{u}\tilde{\caS} ^2\partial_{mm} \tilde{\zeta} - 2\tilde{\caS}^2\partial_m \tilde{\zeta}\cdot \partial_m \tilde{u} + \tilde{\zeta} \partial_m\tilde{\caS}^2 \cdot \partial_m \tilde{u}+ \tilde{u} \partial_t \tilde{\zeta}- \frac{1}{\e}\tilde{\zeta}\partial_m\Phi(\tilde{u},m,t/\e)
    \]

    \medskip 

    equipped with the boundary condition 
    
    \begin{equation}\label{eq:homogeneousneumann}
\partial_m(\tilde{u}\tilde{\zeta}) = 0 \text{ on } (0,+\infty)\times\{0,2\}.
    \end{equation}

    \medskip 
    
  Moreover, since $\caS^2$ is H\"older continuous due to Proposition \ref{prop:lagrangeholder} and, by construction, bounded from below by $\el/2$ on the support of $\zeta$ we may apply \cite[Chapter IV, Theorem 9.1]{Ladyzhenskaya} as in the previous lemma. 
  This time we apply the theorem to the evolution of $\tilde{u}\tilde{\zeta}$ (also see \cite[Chapter IV, Theorem 10.1]{Ladyzhenskaya} for the statement specific to the first order boundary value problem).
  
  \bigskip 
  
  Consequently, for each $q \in (1,+\infty)$ and $T > 0$, there exists $c_2 > 0$, depending only on $\el,\alpha,\beta,\gamma,t_0,T,q$ and $L$, such that the following estimate holds.

  \medskip

    \begin{align*}
        c_2 \|\partial_{mm}(\tilde{u}\tilde{\zeta}) \|_{L^q([0,T]\times(0,2))} & \leq \|\tilde{u}\tilde{\caS} ^2\partial_{mm} \tilde{\zeta}\|_{L^q([0,T]\times(0,2))} +  2\|\tilde{\caS}^2\partial_m \tilde{\zeta}\cdot \partial_m \tilde{u} \|_{L^q([0,T]\times(0,2))} \\[5pt]
        & + \|\tilde{\zeta} \partial_m\tilde{\caS}^2 \cdot \partial_m \tilde{u}\|_{L^q([0,T]\times(0,2))} + \|\tilde{u} \partial_t \tilde{\zeta} \|_{L^q([0,T]\times(0,2))} \\[5pt]
        &+ \frac{1}{\e}\| \tilde{\zeta}\partial_m\Phi(\tilde{u},m,t/\e) \|_{L^q([0,T]\times(0,2))}.
    \end{align*}

In particular, the are no boundary contributions in the above estimate due to the homogeneous Neumann condition \eqref{eq:homogeneousneumann} and since $\zeta$ was chosen such that $\zeta(0,\cdot) \equiv 0$.

\medskip

Now, choosing $T = \e t_1$ and rewriting the above inequality in terms of the original variables $\zeta,u, \caS$ we recognise that $\zeta$ is only supported on $[t_0,t_1]\times [0,2]$. 
Hence, it follows that 

 \begin{align*}
        c_2 \|\partial_{mm}(u\zeta) \|_{L^q((t_0,t_1)\times(0,2))} & \leq \|u\caS ^2\partial_{mm} \zeta\|_{L^q((t_0,t_1)\times(0,2))} +  2\|\caS^2\partial_m \zeta\cdot \partial_m u \|_{L^q((t_0,t_1)\times(0,2))} \\[5pt]
        & + \|\zeta\partial_m\caS^2 \cdot \partial_m u\|_{L^q((t_0,t_1)\times(0,2))}+ \frac{1}{\e}\|u \partial_t \zeta \|_{L^q((t_0,t_1)\times(0,2))} \\[5pt]
        &+ \frac{1}{\e}\| \zeta\partial_m\Phi\|_{L^q((t_0,t_1)\times(0,2))}.
    \end{align*}

    \medskip 

    Proposition \ref{propdxr} and Theorem \ref{apriori2} establish that the quantities  
    \begin{equation}\label{eq:thequantities}
         \e \| \one_{\{S >\el/2 \}}\partial_x r\|_{L^q((t_0,t_1)\times \Omega)}, \quad   \|\one_{\{S >\el/2 \}}\partial_x S \|_{L^\infty((t_0,t_1)\times \Omega)}
    \end{equation}

    \medskip 

    are bounded uniformly in $\e$. 
    Meanwhile, it holds that

    \medskip 
    
    \[
    \partial_xS \circ X = \caS \partial_m \caS, \quad  \partial_xr \circ X = \caS \partial_m u
    \]

    \medskip 
    
    due to our change of variables formula \eqref{eq:lagrangechain}.
    Thus, by translating the above Eulerian estimates \eqref{eq:thequantities} into the Lagrangian frame and applying H\"older's inequality to decompose the right hand side of the previous inequality, we deduce that there exists $c_3$, which depends only on  $\alpha,\beta,\gamma, \el, q, t_0, |t_1-t_0|$ and $L$, such that the following inequality holds.

    \begin{align*}
        c_2 \|\partial_{mm}(u\zeta) \|_{L^q((t_0,t_1)\times(0,2))} & \leq c_3\left(\|\partial_{mm} \zeta\|_{L^\infty((t_0,t_1)\times(0,2))} +  \frac{2}{\e}\|\partial_m \zeta\|_{L^\infty((t_0,t_1)\times(0,2))}\right) \\[5pt]
        & + \frac{c_3}{\e}\left(\|\zeta\|_{L^\infty((t_0,t_1)\times(0,2))}+ \|\partial_t \zeta \|_{L^\infty((t_0,t_1)\times(0,2))} + \frac{1}{\e}\|\zeta \|_{L^\infty((t_0,t_1)\times(0,2))}\right).
    \end{align*}

Furthermore, since we assumed that 
  \[
      \|\zeta \|_{C^2([0,+\infty]\times[0,2])} \leq c_1, 
     \] 
it follows that

 \begin{align*}
       \|\one_{\{\caS  >\el\}}\partial_{mm}u  \|_{L^q((t_0,t_1)\times(0,2))} \leq \|\partial_{mm}(u\zeta) \|_{L^q((t_0,t_1)\times(0,2))}  \leq \frac{5c_3c_1}{c_2 \e^2}
    \end{align*}
for every $\e \in (0,1]$.

\medskip

We conclude by a change of co-ordinates, from which it follows that

\medskip 

\begin{align*}
   & \int_{t_0}^{t_1} \int_0^2 \one_{\{\caS  >\el\}} |\partial_{mm}u|^q \diff m \diff t =  \int_{t_0}^{t_1} \int_0^2 \one_{\{\caS  >\el\}} \left|\frac{\partial_{xx}r \circ X}{S \circ X} -\frac{\partial_{x}r \circ X \cdot \partial_x S \circ X}{S^2 \circ X} \right|^q \diff m \diff t 
    \\[5pt]
    & =  \int_{t_0}^{t_1} \int_\Om \one_{\{S >\el\}}S  \left|\frac{\partial_{xx}r }{S } -\frac{\partial_{x}r\cdot \partial_x S }{S^2} \right|^q \diff x \diff t
      \\[5pt]
    & \geq \|S\|_{L^\infty((t_0,t_1)\times\Om)}^{1-q}\int_{t_0}^{t_1} \int_\Om \one_{\{S >\el\}} \left|\partial_{xx}r \right|^q \diff x \diff t  -\|S\|_{L^\infty((t_0,t_1)\times\Om)}^{1-2q}\int_\Om \one_{\{S >\el\}} \left|\partial_{x}r\cdot \partial_x S  \right|^q \diff x \diff t. 
\end{align*}

In particular, 

\begin{align*}
    \|S\|_{L^\infty((t_0,t_1)\times\Om)}^{1-\frac{1}{q}} \|\one_{\{\caS  >\el\}}\partial_{mm}u  \|_{L^q((t_0,t_1)\times(0,2))} & + \|S\|_{L^\infty((t_0,t_1)\times\Om)}^{-1} \|\one_{\{S >\el\}} \partial_{x}r\|_{L^q((t_0,t_1)\times\Om)} \\[5pt]
    & \geq  \|\one_{\{S >\el\}} \partial_{xx}r\|_{L^q((t_0,t_1)\times\Om)} .
\end{align*}

\medskip 

Thus, in amalgamating the previous two inequalities, it follows that

\begin{align*}
    \|\one_{\{S >\el\}} \partial_{xx}r\|_{L^q((t_0,t_1)\times\Om)} & \leq \|S\|_{L^\infty((t_0,t_1)\times\Om)}^{-1}\cdot \|\one_{\{S >\el\}} \partial_{x}S\|_{L^\infty((t_0,t_1)\times\Om)} \cdot \|\one_{\{S >\el\}} \partial_{x}r\|_{L^q((t_0,t_1)\times\Om)} \\[5pt]
    & + \frac{5c_3c_1}{c_2 \e^2} \|S\|_{L^\infty((t_0,t_1)\times\Om)}^{1-\frac{1}{q}}.
\end{align*}

Using Theorem \ref{apriori}, \ref{apriori2} and Proposition \ref{propdxr} to bound the quantities in the right hand side of the above inequality, we deduce that there exists a further constant $c_4 > 0 $, which depends only on $\alpha,\beta,\gamma, \el, q, t_0, |t_1-t_0|$ and $L$, such that 
\begin{align*}
    \e^2\|\one_{\{S >\el\}} \partial_{xx}r\|_{L^q((t_0,t_1)\times\Om)} \leq c_4.
\end{align*}
\end{proof}
\begin{proposition}\label{lemma:polynomialdecay}
Let $\caS$ denote a solution of Equation \eqref{eq:caS}. 
Then, for each $\el > 0 $ and $t_1 > t_0 > 0$, there exists $C_{15} > 0$ such that 

\medskip 

\[
\sqrt{\e}\left\|\one_{\{\caS  > \el \}}\partial_t\caS\right\|_{L^2(t_0,t_1;L^\infty(0,2))} \leq C_{15}.
\]

\medskip 

In particular, the size of $C_{15}$ depends only on $\alpha,\beta,\gamma, L, \el, t_0 $ and $|t_1-t_0|$.
\end{proposition}

\bigskip 

\begin{proof}
Recall from Equality \eqref{eq:rho_i} that $\rho_2$ satisfies the evolution

\[
   \partial_t\rho_1 = \e \partial_{x}(S\partial_x r)  + \partial_x(rQ + r(1-r)S\partial_x(U_1-U_2)).
\]

\medskip 

with a similar equation being satisfied for $\rho_2$ by swapping the roles of $U_1$ and $U_2$ along with $r$ and $(1-r)$.

\medskip

Multiplying the above equation by $\one_{\{S > \el\}}$, it follows from the bounds established for $Q,\partial_x S, \partial_x r$ and $\partial_{xx}r$ across Theorem \ref{apriori2}, Proposition \ref{propdxr} and Proposition \ref{propn:squareddecay} respectively that, for each $i \in \{1,2\}$ and each $q \in [1,+\infty)$, the quantity
\[
\e \one_{\{S > \el\}} \partial_t \rho_i
\]
is bounded in $L^2((t_0/2,2t_1)\times\Omega)$, uniformly in $\e$, by $c_1 > 0$ which depends only on $\alpha,\beta,\gamma,L,\el,t_0$ and $|t_1-t_0|$.

\medskip 

Secondly, recall that $\partial_t S$ satisfies the parabolic equation 

\begin{equation}\label{eq:dttS}
 \partial_t( \partial_t S ) = \partial_{xx}(g'_\e(S)\partial_t S) + \partial_x\left(\sum_{i=1}^2\partial_t\rho_i \partial_x U_i\right)   
\end{equation}

and let $\varphi \in C_c^\infty([0,+\infty)\times\Omega;[0,1])$ denote a smooth cut-off function such that:
    \begin{enumerate}[label=--]
        \item $\varphi \equiv 0$ on the set $\{S < \el/2\}\cup \{t < t_0/2\}\cup \{t > 2t_1 \} $,
        \item $\varphi \equiv 1$ on the set $\{S > \el \} \cap \{t_1 >  t > t_0  \}$,
        \item and such that 
        \[
         \|\varphi\|_{C^2([0,+\infty]\times\Omega)} \leq c_2
     \] 
    for a constant $c_2$ which depends only on the distance between $\{S = \el/ 2\} \cup \{t = 2t_1 \} \cup   \{t = t_0/2  \}$ and the set $\{S > \el \} \cap \{t_1 >  t > t_0  \}$.
    \end{enumerate}

    \medskip 
    
     As in the previous proposition, due to the uniform H\"older continuity of $S$ established in Theorem \ref{apriori}, the constant $c_1$ may be taken to depend only on $\alpha,\beta,\gamma,t_0,L$ and $\el$.

    \medskip 
    
    Now, we consider the $L^2$ dissipation of $\varphi \partial_t S$, substituting Equation \eqref{eq:dttS} and then integrating by parts:

    \medskip 
    
    \begin{align*}
    \frac{1}{2}&\int_\Omega \varphi^2|\partial_tS|^2 \diff x \bigg|_{t=t_1}  =  \int_0^{t_1}\int_\Omega \varphi\partial_t \varphi|\partial_tS|^2 \diff x \diff t +
    \int_0^{t_1}\int_\Omega \varphi^2\partial_t S \partial_t(\partial_tS ) \diff x \diff t \\[5pt]
    & =  \int_0^{t_1}\int_\Omega \varphi\partial_t \varphi|\partial_tS|^2 \diff x \diff t - 
    \int_0^{t_1}\int_\Omega \partial_x(\varphi^2\partial_t S) \partial_x( g'_\e(S)\partial_t S) \diff x \diff t  - 
    \sum_{i=1}^2 \int_0^{t_1}\int_\Omega \partial_x(\varphi^2\partial_t S) \partial_t\rho_i \partial_x U_i \diff x \diff t.
    \end{align*}   

    \medskip 
    
Integration by parts does not produce any boundary contribution since we assumed that the drifts vanish at the boundary and due to the no-flux boundary condition which yields $\partial_x(\partial_xg'_\e(S)\partial_t S) = 0 $ on $(t_0,t_1)\times\partial\Om$.

\medskip 

Then, in the above inequality, we expand the derivatives. This yields

\medskip 

\begin{align*}
    \frac{1}{2}&\int_\Omega \varphi^2|\partial_tS|^2 \diff x \bigg|_{t=t_1}  =  \int_0^{t_1}\int_\Omega \varphi\partial_t \varphi|\partial_tS|^2 \diff x \diff t - 
    \int_0^{t_1}\int_\Omega \varphi^2g'_\e(S)|\partial_{tx}S|^2  \diff x \diff t  \\[5pt]
    & - 2\int_0^{t_1}\int_\Omega \varphi \partial_x\varphi(\partial_t S)^2 \partial_xg'_\e(S)  \diff x \diff t 
     -2\int_0^{t_1}\int_\Omega \varphi \partial_x\varphi\partial_t S\partial_{tx}S g'_\e(S)  \diff x \diff t  -\int_0^{t_1}\int_\Omega \varphi^2 \partial_{tx} S \partial_x g'_\e(S)\partial_t S  \diff x \diff t 
     \\[5pt]
    & - \sum_{i=1}^2 \int_0^{t_1}\int_\Omega \varphi^2\partial_{tx} S \partial_t\rho_i \partial_x U_i \diff x\diff t -2 \sum_{i=1}^2 \int_0^{t_1}\int_\Omega \varphi\partial_x \varphi \partial_{t} S \partial_t\rho_i \partial_x U_i \diff x\diff t.
    \end{align*}    

    \medskip 

Further, we apply a Young's Inequality in the above equality to separate the products which feature $\partial_{tx}S$ so these terms can be absorbed by the dissipative term which has a good sign.
Hence, we deduce that 

\begin{align*}
    \frac{1}{2} &\int_\Omega \varphi^2|\partial_tS|^2 \diff x \bigg|_{t=t_1}  \leq  \int_0^{t_1}\int_\Omega \varphi\partial_t \varphi|\partial_tS|^2 \diff x \diff t - 
    \int_0^{t_1}\int_\Omega \varphi^2g'_\e(S)|\partial_{tx}S|^2  \diff x \diff t  \\[5pt]
    & - 2\int_0^{t_1}\int_\Omega \varphi \partial_x\varphi(\partial_t S)^2 \partial_xg'_\e(S)  \diff x \diff t 
     + \frac{1}{4} \int_0^{t_1}\int_\Omega \varphi^2g'_\e(S) |\partial_{tx}S|^2 \diff x \diff t  + 4\int_0^{t_1}\int_\Omega g'_\e(S)|\partial_x\varphi|^2 |\partial_{t}S|^2 \diff x \diff t
     \\[5pt]
     & + \frac{1}{4} \int_0^{t_1}\int_\Omega \varphi^2g'_\e(S) |\partial_{tx}S|^2 \diff x \diff t  + 2\int_0^{t_1}\int_\Omega \varphi^2 \frac{|\partial_x g'_\e(S)|^2}{ g'_\e(S)}|\partial_{t}S|^2 \diff x \diff t
      \\[5pt]
    & + \frac{1}{4}\int_0^{t_1}\int_\Omega \varphi^2g'_\e(S) |\partial_{tx}S|^2 \diff x \diff t + 2\sum_{i=1}^2 \int_0^{t_1}\int_\Omega \varphi^2\frac{1}{g'_\e(S)} |\partial_t\rho_i\partial_x U_i|^2 \diff x \diff t  \\[5pt]
    & 
    + \sum_{i=1}^2 \int_0^{t_1}\int_\Omega \varphi^2 | \partial_t\rho_i \partial_x U_i|^2 \diff x \diff t +  2\int_0^{t_1}\int_\Omega |\partial_x\varphi|^2 | \partial_t S|^2 \diff x \diff t.
    \end{align*}     
    
Since $S > \el/2$ on the support of $\varphi$, we can apply the estimates of Theorem \ref{apriori2} from which we conclude that 
\[
\|\varphi\partial_x g'_\e(S)\|_{L^\infty((0,t_1)\times\Omega)} 
\]
and 
\[
\|\varphi\partial_t S\|_{L^2((0,t_1)\times\Omega)} 
\]
are bounded uniformly in $\e$, depending only on $\alpha,\beta,\gamma,L,\el,t_0$ and $|t_1-t_0|$.
Also, since $S > \el/2 $ on the support of $\varphi$, it follows that the reciprocal of $g'_\e(S)$, which features in the above expression, is uniformly bounded.

\medskip 

By using these three estimates and the smoothness of $\varphi$ to dominate the right hand side of the above inequality, we deduce that there exists $c_3 > 0 $, whose size depends only on $\alpha,\beta,\gamma,L,\el,t_0$ and $|t_1-t_0|$ such that 

\medskip 

\begin{align*}
    \frac{1}{2}&\int_\Omega \varphi^2|\partial_tS|^2 \diff x \bigg|_{t=t_1} +  \frac{1}{4}\int_0^{t_1}\int_\Omega \varphi^2g'_\e(S)|\partial_{tx}S|^2  \diff x \diff t  \leq  c_3  +  2\sum_{i=1}^2 \int_0^{t_1}\int_\Omega \varphi^2\left(1+\frac{1}{g'_\e(S)}\right) |\partial_t\rho_i\partial_x U_i|^2 \diff x \diff t.
    \end{align*}     

    \medskip 
    
Further, due to the $L^2$ bound for $\e \one_{\{S > \el\}} \partial_t \rho_i$ that was established at the beginning of this proof, we may write 

\begin{align*}
    \frac{1}{2}&\int_\Omega \varphi^2|\partial_tS|^2 \diff x \bigg|_{t=t_1} +  \frac{1}{4}\int_0^{t_1}\int_\Omega \varphi^2g'_\e(S)|\partial_{tx}S|^2  \diff x \diff t  \leq  c_3 + \left(\frac{c_1c_2 }{\e}\right)^2
\end{align*}     

\medskip 

which, since $g'_\e(S)$ is bounded uniformly from below on the support of $\varphi$, establishes that $\e\partial_{tx}S$ is bounded uniformly in $L^2((0,t_1)\times\Omega)$.

\medskip 

In particular, this means that $\partial_{tx}(S\varphi)$ satisfies the estimate 

\medskip 

\[
\e \|\partial_{tx}(S\varphi)\|_{L^2((0,t_1)\times\Omega)}\leq c_4
\]

\medskip 

for $c_4 > 0 $ depending only on $\alpha,\beta,\gamma,L,\el,t_0$ and $|t_1-t_0|$.

\medskip 

Now, to obtain the desired rate in $\e$, apply the Gagliardo-Nirenberg interpolation Inequality (cf. \cite[Page 125]{Nirenbergineq}), interpolating between $\partial_{tx}(S\varphi)$ and $\partial_t(\varphi S)$ in $L^2(\Om)$ to estimate $\partial_t(\varphi S)$  in $L^\infty(\Om)$. 
From applying this Inequality, it follows that there exists $\lambda > 0$, depending only on $L$, such that 

\medskip 

\[
\int_0^{t_1} \|\partial_t(S_t\varphi_t)\|^2_{L^\infty(\Omega)} \diff t  \leq \lambda \left(\int_0^{t_1} \|\partial_{xt}(S_t\varphi_t)\|_{L^2(\Omega)} \cdot \|\partial_{t}(S_t\varphi_t)\|_{L^2(\Omega)}  +\|\partial_t(S_t\varphi_t)\|_{L^2(\Omega)}^2 \diff t\right).
\]

\medskip 

Then, applying an $L^2$ H\"older inequality on the right hand side of the above, we have

\medskip 

\begin{align*}
    \|\partial_t(S\varphi)\|^2_{L^2(0,t_1;L^\infty(\Omega))} 
    & \leq \lambda \|\partial_{tx}(S\varphi)\|_{L^2(0,t_1;L^2(\Omega))} \|\partial_t(S\varphi)\|_{L^2(0,t_1;L^2(\Omega))} +\|\partial_t(S\varphi)\|_{L^2((0,t_1)\times\Omega)}^2
    \\[5pt]
    & \leq \frac{c_4}{\e}\|\partial_t(S\varphi)\|_{L^2(0,t_1;L^2(\Omega))} + \|\partial_t(S\varphi)\|_{L^2((0,t_1)\times\Omega)}^2.
\end{align*}

\medskip

Due to Theorem \ref{apriori2}, we know that $\partial_t(S\varphi)$ is bounded in $L^2((t_0,t_1)\times\Om)$ uniformly in $\e$.
Hence, recalling that $\varphi \equiv 1$ on the set $\{S > \el\}\cap \{t_1 > t > t_0\}$, the preceding inequality yields the existence of $c_5 > 0$, which depends only on $\alpha,\beta,\gamma,L,\el,t_0$ and $|t_1-t_0|$, such that

\medskip 

\[
\sqrt{\e}\|\partial_tS \|_{L^2(t_0,t_1;L^\infty(\Omega))} \leq c_5.
\]

\medskip 

To conclude the argument, we show that the estimate holds for $\partial_t \caS$ as well as $\partial_tS$.
To do so, it is enough to recognise that 

\medskip 

\[
\partial_t\caS  = \partial_t S \circ X + \partial_x S \cdot \partial_t X = \partial_t S \circ X - \partial_x S \circ X\cdot \frac{Q\circ X}{S\circ X}
\]
and hence 

\medskip 

\begin{align*}
  \sqrt{\e}\|\one_{\{\caS  > \el \}} \partial_t\caS  \|_{L^2(t_0,t_1;L^\infty(0,2))} \leq & \sqrt{\e}\|\one_{\{S  > \el \}} \partial_tS  \|_{L^2(t_0,t_1;L^\infty(\Omega ))} + \sqrt{\e}\|\one_{\{S  > \el \}} \partial_x \log(S) Q\|_{L^2(t_0,t_1;L^\infty(\Omega))}
  \\[5pt]
 & c_5 + \sqrt{\e}\|\one_{\{S  > \el \}}  \partial_x \log(S) Q\|_{L^2(t_0,t_1;L^\infty(\Omega))}.
\end{align*}

\medskip 

In particular, the norm which appears in the second line of the preceding inequality is bounded uniformly in $\e$ due to Theorem \ref{apriori2}.
\end{proof}

\section{Applications}
\subsection{Existence}
Here, we consider a family of viscous approximations $(\rho_{1,\e},\rho_{2,\e})_{\e \in (0,1]}$ and use the estimates of the preceding sections to show that this family has sufficient pre-compactness so as to extract a convergent subsequence whose limit coincides with a weak solution of System \eqref{eq:classicform}. 
In particular, we use the regularity of $S$, which comes from the a priori estimates, and the regularity of $r$, which comes from the one-sided Lipschitz estimate, to prove that there exists a subsequence $(\e_{n})_{n\in \N}$ such that $\e_n \to 0 $ and so that
\[
\rho_{i,\e_{n}}\partial_x(U_{1,\e_{n}}-U_{2,\e_{n}})\to \rho_{i}\partial_x(U_1-U_2) \text{ strongly in }L^2((0,T)\times\Omega)
\]
as $n \to +\infty$.

\bigskip 

From this convergence,  the dissipative structure of Equation \eqref{eq:sumeps} is used to prove that 
\[
\partial_x S^{\alpha -\frac{1}{2}}_{\e_{n}} \to \partial_x S^{\alpha -\frac{1}{2}} \text{ strongly in }L^2((0,T)\times\Omega) \text{ as }  n\to +\infty
\]
and, subsequently, it is possible to identify the weak limit of the product $\rho_{i,\e}\partial_xf'(S_{\e})$ as the product of its constitutive weak limits. 

\subsubsection*{Approximation Hypotheses}

So as to obtain the relevant compactness, we  always assume throughout this section that $(\rho_{1,\e},\rho_{2,\e})_{\e \in (0,1]}$ denotes a smooth  family of solutions to System \eqref{eq:ecdid} and that:

\bigskip 

\begin{itemize}
     \item $\rho_{1,\e,0},\rho_{2,\e,0}$ converge weakly-$^*$ to  $\rho_{1,0},\rho_{2,0} \in \sP(\Om)$ as $\e \to 0$;
    \item $(U_{1,\e},U_{2,\e})_{\e \in (0,1]}$ are smooth and satisfy our standing hypotheses with $\beta$ independent of $\e$;
    \item For every $\eta \in (0,1)$, the potentials $U_{i,\e}$ converge strongly in $C^{2,\eta}([0,L])$ to $U_{i}$ as $\e\to 0$;
    \item The data is such that $E_\e[\rho_{1,\e,0},\rho_{2,\e,0}] < \gamma$ uniformly in $\e$;
    \item The inequality 
        \[
    \left\|\sqrt{|\partial_x(U_{1,\e_n}-U_{2,\e_n})|}\right\|_{W^{1,\infty}(\Om)}  < \frac{\beta}{\sqrt{\e}}
    \]
    holds uniformly over $\e \in (0,1]$.
\end{itemize} 

\bigskip 

Together, we refer to the above five assumptions as our \emph{approximation hypotheses} and recall that the classical well-posedness of such solutions was proven in \cite[Appendix A]{MeszarosParker26}.
 
\subsection*{Compactness}
\begin{proposition}\label{measurecompactness}
    Let $(\rho_{1,\e},\rho_{2,\e})_{\e \in (0,1]}$ denote a family of solutions to System \eqref{eq:ecdid} which satisfy our approximation hypotheses. 
    Then there exists a subsequence $(\e_{n})_{n\in \N}$ and $\rho_i \in C_{weak^*}([0,+\infty);\sP(\Om))$ such that $\e_n \to 0$ and
\[
\rho_{i,\e_n} \to \rho_i \text{ in } C([0,T];H^{-1}(\Omega))
\]
as $n\to +\infty$ for each $T > 0$ and $i \in \{1,2\}$.

\bigskip 

In addition, for each $t_0 > 0$, there exists $\eta \in (0,1]$ such that 
\[
S = \rho_1 + \rho_2 \in C^{0,\eta}((t_0,+\infty)\times\Om)
\]
and, up to the extraction of a further subsequence,  $S_{\e_n}$ converges locally uniformly to $S$ on $(0,+\infty)\times[0,L]$.
\end{proposition}
\begin{proof}
Recall System \eqref{eq:ecdid}. 
Then $\rho_{i,\e}$ satisfies 
\[
\partial_t\rho_{i,\e} = \partial_x \left(\rho_{i,\e}\partial_x\left(\e\log(\rho_i)+f'(S_{\e}) + U_{i,\e}\right)\right)\]
on $(0,+\infty)\times\Omega$.

\medskip 

On the other hand, by recalling Proposition \eqref{propn:edi} and using Jensen's inequality, $\rho_{i,\e}$ satisfies 
\begin{align*}
 & \sum_{i=1}^2\int_0^{+\infty}\left(\int_\Om\left|\e\partial_x\log(\rho_{i,\e})+\partial_xf'(S_{\e}) + \partial_x U_{i,\e}\right|\rho_{i,\e}\diff x\right)^2 \diff t \\[5pt] & \leq \sum_{i=1}^2\int_0^{+\infty}\int_\Omega \left|\e\partial_x\log(\rho_{i,\e})+\partial_xf'(S_{\e})+\partial_x U_{i,\e}\right|^2\diff x \diff t  \leq C_0.
\end{align*}

\bigskip

The above estimate shows that the momentum of each density is bounded uniformly in $L^2(0,+\infty;L^1(\Omega))$.
Moreover, $\partial_t\rho_{i,\e}$ coincides with the spatial derivative of the momentum  and hence the above estimate also shows that $\partial_t\rho_{i,\e}$ is uniformly bounded in 
\[
L^2(0,+\infty;W^{-1,1}(\Om)).
\]

\bigskip 

By the conservation of mass, it holds that $\rho_{i,\e}$ is bounded uniformly bounded in 
\[
L^\infty(0,+\infty;L^1(\Om))
\]
and, consequently, for each $T > 0$, it follows from the Aubin--Lions Lemma \cite[Lemma 5.1]{JLL69} that $(\rho_{i,\e})_{\e\in (0,1]}$ is pre-compact in 
\[
C([0,T];X)
\]
for any space $X$ which admits the embedding $L^1(\Omega) \Subset X\hookrightarrow W^{-1,1}(\Omega)$.

\bigskip 

Choosing $X = H^{-1}(\Om)$, it follows that 
$(\rho_{i,\e})_{\e\in (0,1]}$ is strongly compact in 
\[
C([0,T];H^{-1}(\Om))
\]
for each $T > 0$. 
The desired convergence then follows from a diagonal argument for which we fix $T_1 > 0$
and let $(T_{k})_{k\in \N}$ denote a strictly increasing sequence such that $T_k\to +\infty$ as $k\to +\infty$. 

\bigskip 

For $k=1$, extract a subsequence $(\e^{(1)}_n)_{n\in\N}$ such that 

\[
\rho_{i,{\e^{(1)}_n}} \to \rho_i^{(1)} \text{ in }
C([0,T_1];H^{-1}(\Om))
\]
as $n\to +\infty$.

\medskip 

Then, for $k=2$, extract a further subsequence from $(\e^{(1)}_n)_{n\in\N}$, which we denote $(\e^{(2)}_n)_{n\in\N}$, such that 
\[
\rho_{i,{\e^{(2)}_n}} \to \rho_i^{(2)} \text{ in }
C([0,T_2];H^{-1}(\Om))
\]
as $n\to +\infty$. 

\medskip 

Repeating the above process iteratively for each $k \in \N$ yields a countable collection of nested subsequences 
\[
\dots \subset (\e^{(k+1)}_n)_{n\in\N} \subset (\e^{(k)}_n)_{n\in\N} \subset \dots \subset  (\e^{(1)}_n)_{n\in\N}
\]
for which $\rho_{i,\e}$ converges to $\rho_i^{(k)}$ on $[0,T_k]$.

\medskip

Now, since the sub-sequences are nested, in taking the diagonal sequence: $(\e^{(k)}_k)_{k\in\N}$, it follows that
\[(\e^{(k)}_k)_{k\geq j} \subset (\e^{(j)}_k)_{k\in \N}
\]
for any fixed $j \in \N $. 
Hence, for each $j \in \N$, $\rho_{i,{\e^{(k)}_k}}$ admits the convergence 
\[
\rho_{i,{\e^{(k)}_k}} \to \rho_i^{(j)} \text{ in }
C([0,T_j];H^{-1}(\Om))
\]
as $k\to+\infty$.
Moreover, since $\rho_i^{(j)}$ must coincide with the restriction of $\rho_i^{(j+1)}$ to  $[0,T_j]\times \Omega$, we conclude that there exists a single $\rho_i$ such that 
\[
\rho_{i,{\e^{(k)}_k}} \to \rho\text{ in }
C([0,T];H^{-1}(\Om))
\]
as $k\to +\infty$ for any $T < + \infty$.

\medskip 

To recognise that $\rho_i \in C_{weak^*}([0,+\infty);\sP(\Om))$, recall that $\rho_i \in L^\infty([0,T];\sP(\Omega))$ due to the conservation of mass and observe the inclusion

\medskip 

\[
C_{weak^*}([0,+\infty);\sP(\Om)) \subset  \left[L^\infty(0,+\infty;\sP(\Om))\cap C([0,+\infty);H^{-1}(\Omega))\right]. 
\]

\medskip 

For brevity of notation we  relabel the diagonal subsequence $(\e^{(k)}_k)_{k\in\N}$ as $(\e_n)_{n\in\N}$.

\bigskip 

Now, to conclude the desired convergence of $S_{\e_n}$, consider a strictly decreasing sequence $(t_k)_{k \in\N}$ such that $t_k \to 0$ as $k\to +\infty$. 
By Theorem \ref{apriori}, Point 3, it follows that, for each $k \in \N$, there exists $\eta_k \in (0,1]$ such that

\medskip 

\[
\|S_{\e_n}\|_{C^{0,\eta_k}((t_k,+\infty)\times\Omega)}
\]

is bounded uniformly in $n$.

\bigskip 

A first consequence of this estimate is that any limiting object (which must coincide with $S$ by the uniqueness of the limit) must satisfy 

\[
S \in C^{0,\eta_k}((t_k,+\infty)\times\Omega)
\]
since the H\"older norm is weakly lower semi-continuous.

\medskip 

A second consequence arises from the compact embedding
\[
{C^{0,\eta_k}((t_k,T_k)\times\Omega)} \Subset {C^{0,\eta_k/2}((t_k,T_k)\times\Omega)} 
\]
which facilitates the a second sequential extraction (as above) of a collection of nested subsequences:
\[
\dots \subset (\e^{(k+1)}_n)_{n\in\N} \subset (\e^{(k)}_n)_{n\in\N} \subset \dots \subset  (\e^{(1)}_n)_{n\in\N}
\]

such that

\[
S_{\e^{(k)}_n} \to S \text{ in } C^{0,\eta_k}((t_k,T_k)\times\Omega)
\]
as $n\to +\infty$.

\medskip 

Then, by taking the diagonal subsequence $(\e^{(k)}_k)_{k \in \N}$, we conclude that 

\[
S_{\e^{(k)}_k} \to S \text{ in } C^{0,\eta_j}((t_j,T_j)\times\Omega)
\]
as $n\to +\infty$, for each $j \in N$.

\medskip 

Relabelling the diagonal sequence $(\e^{(k)}_k)_{k \in \N}$ as  $(\e_n)_{n \in \N}$ yields the desired locally uniform convergence. 

\end{proof}

\begin{proposition}\label{rhoicompactness}
Let $(\rho_{1,\e_n},\rho_{2,\e_n})_{\e_n \in (0,1]}$ denote the subsequence from Proposition \ref{measurecompactness}. Then, up to the extraction of a further subsequence, it holds that 

\medskip 

\[
\rho_{i,\e_{n}}\partial_x(U_{1,\e_{n}}-U_{2,\e_{n}})\to \rho_{i}\partial_x(U_1-U_2)   \ \ \text{ strongly in } \ \ L^1([0,T]\times\Omega) \text{ as } n\to +\infty
\]

\medskip 

for every $T  > 0$. 
\end{proposition}
\begin{proof}
For clarity of exposition, the proof is given for $i=1$, an entirely analogous argument holds for $i=2$.

\bigskip 

Fix $t_1 > 2t_0 > 0$, $\el > 0$ and let $\varphi\co [0,+\infty)\times [0,L]\to [0,1]$ be a cut-off function satisfying

\bigskip 

\begin{enumerate}[label = --]
    \item $\varphi \equiv 1$ on $\{S > 2\el \} \cap \{t_1/2 > t > 2t_0 \}$;
     \item $\varphi \equiv 0$ on $\{S < \el \} \cup \{ t > t_1 \}\cup \{ t_0> t  \} $;
     \item $\varphi \in C^1_c([0,+\infty)\times[0,L])$.
\end{enumerate}

\bigskip 

By Lemma \ref{lemma:cutoff}, the cut-off $\varphi$ can be chosen as smooth since,  by Proposition \ref{measurecompactness}, there exists $\eta \in (0,1]$ such that $S \in C^{0,\eta}((t_0,t_1)\times\Omega)$ and hence the distance between the set on which $\varphi$ is one and the set on which $\varphi$ vanishes can be bounded uniformly from below by a strictly positive constant.

\bigskip 

Now, recall from Theorem \ref{thm:Hdissipation} that each $u_{\e_n}$ satisfies the one-sided Lipschitz estimate 

\medskip 

\[
\sup_{\{\caS_{\e_n,t} >\el/2\}}\left(\Theta^3_{\e_n} \circ X_{\e_n,t} \cdot \partial_m u_{\e_n,t} \right)\leq C_{12}\left(
\frac{1}{t-t_0} + 1\right) + \e_n C_{13} \quad \mathrm{ for  } \quad t \in (t_0,t_1)
\]

\medskip 

for constants $C_{12},C_{13}$ which depend only on $\alpha,\beta,\gamma,L,\el, t_0$ and $|t_1-t_0|$.

\bigskip 

By Proposition \ref{measurecompactness}, $S_{\e_n}$ converges uniformly to $S$ on $(t_0,t_1)\times \Omega$.
Consequently, there exists $ N \in \N$ such that

\medskip 

\[
|S_{\e_n}(t,x)-S(t,x)| < \el/2
\] 

\medskip 

for every $(t,x) \in (t_0,t_1)\times \Omega$ and $n  > N$.
Moreover, since $\varphi$ is only supported on the set $\{S \geq \el \}$ this uniform convergence means that $S_{\e_n}> \el/2$ on the support of $\varphi$ for every $n  > N$.
Thus, multiplying the above estimate by $\varphi \circ X_{\e_n,t}$ yields the inequality

\medskip 

\begin{equation}\label{eq:ostest}
 \partial_m u_{\e_n,t}\cdot\left(\Theta^3_{\e_n}\varphi_{t}\right) \circ X_{\e_n,t}  \leq  C_{12}\left(
\frac{1}{t_0} + 1\right) + C_{13} \quad \mathrm{ for } \quad t \in (2t_0,t_1) \text{ and } n > N.
\end{equation}

\medskip 

Using the above, we now prove that

\[\|
\varphi\Theta^3_{\e_n} r_{\e_n}\|_{L^\infty(2t_0,t_1;BV(\Omega))}
= 
\|\varphi\Theta^3_{\e_n} r_{\e_n}\|_{L^\infty(2t_0,t_1;L^1(\Omega))} + \|\partial_x(\varphi\Theta^3_{\e_n} r_{\e_n})\|_{L^\infty(2t_0,t_1;L^1(\Omega))}
\] 

\medskip 

is bounded uniformly for $n > N$. 
In particular, it is clear that

\[
\|\varphi\Theta^3_{\e_n} r_{\e_n}\|_{L^\infty(2t_0,t_1;L^1(\Omega))}
\]

\medskip 

is bounded uniformly and so it is left to establish the associated gradient estimate:

\begin{align*}
\sup_{t\in (2t_0,t_1)}\int_\Om\left|\partial_x\left(\varphi_{t}\Theta^3_{\e_n} r_{\e_n,t} \right)\right|\diff x \leq \underbrace{\left\|\partial_x\left(\varphi\Theta^3_{\e_n}\right)\right\|_{L^\infty(2t_0,t_1;L^1(\Omega))}}_{\eqqcolon I} + \underbrace{\sup_{t\in (2t_0,t_1)}\int_\Om\left|\varphi_{t}\Theta^3_{\e_n} \partial_xr_{\e_n,t} \right|\diff x }_{\eqqcolon II}.
\end{align*}

By our approximation hypotheses and the $C^1$ bound on $\varphi$, $I$ is uniformly bounded.
On the other hand, to bound $II$, we change from Eulerian to Lagrangian variables, writing

\begin{align*}
    II = \sup_{t\in (2t_0,t_1)}\int_\Om\left|\varphi_{t}\Theta^3_{\e_n} \partial_xr_{\e_n,t} \right|\diff x =  \sup_{t\in (2t_0,t_1)}\int_0^2\frac{1}{S_{\e_n,t}\circ X_{\e_n,t}}\left|\left(\varphi_{t}\Theta^3_{\e_n} \partial_xr_{\e_n,t} \right)\circ X_{\e_n,t}\right|\diff m.
\end{align*}
Due to Equality \eqref{eq:lagrangechain}, it holds that 
\[
\frac{\partial_xr_{\e_n,t}\circ X_{\e_n,t}}{S_{\e_n,t}\circ X_{\e_n,t}} = \partial_mu_{\e_n,t} 
\]
which means that $II$ satisfies the inequality
\begin{align*}
    II & =  \sup_{t\in (2t_0,t_1)}\int_0^2\left|\partial_m u_{\e_n,t}\cdot \left(\varphi_{t}\Theta^3_{\e_n} \right)\circ X_{\e_n,t} \right|\diff m 
    \\[5pt]
    & =  2\sup_{t\in (2t_0,t_1)}\int_0^2\left(\partial_m u_{\e_n,t}\cdot \left(\varphi_{t}\Theta^3_{\e_n} \right)\circ X_{\e_n,t} \right)_{+}\diff m  - \sup_{t\in (2t_0,t_1)}\int_0^2\partial_m u_{\e_n,t}\cdot \left(\varphi_{t}\Theta^3_{\e_n} \right)\circ X_{\e_n,t} \diff m 
      \\[5pt]
    & =  2\sup_{t\in (2t_0,t_1)}\int_0^2\left(\partial_m u_{\e_n,t}\cdot \left(\varphi_{t}\Theta^3_{\e_n} \right)\circ X_{\e_n,t} \right)_{+}\diff m  + \sup_{t\in (2t_0,t_1)}\int_0^2 u_{\e_n,t}\cdot \partial_m \left[\left(\varphi_{t}\Theta^3_{\e_n} \right)\circ X_{\e_n,t}\right] \diff m 
     \\[5pt]
    & =  2\sup_{t\in (2t_0,t_1)}\int_0^2\left(\partial_m u_{\e_n,t}\cdot \left(\varphi_{t}\Theta^3_{\e_n} \right)\circ X_{\e_n,t} \right)_{+}\diff m  + \sup_{t\in (2t_0,t_1)}\int_\Om r_{\e_n,t}\cdot \partial_x \left(\varphi_{t}\Theta^3_{\e_n} \right) \diff x 
\end{align*}

\medskip 

where, in the above, we performed integration by parts and then changed back to Eulerian variables in the right most term.

\medskip 

Consequently, applying Inequality \eqref{eq:ostest} to the first term in the last line of the above system of equalities, we conclude that  
\medskip 

\[
II \leq  4C_{12}\left(
\frac{1}{t_0} + 1\right) + 4C_{13} + I
\]

and hence 

\medskip 

\[\|
\varphi\Theta^3_{\e_n} r_{\e_n}\|_{L^\infty(2t_0,t_1;BV(\Omega))}
\] 

\medskip 

is bounded uniformly for $n > N $. 

\bigskip

Now, recall that
$S_{\e_n} > \el/2$ on the support of $\varphi$ for $n  > N$.
Hence, due to Theorem \ref{apriori2}, Point 1, the quantity 
\[\left\|S_{\e_n}\varphi\right\|_{L^\infty(2t_0,t_1;BV(\Omega))}
\] 
is also uniformly bounded.

\bigskip 

Moreover, since $L^\infty(2t_0,t_1;BV(\Omega))$ is an algebra under pointwise multiplication of functions, combining the previous two estimates yields a uniform bound over $n > N$ for 
\[
\|\varphi\Theta^3_{\e_n} r_{\e_n}\cdot \varphi S_{\e_n}\|_{L^\infty(2t_0,t_1;BV(\Omega))} = \|\varphi^2\Theta^3_{\e_n} \rho_{1,\e_n}\|_{L^\infty(2t_0,t_1;BV(\Omega))}.
\]

\bigskip 

Given the above estimate, a sufficient strong compactness thus follows from the Aubin--Lions Lemma if 

\[
\varphi^2\Theta^3_{\e_n} \rho_{1,\e_n}
\]
admits a weak estimate on its time derivative. 
In particular, $\Theta^3_{\e_n}$ does not depend on time and $\varphi^2$ was chosen such that 
\[
\partial_t\varphi^2 \in C_c([0,+\infty)\times[0,L]).
\]

\medskip 

Recall from Proposition \ref{measurecompactness} that $\partial_t\rho_{1,\e_n}$ is bounded uniformly in 
$L^2(0,t_1;W^{-1,1}(\Omega))$. 
On other hand, we know that
$\varphi^2\Theta^3_{\e_n}$
is uniformly bounded in $L^\infty(0,t_1;W^{1,\infty}_0(\Om))$ and hence the product
\[
\varphi^2\Theta^3_{\e_n}\partial_t\rho_{1,\e_n}
\]
is also bounded uniformly in 
$L^2(0,t_1;W^{-1,1}(\Omega))$. 
We thus conclude a similar bound for 

\medskip 

\[
\partial_t(\varphi^2\Theta^3_{\e_n} \rho_{1,\e_n}) = \varphi^2\Theta^3_{\e_n}\partial_t\rho_{1,\e_n} + \Theta^3_{\e_n}\rho_{1,\e_n}\partial_t\varphi^2.
\]

\medskip

Now, due to the embedding $BV(\Om) \Subset L^1(\Om) \hookrightarrow W^{-1,1}(\Omega)$, applying the Aubin--Lions Lemma establishes that  
\[
(\varphi^2\Theta^3_{\e_n} \rho_{1,\e_n})_{n\in N}
\]
is strongly pre-compact in $C([2t_0,t_1]; L^1(\Omega))$. 
Moreover, due to the Riesz theorem (for instance, see \cite[Theorem 2.2.5.]{Bogachev}), this pre-compactness implies that the sequence 
\[
(\varphi^2\Theta^3_{\e_n} \rho_{1,\e_n})_{n\in N}
\]
is also pre-compact with respect to the point-wise almost everywhere convergence on $[2t_0,t_1] \times \Omega$.

\bigskip 

In particular, since we chose $\varphi$ such that
\[
\varphi \equiv 1 \text{ 
on } \{S > 2\el \} \cap \{t_1/2 > t > 2t_0 \},
\]
it follows that, up to subsequences,
\[
\Theta^3_{\e_n} \rho_{1,\e_n} \to \Theta^3 \rho_{1} \text{ pointwise almost everywhere on }  \{S > 2\el \} \cap \{t_1/2 > t > 2t_ 0 \}.
\]
Indeed, the pointwise limit of $\Theta^3_{\e_n} \rho_{1,\e_n}$ may be identified as the product of its constitutive weak limits since $\Theta^3_{\e_n}$ converges to $\Theta^3$ in $C^1_0(\Omega)$ by means of our approximation hypotheses.

\bigskip 

So far the pointwise pre-compactness has only been established in the super-level sets of $S$, however, recall that the parameters $\el > 0$ and $t_1 >t_0 > 0$ were chosen arbitrarily.
Subsequently, we consider strictly monotone sequences $(\el_k)_{k \in \N}$, $(t_k)_{k \in \N}$, $(T_k)_{k \in \N}$ which satisfy $T_k > t_k$ and such that $\el_k,t_k \to 0$ and $T_k\to +\infty$ as $k\to +\infty$.
Then, by using the established pointwise pre-compactness, one may thus extract (as was done in Proposition \ref{measurecompactness}) a countable collection of nested subsequences 

\[
\dots \subset (\e^{(k+1)}_n)_{n\in\N} \subset (\e^{(k)}_n)_{n\in\N} \subset \dots \subset  (\e^{(1)}_n)_{n\in\N}
\]

such that 

\[
\Theta^3_{\e^{(k)}_n} \rho_{1,\e^{(k)}_n} \to \Theta^3 \rho_{1} \text{ pointwise almost everywhere on }  \{S > 2\el_k \} \cap \{T_k > t > t_k \}.
\]

In particular, the diagonal subsequence $(\e^{(k)}_k)_{k\in\N}$ admits the convergence 

\[
\Theta^3_{\e^{(k)}_k} \rho_{1,\e^{(k)}_k} \to \Theta^3 \rho_{1} \text{ pointwise almost everywhere on }  \{S > \el \} \cap \{T > t > t_0 \}.
\]
as $k\to +\infty$ for any choice of $\el> 0$ and $T > t > 0$.

\bigskip 

On the other hand, due to the uniform convergence of $S$ which was established in Proposition \ref{measurecompactness}, the sequence $\Theta^3_{\e^{(k)}_k} \rho_{1,\e^{(k)}_k} $ also admits the pointwise limit 
\[
0 \leq \lim_{k\to +\infty} \left|\Theta^3_{\e^{(k)}_k} \rho_{1,\e^{(k)}_k}\right|(t,x) \leq \lim_{k\to +\infty} \left|\Theta^3_{\e^{(k)}_k} S_{\e^{(k)}_k}\right|(t,x) = 0.
\]
for any $(t,x)\in (0,+\infty)\times\Om$ for which $S(t,x) = 0$.

\bigskip

Moreover, it follows that 
\[
\Theta^3_{\e^{(k)}_k} \rho_{1,\e^{(k)}_k} \to \Theta^3 \rho_{1} 
\]
pointwise almost everywhere on $(0,+\infty) \times \Omega$ as $k\to +\infty$. 

\bigskip 

To conclude the proof, first recall that 
\[
\Theta_{\e^{(k)}_k} \to \Theta \text{ uniformly on } [0,L]
\]
by means of our approximation hypotheses.
Hence, if $x^* \in \Omega$ is a point for which $\Theta(x^*) =0 $ then, for any $t \in (0, +\infty)$ it follows from the uniform convergence of $ S_{\e^{(k)}_k}$ that

\medskip 

\[
0 \leq \lim_{k\to +\infty} \left|\Theta_{\e^{(k)}_k}\rho_{1,\e^{(k)}_k}\right|(t,x^*) \leq \lim_{k\to +\infty} \left|\Theta_{\e^{(k)}_k} S_{\e^{(k)}_k}\right|(t,x^*) = \lim_{k\to +\infty} \left|\Theta_{\e^{(k)}_k}  (t,x^*)\right |\cdot \lim_{k\to +\infty} \left|S_{\e^{(k)}_k}(t,x^*)\right| = 0
\]

\bigskip 

On the other hand, it follows from the established convergence of $\Theta^3_{\e^{(k)}_k} \rho_{1,\e^{(k)}_k}$ that
\[
\Theta_{\e^{(k)}_k} \rho_{1,\e^{(k)}_k} \to \Theta \rho_{1} 
\]
pointwise almost everywhere on $(0,+\infty)\times \{\Theta \neq 0\}$ as $k\to +\infty$.

\bigskip 

Combining the convergences on these two sets means that
\[
\Theta_{\e^{(k)}_k} \rho_{1,\e^{(k)}_k} \to \Theta \rho_{1} 
\]
pointwise almost everywhere on $(0,+\infty)\times \Omega$.

\bigskip

To deduce that the convergence also holds in $L^1([0,T]\times\Omega)$ it is left to apply Scheff\'e's Lemma (see \cite{scheffe47}) which states that a pointwise almost everywhere converging sequence of functions converges strongly in $L^1$ if and only if its $L^1$ norm converges. 

\bigskip 

It follows from  Proposition \ref{measurecompactness} that
 \[
 \rho_{1,\e^{(k)}_k} \to \rho_i  \text{ in } C([0,T];H^{-1}(\Omega))
 \]
 for any $T > 0$.

 \bigskip 
 
On the other hand, the sequence 
\[
\left(|\Theta_{\e^{(k)}_k} |\right)_{k\in \N}
\]
is uniformly bounded in $L^2([0,T];H^{1}_0(\Omega))$ and hence, by the Theorem of Banach--Alaoglu, converges weakly in  $L^2([0,T];H^{1}_0(\Omega))$ to $|\Theta|$, up to the extraction of a further subsequence.

\bigskip 

Using these two convergences together, it follows that
\[
\lim_{k\to+\infty}\int_0^T\int_\Om \left|\rho_{1,\e^{(k)}_k}\Theta_{\e^{(k)}_k} \right| \diff x \diff t = \lim_{k\to+\infty}\int_0^T\int_\Om \rho_{1,\e^{(k)}_k}\left|\Theta_{\e^{(k)}_k} \right| \diff x \diff t = \int_0^T\int_\Om\rho_{1}|\Theta|  \diff x \diff t
\]
and thus, by applying Scheff\'e's Lemma and making the relabelling $(\e^{(k)}_k)_{k\in\N} \to (\e_{n})_{n\in\N}$, we conclude the claim.
\end{proof}
\begin{proposition}\label{dxScompactness}
Let $(\rho_{1,\e_n},\rho_{2,\e_n})_{\e_n \in (0,1]}$ denote the subsequence from Proposition \ref{measurecompactness}. 
Then, up to the extraction of a further subsequence, it holds that 
\[
\partial_x S^{\alpha - \frac{1}{2}}_{\e_{n}} \to \partial_x S^{\alpha - \frac{1}{2}} \text{ in }L^2((t_0,t_1)\times\Omega)
\]
and 
\[
\frac{\rho_{i,\e_{n}}}{\sqrt{S_{\e_{n}} }}\rightharpoonup\frac{\rho_{i}}{\sqrt{S}} \text{ weakly in }L^2((t_0,t_1)\times\Omega)
\]
as $n\to +\infty$ for every $t_1 > t_0  > 0$.

\bigskip 

N.B. In the setting $\alpha = \frac{1}{2}$, the above convergence holds for $\partial_x \log(S)$ in place of $\partial_x S^{\alpha - \frac{1}{2}}$.
\end{proposition}
\begin{proof}
For the sake of exposition, the proof is detailed in the setting $\alpha \notin \{\frac{1}{2},1\}$ so as to avoid re-writing the computations when a logarithmic derivative is obtained in place of a power.
For the setting $\alpha \in \{\frac{1}{2},1\}$ an analogous argument can be made by replacing $\partial_xS^{\alpha - \frac{1}{2}}$ or  $\partial_xS^{\alpha - 1}$ with $\partial_x\log(S)$ where appropriate.

\bigskip 

Let $t_1 > t_0 > 0$.
Due to Proposition \ref{propQL2} and the weak lower semi-continuity of the $L^2$ norm, it follows that 
the limiting momentum admits the regularity :

\medskip 

\[
\partial_x S^\alpha + \rho_1\partial_x(U_1-U_2) + S\partial_x U_2 \in L^2((t_0,+\infty)\times\Omega).
\]

\medskip 

Moreover, since $S$ is bounded, the quantity
\[
\rho_1\partial_x(U_1-U_2) + S\partial_x U_2 
\]
is uniformly bounded on $(t_0,t_1)\times\Omega$ and hence, the above estimate for the momentum further implies that

\[
\partial_x S^\alpha \in L^2((t_0,+\infty)\times\Omega).
\]

\bigskip 

In the regime $\alpha \leq 1$, this regularity is enough to conclude that

\medskip 

\[
\partial_x S^{\alpha-1},\partial_x S^{\alpha-\frac{1}{2}}  \in L^2((t_0,+\infty)\times\Omega).
\]

\medskip 

In particular, this holds due to Theorem \ref{apriori}, Point 2 together with the uniform convergence of $S_{\e_n}$ established in Proposition \ref{measurecompactness} by which it follows there exists $C_2 > 0$ such that $S > C_2 > 0$ on $(t_0,+\infty)\times\Omega$. 

\bigskip 

On the other hand, if $\alpha > 1$, then we prove the estimate by taking an arbitrary $\theta > 0$ and consider the dissipation 

\medskip

\[
 \int_\Om S^{\theta}_{\e_n} \diff x \bigg |_{t=t_1} - \int_\Om S^{\theta}_{\e_n} \diff x\bigg |_{t=t_0}= \int_{t_0}^{t_1} \int_\Om \partial_t S^{\theta}_{\e_n} \diff x \diff t. 
\]

\medskip 

After using Equation \eqref{eq:sumeps} to substitute for $\partial_t S_{\e_n}$ and then integrating by parts, the dissipation satisfies 

\medskip 

\begin{equation}\label{eq:dissipationtheta}
\begin{split}
  &\int_{t_0}^{t_1} \int_\Om \partial_t S^{\theta}_{\e_n}\diff x \diff t   =  \theta\int_{t_0}^{t_1} \int_\Om S^{\theta-1}_{\e_n}\partial_tS_{\e_n} \diff x \diff t \\[5pt]
 = \theta&\int_{t_0}^{t_1} \int_\Om S^{\theta-1}_{\e_n}\partial_x\left[\e\partial_xS_{\e_n} + \partial_xS_{\e_n}^\alpha + \partial_x(U_{1,\e_n} -U_{2,\e_n} )\rho_{1,\e_n}  +\partial_x U_{2,\e_n} S_{\e_n} \right]\diff x \diff t \\[5pt]
=  \theta(1-\theta)& \int_{t_0}^{t_1} \int_\Om \e S^{\theta-2}_{\e_n}|\partial_xS_{\e_n}|^2 + \alpha S^{\theta +\alpha-3}_{\e_n}|\partial_xS_{\e_n}|^2 + S^{\theta-2}_{\e_n}\partial_xS_{\e_n} \cdot (\partial_x(U_{1,\e_n} -U_{2,\e_n} )\rho_{1,\e_n}  +\partial_x U_{2,\e_n} S_{\e_n} )\diff x \diff t.
\end{split}
\end{equation}

\medskip 

By applying an $L^2$ Young's Inequality to the two right most terms in the third line of the above equality, it follows that

\begin{align*}
     &\int_{t_0}^{t_1} \int_\Om  \alpha S^{\theta +\alpha-3}_{\e_n}|\partial_xS_{\e_n}|^2 + S^{\theta-2}_{\e_n}\partial_xS_{\e_n} \cdot (\partial_x(U_{1,\e_n} -U_{2,\e_n} )\rho_{1,\e_n}  +\partial_x U_{2,\e_n} S_{\e_n} )\diff x \diff t 
     \\[5pt]
     & \geq \frac{1}{2}\int_{t_0}^{t_1} \int_\Om \alpha S^{\theta +\alpha-3}_{\e_n}|\partial_xS_{\e_n}|^2 - \frac{1}{\alpha}S^{\theta+1-\alpha}_{\e_n}|\partial_x(U_{1,\e_n} -U_{2,\e_n} )r_{\e_n}  +\partial_x U_{2,\e_n} |^2\diff x \diff t 
\end{align*}

\medskip 

Moreover, the term

\[
|\partial_x(U_{1,\e_n} -U_{2,\e_n} )r_{\e_n}  +\partial_x U_{2,\e_n} |^2
\]

\medskip

is bounded uniformly in $L^\infty([0,+\infty]\times\Omega)$ due to our approximation hypotheses. 
Hence, there exists $c_1 > 0$, which depends only on $\alpha$ and $\beta$ such that 

\begin{align*}
     &\int_{t_0}^{t_1} \int_\Om  S^{\theta +\alpha-3}_{\e_n}|\partial_xS_{\e_n}|^2 + S^{\theta-2}_{\e_n}\partial_xS_{\e_n} \cdot (\partial_x(U_{1,\e_n} -U_{2,\e_n} )\rho_{1,\e_n}  +\partial_x U_{2,\e_n} S_{\e_n} )\diff x \diff t 
     \\[5pt]
     & \geq \frac{\alpha}{2}\int_{t_0}^{t_1} \int_\Om S^{\theta +\alpha-3}_{\e_n}|\partial_xS_{\e_n}|^2 \diff x \diff t  - c_1 \int_{t_0}^{t_1} \int_\Om S^{\theta+1-\alpha}_{\e_n} \diff x \diff t.
\end{align*}
\medskip

Substituting the above inequality into the final line of Equality \eqref{eq:dissipationtheta} and rearranging the dissipation thus yields the inequality 

\begin{align*}
 &\frac{1}{\theta(1-\theta)}\left(\int_\Om S^{\theta}_{\e_n} \diff x \bigg |_{t=t_1} - \int_\Om S^{\theta}_{\e_n} \diff x\bigg |_{t=t_0}\right) + c_1 \int_{t_0}^{t_1} \int_\Om S^{\theta+1-\alpha}_{\e_n} \diff x \diff t  \\[5pt]
& \geq \frac{2\alpha}{(\theta+\alpha-1)^2}\int_{t_0}^{t_1} \int_\Om \left|\partial_xS^\frac{\theta+\alpha-1}{2}_{\e_n}\right|^2 \diff x \diff t
\end{align*}

\medskip

which, in the case $\theta = \alpha -1$, reads 

\begin{align*}
 &\frac{1}{(\alpha-1)(2-\alpha)}\left(\int_\Om S^{\alpha-1}_{\e_n} \diff x \bigg |_{t=t_1} - \int_\Om S^{\alpha-1}_{\e_n} \diff x\bigg |_{t=t_0}\right) + c_1L|t_1-t_0| \\[5pt]
& \geq \frac{\alpha}{2(\alpha-1)^2}\int_{t_0}^{t_1} \int_\Om \left|\partial_xS^{\alpha-1}_{\e_n}\right|^2 \diff x \diff t.
\end{align*}

\medskip

Specifically, since $S_{\e_n}$ and $S^{\alpha-1}_{\e_n}$ are bounded uniformly in $L^\infty((t_0,t_1)\times\Omega)$ due to Theorem \ref{apriori}, the above inequality establishes that 

\medskip 

\[
 \partial_xS^{\alpha-\frac{1}{2}}_{\e_n}, \ \partial_xS^{\alpha-\frac{1}{2}}, \ \partial_xS^{\alpha-1}_{\e_n}, \ \partial_xS^{\alpha-1} \in L^2((t_0,t_1)\times\Omega).
\]

\medskip 

for any $n, \in \N$, $ t_1 > t_0 > 0 $ and $\alpha > 0$.

\medskip 

Given the above estimate, the desired strong convergence is proven by comparing the dissipation satisfied by the approximating system to the dissipation satisfied by the limiting system. 
As such, we first recall that, for the choice $\theta = \alpha$, the energy dissipation of the approximating system satisfies 

\begin{equation}\label{eq:approxiddsipation}
\begin{split}
 \int_\Om S^{\alpha}_{\e_n} \diff x \bigg |_{t=t_1}  & - \int_\Om S^{\alpha}_{\e_n} \diff x\bigg |_{t=t_0} =  \alpha(1-\alpha) \int_{t_0}^{t_1} \int_\Om \e S^{\alpha-2}_{\e_n}|\partial_xS_{\e_n}|^2 + \alpha S^{2\alpha-3}_{\e_n}|\partial_xS_{\e_n}|^2 \diff x \diff t 
 \\[5pt]&  +\alpha(1-\alpha) \int_{t_0}^{t_1} \int_\Om S^{\alpha-2}_{\e_n}\partial_xS_{\e_n} \cdot (\partial_x(U_{1,\e_n} -U_{2,\e_n} )\rho_{1,\e_n}  +\partial_x U_{2,\e_n} S_{\e_n} )\diff x \diff t.
\end{split}
\end{equation}

We compare the above to the dissipation satisfied by the limiting equation for the aggregate density. 
To do so, we also recall that the limiting momentum admits the regularity :

\[
\partial_x S^\alpha + \rho_1\partial_x(U_1-U_2) + S\partial_x U_2 \in L^2((t_0,+\infty)\times\Omega).
\]

\medskip 

In particular, since $\partial_t S$ coincides with the spatial derivative of the momentum (in the sense of distributions) and since the momentum vanishes on the boundary of $\Omega$ due to the no-flux condition, it follows that 
\[
\partial_t S \in L^2(t_0,+\infty;H^{-1}_0(\Omega)).
\]

Now, by using that 
\[
S^{\alpha-1} \in L^2(t_0,t_1;H^1(\Omega)) \text{ and } \partial_tS  \in L^2(t_0,t_1;H^{-1}_0(\Omega)),
\]
the duality pairing between $H^1(\Omega)$ and $H^{-1}_0(\Omega)$ facilitates the application of the parabolic chain rule from \cite[Lemma 1.5]{altluckhaus83} which justifies that the equality

\medskip 

\[
 \int_\Om S^{\alpha} \diff x\bigg |_{t=t_0}  - \int_\Om S^{\alpha}\diff x \bigg |_{t=t_1}  = \alpha\int_{t_0}^{t_1} \int_\Om S^{\alpha-1}\partial_t S \diff x \diff t
\]

holds in the sense of distributions for almost every choice of $t_1 > t_0 > 0$.
Moreover, using the evolution equation which is distributionally satisfied by $S$ thus yields the equality

\medskip 

\begin{equation}\label{eq:actualdissipation}
 \int_\Om S^{\alpha} \diff x\bigg |_{t=t_0}  - \int_\Om S^{\alpha}\diff x \bigg |_{t=t_1} \\[5pt]
= \alpha(1 - \alpha) \int_{t_0}^{t_1} \int_\Om \alpha S^{2\alpha-3}|\partial_xS^2| + S^{\alpha-2}\partial_xS \cdot (\partial_x(U_{1} -U_{2} )\rho_{1}  +\partial_x U_{2} S )\diff x \diff t.
\end{equation}

\medskip 

Together, the local in time uniform convergence of $S_{\e_n}$, which was established in Proposition \ref{measurecompactness}, and the uniform lower bound established in the regime $\alpha \leq 1$, establish that the energy on the left hand side of the dissipation admits the convergence  

\medskip 

\[
\lim_{n\to +\infty }\left(\int_\Om S^{\alpha}_{\e_n} \diff x\bigg |_{t=t_0} - \int_\Om S^{\alpha}_{\e_n} \diff x \bigg |_{t=t_1} \right) = \int_\Om S^{\alpha} \diff x\bigg |_{t=t_0} - \int_\Om S^{\alpha}\diff x \bigg |_{t=t_1}.
\]

\medskip 

In particular, the left hand side of Equality \eqref{eq:approxiddsipation} converges to the left hand side of Equality \eqref{eq:actualdissipation} in the limit as $n\to +\infty$. 
Hence, in equating the limit of the right hand side of the energy dissipation of the approximating system to the right hand side of the energy dissipation of the limiting system, it follows that

\begin{equation}\label{eq:comparediss}
\begin{split}
\lim_{n\to +\infty } & \left(\int_{t_0}^{t_1} \int_\Om \e S^{\alpha-2}_{\e_n}|\partial_xS^2_{\e_n}| + \alpha S^{2\alpha-3}_{\e_n}|\partial_xS^2_{\e_n}| + S^{\alpha-2}_{\e_n}\partial_xS_{\e_n} \cdot (\partial_x(U_{1,\e_n} -U_{2,\e_n} )\rho_{1,\e_n}  +\partial_x U_{2,\e_n} S_{\e_n} )\diff x \diff t\right)
\\[5pt]
= & \int_{t_0}^{t_1} \int_\Om \alpha S^{2\alpha-3}|\partial_xS^2| + S^{\alpha-2}\partial_xS \cdot (\partial_x(U_{1} -U_{2} )\rho_{1}  +\partial_x U_{2} S )\diff x \diff t.
\end{split}
\end{equation}

From Proposition \ref{rhoicompactness}, recall that 

\[
\partial_x(U_{1,\e_n} -U_{2,\e_n} )\rho_{1,\e_n} \to \partial_x(U_{1} -U_{2} )\rho_{1}
\]

strongly in $L^1([0,T]\times\Omega)$.

\medskip

Further, since 

\[
\left|\partial_x(U_{1,\e_n} -U_{2,\e_n} )\rho_{1,\e_n}\right | 
\]

 \medskip 
 is bounded uniformly in $n$ on $[t_0,t_1]\times\Omega$, it holds that

\medskip 

\[
\partial_x(U_{1,\e_n} -U_{2,\e_n} )\rho_{1,\e_n} \to \partial_x(U_{1} -U_{2} )\rho_{1}
\]

\medskip 

strongly in $L^2([t_0,t_1]\times\Omega)$.

\medskip 

On the other hand, it follows from the Theorem of Banach--Alaoglu that $\partial_x S^{\alpha-1}_{\e_n}$ converges weakly in $L^2([t_0,t_1]\times\Omega)$ to $\partial_x S^{\alpha-1}$ for every $t_1 > t_0 > 0$, at least up to the construction and extraction of a further diagonal subsequence, for which we do not relabel.

\medskip 

Together, the two aforementioned convergences yield the weak $L^1([t_0,t_1]\times\Omega)$ convergence of the product

\medskip 

\[
\partial_x(U_{1,\e_n} -U_{2,\e_n} )\rho_{1,\e_n} \cdot \partial_x S^{\alpha-1}_{\e_n}\rightharpoonup \partial_x(U_{1} -U_{2} )\rho_{1} \cdot \partial_xS^{\alpha-1}
\]

\medskip 

and hence, by substitution within the energy dissipation \eqref{eq:comparediss}, the above convergence can be used to identify the limiting product, from which it follows that

\begin{align*}
\lim_{n\to +\infty }  \left(\int_{t_0}^{t_1} \int_\Om \e S^{\alpha-2}_{\e_n}|\partial_xS^2_{\e_n}| + \alpha S^{2\alpha-3}_{\e_n}|\partial_xS^2_{\e_n}|\diff x \diff t\right)
= \int_{t_0}^{t_1} \int_\Om \alpha S^{2\alpha-3}|\partial_xS^2| \diff x \diff t
\end{align*}
or, written otherwise, 

\begin{align*}
\limsup_{n\to +\infty }  \left(\int_{t_0}^{t_1} \int_\Om \left|\partial_xS_{\e_n}^{\alpha-\frac{1}{2}}\right|^2\diff x \diff t\right)
\leq \int_{t_0}^{t_1} \int_\Om  \left|\partial_xS^{\alpha-\frac{1}{2}}\right|^2 \diff x \diff t.
\end{align*}

\medskip 

Thereby, we conclude the strong convergence:

\[
\partial_xS_{\e_n}^{\alpha-\frac{1}{2}}
 \to \partial_xS^{\alpha-\frac{1}{2}} \text{ in } L^2([t_0,t_1]\times\Omega)
\]
as $n\to +\infty$.

\medskip 

To conclude the claim, it is left to prove the desired weak convergence of 

\medskip 

\[
\frac{\rho_{i,\e_{n}}}{\sqrt{S_{\e_{n}}}}
\]

We first remark that the above object is bounded uniformly $L^2([0,+\infty]\times\Omega)$ and hence, up to the extraction of a diagonal subsequence, it must convergence weakly in $L^2([t_0,t_1]\times\Omega)$, for any $t_1 > t_0 > 0$, to a limiting object which is denoted $\xi$.

\medskip 

To identify $\xi$ recall that, by Proposition \ref{measurecompactness}, 

\medskip 

\[
\rho_{i,\e_{n}} \to \rho_{i} 
\text{ in }
C([t_0,t_1];H^{-1}(\Om)).
\]

\medskip 

Now, take a smooth test function $\varphi \in C^1_0((t_0,t_1)\times\Om)$ and consider the limit 
\[
\int_{t_0}^{t_1}\int_{\Om}\xi\sqrt{S}\varphi =\lim_{n\to +\infty}\int_{t_0}^{t_1}\int_{\Om}\frac{\rho_{i,\e_{n}}}{\sqrt{S_{\e_{n}}}} \cdot \sqrt{S_{\e_{n}}} \varphi  \diff x \diff t = \lim_{n\to +\infty}\int_{t_0}^{t_1}\int_{\Om}\rho_{i,\e_{n}}\varphi  \diff x \diff t  =\int_{t_0}^{t_1}\int_{\Om}\rho_{i}\varphi  \diff x \diff t.
\]

Since $\varphi$ was arbitrary, the above convergence establishes that 
\[
\xi = \frac{\rho_i}{\sqrt{S}}
\]
almost everywhere on the strict positivity set of $S$.

\medskip 

To identify the limit globally, consider a smooth non-negative test function $\varphi \in C^1_0((t_0,t_1)\times\Om)$ and recognise that

\medskip 

\[
\int_{t_0}^{t_1}\int_{\Om} \xi \varphi  \diff x \diff t   = \lim_{n\to +\infty}\int_{t_0}^{t_1}\int_{\Om}\frac{\rho_{i,\e_{n}}}{\sqrt{S_{\e_{n}}}} \varphi  \diff x \diff t \leq \lim_{n\to +\infty}\int_{t_0}^{t_1}\int_{\Om}\sqrt{S_{\e_{n}}}\varphi  \diff x \diff t  = \int_{t_0}^{t_1}\int_{\Om}\sqrt{S}\varphi  \diff x \diff t.
\]

\medskip 

Specifically, it follows that 
\[
0 \leq \xi \leq \sqrt{S}
\]
in the sense of distributions, and so $\xi$ can not take positive values on the set where $S$ vanishes, at least up to a set of zero measure.
\end{proof}

\bigskip 

\begin{proof}[Proof of Theorem \ref{thm1}.]
Consider the convergent sequence of solutions constructed in Proposition \ref{dxScompactness}. 
Then, it is proven in Proposition \ref{measurecompactness} that 
\[
\rho_{i,\e_n} \to \rho_i \text{ in } C([0,T];H^{-1}(\Omega))
\]
as $n\to +\infty$ for every $T > 0, \ i \in \{1,2\}$ and hence, the limiting curve $\rho_i$ must satisfy 
\[
\rho_{i,t} \rightharpoonup \rho_{i,0} \text{ weakly-* in } \sP(\Om)  \text{ as } t \to 0.
\]
In particular, it is sufficient to identify the limiting equation on $(0,+\infty)\times\Omega$.

\bigskip 

Take a smooth test function  $C^\infty_c((0,+\infty)\times [0,L])$ and write the weak formulation of System \eqref{eq:ecdid}:

\medskip 

\[
\int_0^\infty\int_{\Omega}\rho_{i,\e_n} \partial_t\varphi \diff x \diff t + \e \int_0^\infty\int_{\Omega}\rho_{i,\e_n} \partial_{xx}\varphi \diff x \diff t
   = \int_0^\infty\int_{\Omega} \rho_{i,\e_n}\partial_x\left(\frac{\alpha}{\alpha-1}S_{\e_n}^{\alpha-1}+U_{i,\e_n}\right)\cdot\partial_x \varphi\diff x \diff t.
\]

In the case $\alpha =1$, the contribution from the pressure law in the above equality reads $\partial_x \log(S_{\e_n})$ .

\medskip 

Passing to the limit in the left hand side of the above yields 

\medskip 

\[
\lim_{n\to+\infty}\int_0^\infty\int_{\Omega}\rho_{i,\e_n} \partial_t\varphi \diff x \diff t + \e \int_0^\infty\int_{\Omega}\rho_{i,\e_n} \partial_{xx}\varphi \diff x \diff t = \int_0^\infty\int_{\Omega}\rho_{i} \partial_t\varphi \diff x \diff t.
\]

\medskip 

To deduce the convergence of the right hand side recognise that, since $\varphi$ is compactly supported, there exist $t_1 > t_0 > 0$ such that 

\medskip 

\begin{align*}
\int_0^\infty\int_{\Omega} & \rho_{i,\e_n}\partial_x\left(\frac{\alpha}{\alpha-1} S_{\e_n}^{\alpha-1}+U_{i,\e_n}\right)\cdot\partial_x \varphi\diff x \diff t 
\\ 
& = \int_{t_0}^{t_1}\int_{\Omega} \frac{2\alpha}{2\alpha-1}\frac{ \rho_{i,\e_n}}{\sqrt{S_{\e_n}}}\partial_x\left(S_{\e_n}^{\alpha-\frac{1}{2}}\right)\cdot\partial_x\varphi + \rho_{i,\e_n}\partial_xU_{i,\e_n}\cdot\partial_x \varphi\diff x \diff t.
\end{align*}
Where the contribution from the pressure law in the above equality reads $\partial_x \log(S_{\e_n})$ in the case $\alpha =\frac{1}{2}$.

\medskip

From Proposition \ref{dxScompactness}, recall that 

\[
\frac{ \rho_{i,\e_n}}{\sqrt{S_{\e_n}}}
\]
converges weakly in $L^2((t_0,t_1)\times\Om)$, meanwhile 
\[
\partial_x\left(S_{\e_n}^{\alpha-\frac{1}{2}}\right)
\]
converges strongly in $L^2((t_0,t_1)\times\Om)$.
Consequently, their product converges weakly in $L^1((t_0,t_1)\times\Om)$ to the product of the respective weak limits.
Hence, taking the limit of the right hand side of the weak formulation yields the convergence

\medskip 

\[
\lim_{n\to+\infty}\int_0^\infty\int_{\Omega} \rho_{i,\e_n}\partial_x\left(\frac{\alpha}{\alpha-1}S_{\e_n}^{\alpha-1}+U_{i,\e_n}\right)\cdot\partial_x \varphi\diff x \diff t =  \int_0^\infty\int_{\Omega} \rho_{i}\partial_x\left(\frac{\alpha}{\alpha-1}S^{\alpha-1}+U_{i}\right)\cdot\partial_x \varphi\diff x \diff t
\]

\medskip 

and thus by, equating the limiting left and right hand sides, it follows that 

\medskip 

\[
\int_0^\infty\int_{\Omega}\rho_{i} \partial_t\varphi \diff x \diff t = \int_0^\infty\int_{\Omega} \rho_{i}\partial_x\left(f'_\alpha(S)+U_{i}\right)\cdot\partial_x \varphi\diff x \diff t.
\]
In particular, since the above equality holds for any $\varphi \in C^\infty_c((0,+\infty)\times [0,L])$, we conclude the proof.
\end{proof}
\subsection{Regularity}

\bigskip

\begin{proof}[Proof of Theorem \ref{thm2}.]
In this proof, we first establish the one-sided Inequality \eqref{eq:Oleinik3}, then, by corollary, we prove the regularity \eqref{eq:rhobound}. 
Without loss of generality, we prove the estimates for $\rho_1$.
First, let $(\rho_{1,\e_n},\rho_{2,\e_n})_{n\in \N}$ be a sequence of Solutions to system \eqref{eq:ecdid} which convergence to a weak solution of System \eqref{eq:classicform}.
Then, for a choice of $t_1 > t_0 > 0$, recall from Inequality \eqref{eq:epsoleinik} that

\medskip 

\begin{equation*}
    \sup_{\{\caS_{\e_n,t} >\el\}}\left(\Theta^3_{\e_n} \circ X_{\e_n,t} \cdot \partial_m u_{\e_n,t} \right)\leq C_{12}\left(
\frac{1}{t-t_0} + 1\right) + \e_n C_{13} \quad \mathrm{ for  \ every } \quad t \in (t_0,t_1).
\end{equation*}

\medskip 

In Eulerian coordinates, this inequality reads

\medskip 

\begin{equation*}
    \sup_{\{S_{\e_n,t} >\el\}}\left(\Theta^3_{\e_n} \cdot \frac{\partial_x r_{\e_n,t}}{S_{\e_n,t}}\right)\leq C_{12}\left(
\frac{1}{t-t_0} + 1\right) + \e_n C_{13} .
\end{equation*}

and hence 

\begin{equation*}
    \one_{\{S_{\e_n,t} >\el\}}\left(S_{\e_n,t} \Theta^3_{\e_n} \cdot \partial_x r_{\e_n,t}\right)\leq \|S_{\e_n,t} \|_{L^\infty((t_0,+\infty)\times\Omega)}^2\left(C_{12}\left(
\frac{1}{t-t_0} + 1\right) + \e_n C_{13} \right).
\end{equation*}

\medskip 

On the other hand, due to Theorem \ref{apriori2}, we know that the estimate 
\[
 \one_{\{S_{\e_n,t} >\el\}}|\partial_x S_{\e_n,t}| < C_4
\]
holds on $(t_0,+\infty)\times\Omega$, uniformly in $\e$, and thus the following inequality holds almost everywhere on $\Omega$ for each $t > t_0$.

\medskip

\begin{equation*}
\begin{split}   
    \Theta^3_{\e_n} \cdot \partial_x(\rho_{1,\e_n,t}-\el)_{+} & = \one_{\{\rho_{1,\e_n,t} >\el\}}\left(\Theta^3_{\e_n} \cdot \partial_x \rho_{1,\e_n,t} \right) \\[5pt]
   & \leq \one_{\{S_{\e_n,t} >\el\}}\left(\Theta^3_{\e_n} \cdot \partial_x \rho_{1,\e_n,t} \right) =  \one_{\{S_{\e_n,t} >\el\}} \left(\Theta^3_{\e_n} \cdot \left(\partial_x r_{\e_n,t}S_{\e_n,t}  +\partial_x S_{\e_n,t}r_{\e_n,t} \right)\right) \\[5pt]
    & \leq \|S_{\e_n,t} \|_{L^\infty((t_0,+\infty)\times\Omega)}^2\left(C_{12}\left(
\frac{1}{t-t_0} + 1\right) + \e_n C_{13} \right) +C_4\beta^3.
\end{split}
\end{equation*}

\medskip 

Let $c_1=C_1^2C_{12}+C_4\beta ^3$ with $C_1$ the constant from Theorem \ref{apriori}.
Then, we integrate a smooth test function $\varphi$ against the above inequality and integrate by parts such that the following equality holds.

\[
- \int_\Omega \partial_x \varphi   \cdot \Theta^3_{\e_n} (\rho_{1,\e_n,t}-\el)_{+} \diff x -  \int_\Omega  \varphi   \partial_x\Theta^3_{\e_n} (\rho_{1,\e_n,t}-\el)_{+} \diff x \leq \left(c_1 \left(
\frac{1}{t-t_0} + 1\right) + \e_n C_1^2 C_{13}\right)\int_\Om \varphi \diff x.   
\]

\medskip 

Using the assumed boundedness of $\partial_x \Theta^3_{\e_n} $ from our approximation hypothesis and the boundedness of $\rho_{1,\e_n,t}$ established in Theorem \ref{apriori}, the second term on the left hand side of the above inequality can be bounded such that, after rearranging the terms, this yields the estimate

\begin{equation}\label{eq:passing}
- \int_\Omega \partial_x \varphi   \cdot \Theta^3_{\e_n} (\rho_{1,\e_n,t}-\el)_{+} \diff x \leq \left(c_1 \left(
\frac{1}{t-t_0} + 1\right) + \e_n C_1^2 C_{13} + \beta^3 C_1\right)\int_\Om \varphi \diff x.
\end{equation}

\medskip 

Now, by the strong convergence of $\Theta_{\e_n}\rho_{1,\e_n}$ established in Proposition \ref{rhoicompactness}, we conclude that 

\medskip 

\[
\Theta^3_{\e_n} (\rho_{1,\e_n}-\el)_{+} \to [\partial_x(U_1-U_2]]^3(\rho_{1}-\el)_{+} \text{ in } L^1((t_0,t_1)\times\Om)
\]

\medskip 

Thus, for almost every $t \in (t_0,t_1)$ we observe the convergence
\[
\Theta^3_{\e_n} (\rho_{1,\e_n,t}-\el)_{+} \to [\partial_x(U_1-U_2]]^3(\rho_{1,t}-\el)_{+} \text{ in } L^1(\Om)
\]

which allows us to pass to the limit on both sides of Inequality \eqref{eq:passing}:

\medskip 

\[
- \int_\Omega \partial_x \varphi   \cdot [\partial_x(U_1-U_2)]^3 (\rho_{1,t}-\el)_{+} \diff x \leq \left(c_1 \left(
\frac{1}{t-t_0} + 1\right) + \beta^3 C_1\right)\int_\Om \varphi \diff x.
\]

\medskip 

A priori, the preceding inequality holds for almost every $t \in (t_0,t_1)$, however, due to the weak continuity of the curve established in \ref{measurecompactness}: $\rho_1 \in C_{weak*}([0,+\infty);\sP(\Om))$, the above inequality holds for every $t \in (t_0,t_1)$. 

\medskip 

Now, since the choice of $\varphi$ was arbitrary, the preceding inequality establishes that
\[
\partial_x\left([\partial_x(U_1-U_2)]^3 (\rho_{1,t}-\el)_{+} \right) \leq \left(c_1 \left(
\frac{1}{t-t_0} + 1\right) + \beta^3 C_1\right)
\]
in the sense of distributions.
However, we also know that 

\[
|\partial_x[\partial_x(U_1-U_2)]^3 (\rho_{1,t}-\el)_{+}| \leq C_1\beta^3.
\]

Thus, setting $K = c_1 + 2C_1\beta^3$ yields the desired estimate 

\[
[\partial_x(U_1-U_2)]^3\partial_x(\rho_{1,t}-\el)_{+} \leq K\left(
\frac{1}{t-t_0} + 1\right) 
\]
for every $t \in (t_0,t_1)$. 

\medskip 

To establish that the one-sided estimate also holds as $t_1 \to +\infty$, recognise that, by Theorems \ref{apriori} and \ref{thm:Hdissipation}, $C_1$ and $C_{12}$ are independent of $t_0$.
On the other hand, to establish that the estimate holds for suitable data if $t_0 = 0$, it is sufficient to recognise that $C_1,C_{12}$ may be chosen independently of $t_0$ if $\alpha \geq 1$ and $ S_0 \in W^{1,\infty}(\Om)$.

\medskip 

Having proven the one-sided bound, we now establish Estimate \eqref{eq:rhobound}.
Firstly, since 
\[
[\partial_x(U_1-U_2)]^3(\rho_{1,t}-\el)_{+}
\]
admits a one-sided bound and vanishes on $\partial\Omega$, an immediate consequence of our estimate is that 
\[
[\partial_x(U_1-U_2)]^3(\rho_{1,t}-\el)_{+} \in L^\infty((t_0,+\infty);BV(\Om)).
\]
Indeed, this follows from the equality
\[
\int_\Om \left| \partial_x\left( [\partial_x(U_1-U_2)]^3(\rho_{1,t}-\el)_{+}\right) \right| \diff x = 2 \int_\Om \left( \partial_x \left([\partial_x(U_1-U_2)]^3(\rho_{1,t}-\el)_{+} \right)\right)_{+} \diff x.
\]
In fact, since $\rho_i$ is also weakly continuous, it further admits the regularity
\[
[\partial_x(U_1-U_2)]^3(\rho_{1,t}-\el)_{+} \in C_{weak*}((t_0,+\infty);\BV(\Om)).
\]
\end{proof}

\begin{proof}[Proof of Theorem \ref{thm3}]
Since $\alpha,\beta,\gamma$ are fixed, the estimates of Theorems \ref{apriori} and \ref{apriori2} hold uniformly with respect to $n$ for any fixed choice of $t_1 > t_0 > 0 $, $\el > 0$ and $p \in [1,+\infty)$.
Moreover, since both H\"older and Sobolev norms are lower semi-continuous with respect to the weak convergence, Estimates \eqref{Holderlimit} and \eqref{SobolevLimit} follow directly from Theorem \ref{apriori}, Point 3. and Theorem \ref{apriori2}, Points 1 and 2 respectively.
\end{proof}

\subsection{Non-Uniqueness}

\begin{proof}[Proof of Corollary \ref{cor:nonunique}.]
  Suppose that $(\bar{\rho}_1,\bar{\rho}_2)$ can be obtained as the inviscid limit of a viscous approximation.
   Then, as assumed in the statement of the corollary, it follows that

   \medskip 
   
    \begin{equation*}
     \partial_x(U_1-U_2)^3\cdot \partial_x (\bar{\rho}_{1,t}-\el)_{+} = \hat{c}(t)\partial_x(U_1-U_2)^3\delta_{\zeta(t)} 
    \end{equation*} 
    for $t \in A$.

    \medskip 

    On the other hand, it follows from Theorem \ref{thm2} that 

    \[
    [\partial_x(U_1-U_2)]^3 \cdot \partial_x (\rho_ 1-\el)_{+}
    \]

    is bounded from above for every $t\in A\setminus\{0\}$.
    Consequently, $(\bar{\rho}_1,\bar{\rho}_2)$ can not be obtained as the inviscid limit of a viscous approximation.
    Further, since Theorem \ref{thm1} asserts that such a solution exists, there are at least two weak solutions to System \eqref{eq:classicform}.
\end{proof}

\appendix
\section{Supplementary Lemmas}
\begin{lemma}[Reflection Lemma]\label{lemma:reflection}
    Let $S \in C^\infty((0,+\infty)\times[0,L])$ denote a strictly positive classical solution of the boundary value problem 

    \begin{equation*}
\begin{cases}
    \partial_t S = \partial_{x}(\e\partial_x S +\partial_x S^\alpha) + \partial_x(\bs{v}S) \text{ in } (0,+\infty) \times \Omega \\[5pt]
    \e\partial_x S +\partial_x S^\alpha = 0 \text{ on } (0,+\infty) \times \partial\Omega
\end{cases}
\end{equation*}

\medskip 

and let $Z \co (0,+\infty)\times(-L,2L) \to \R $ and $\bs{w}\co (0,+\infty)\times(-L,2L) \to \R $ respectively be given by 

\[
Z(t,x) \coloneqq \begin{cases}
    S(t,-x) &\text{ if } x \in (-L,0), \\
    S(t,x) &\text{ if } x \in [0,L], \\
    S(t,2L-x) &\text{ if } x \in (L,2L). \\
\end{cases}
\]
and 

\[
\bs{w}(t,x) \coloneqq 
\left\{
\begin{alignedat}{2}
    -&\bs{v}_S(t,-x) &&\text{ if } x \in (-L,0), \\
    &\bs{v}_S(t,x) &&\text{ if } x \in [0,L], \\
    -&\bs{v}_S(t,2L-x) &&\text{ if } x \in (L,2L). 
\end{alignedat}
\right.
\]
Then $Z$ defines a classical solution to the reflected boundary value problem

\medskip 

 \begin{equation}\label{eq:reflection}
\begin{cases}
    \partial_t Z = \partial_{x}(\e\partial_x Z +\partial_x Z^\alpha) + \partial_x(\bs{w}Z) \text{ in } (0,+\infty) \times (-L,2L) \\[5pt]
    \e\partial_x Z +\partial_xZ^\alpha = 0 \text{ on } (0,+\infty)  \times \{-L,2L\}.
\end{cases}
\end{equation}
\end{lemma}

\bigskip 

\begin{proof}
    It follows from direct calculation that $Z$ coincides with a classical solution of Equation \eqref{eq:reflection} on the interior of each of the intervals: $(-L,0),(0,L),(L,2L)$.
    Similarly it is clear from the definition of $Z$ that the boundary condition is satisfied  on $(0,+\infty)  \times \{-L,2L\}$. 

    \medskip 

    It is left to verify the continuous differentiability of $Z$ across the lines
    $(0,+\infty) \times \{0\}$ and $(0,+\infty) \times \{L\}$ along which the reflection is made.
    Without loss of generality, we present the argument for $(0,+\infty) \times \{0\}$.

    \bigskip 

    \underline{Continuity of $Z$}: Fix $t > 0$.
    By the definition of $Z$ it holds that
    \[
    \lim_{x\to 0^{+}} Z_t(x) = \lim_{x\to 0^{+}} S_t(x) = S_t(0) = Z_t(0).
    \]
    Similarly
    \[
   \lim_{x\to 0^{-}} Z_t(x) = \lim_{x\to 0^{-}} S_t(-x) =  S_t(0) = Z_t(0)
    \]
    and hence $x\mapsto Z_t(x)$ is continuous at $0$. 

    \bigskip 
    
     \underline{Continuity of $\partial_x Z$}: Using the boundary condition and assumed strict positivity of $S$ it follows that
     \[
     \lim_{x\to 0^{+}} \partial_x S_t(x) = 0.
     \]
     Hence, by the definition of $Z$ it follows that
    \[
    \lim_{x\to 0^{+}} \partial_xZ_t(x) = \lim_{x\to 0^{+}} \partial_x S_t(x) =  0.
    \]
    Similarly
    \[
    \lim_{x\to 0^{-}} \partial_x Z_t(x)  = - \lim_{x\to 0^{-}} \partial_xS_t(-x) = 0
    \]
    and hence $x\mapsto \partial_x Z_t(x)$ is continuous at $0$.

\medskip 
    
We have identified that $Z_t,\partial_x Z_t$ are continuous at $x=0$ and same argument can be made at $x= L$.
Moreover, since the reflection is only made in the space variable, it directly follows that the time derivatives $\partial_t^k Z_t,\partial_t^k\partial_{x} Z_t$ are continuous on $(0,+\infty)\times (-L,2L)$ for any $k \in \N$.

\medskip

Now, using the equation satisfied by $S$, a bootstrapping argument shows that $\partial_{t}^{k_1}\partial_{x}^{k_2}Z$ is continuous on $(0,+\infty)\times (-L,2L)$ for any $k_1, k_2 \in \N$.
We thus conclude that Equation \eqref{eq:reflection} is satisfied in a classical sense over the whole domain $(0,+\infty) \times (-L,2L)$.
\end{proof}

\bigskip

\begin{lemma}\label{lemma:cutoff}[Smooth Urysohn Lemma]
    Let $C\subseteq \R^n$ be open and let $A,B\subset C$ be open in $C$. 
    If $A \subset B $ and 
    \[
    \dist(A,\partial B\setminus (\partial C \cap \partial B)) > 0
    \]
    then, for each $k \in \N$, there exists $\varphi \co (0,T)\times\Omega\to \R$ such that
    \begin{itemize}
        \item $\varphi \equiv 0$ on $C\setminus B$;
        \item $\varphi \equiv 1$ on $A$;
        \item The norm $\|\varphi\|_{C^k_c(\R^n)}$ depends only on $\dist(A,(\partial B\setminus (\partial C \cap \partial B)) $.
    \end{itemize}
\end{lemma}
\begin{proof}
Let $\delta > 0$ and let $P \co \R \to [0,1]$ denote a smooth decreasing function which satisfies $P(s) = 0$ if $ s \geq 3/4$ and $P(s) = 1 $ if $ s \leq 1/4$. 
Denote the Lipschitz constant of $P$ by $L_P$ and then consider the composition

\medskip 

\[
x\mapsto R(x) \coloneqq P\left(\frac{\dist(A,x)}{\delta}\right).
\]

\medskip

The function $R$ has Lipschitz constant $L_P/\delta$ since the distance function is $1$-Lipschitz.
Moreover, $R$ satisfies 
\[
R(x) = 
\begin{cases}
    1 \text{ if } \dist(A,x) \leq \delta/4;\\
    0 \text{ if } \dist(A,x) \geq 3\delta/4.
\end{cases}
\]

\medskip 

Secondly, take a smooth positive mollifier $\phi\co \R^n \to \R$ supported on $B_1(0)$ with $\phi_\e(x) \coloneqq \e^{-n}\phi(x/\e)$ and consider the convolution $R\ast \phi_\e$ with $\e = \delta/8$.
Then, since the mollifier is only supported on $B_\e(0)$ it follows that $R\ast \phi_{\e}$ is a smooth function satisfying
\[
R\ast \phi_{\e}(x) = 
\begin{cases}
    1 \text{ if } \dist(A,x) \leq \delta/8;\\
    0 \text{ if } \dist(A,x) \geq 7\delta/8.
\end{cases}
\]

Standard properties of mollifiers yield the estimate $\|\phi_\e\|_{W^{k,1}(\R^n)} \lesssim \e^{-k}$ and thus, by Young's convolution inequality, it follows that

\medskip 

\[
\|R\ast \phi_{\e}\|_{{C^{k}_c(\R^n)}} = \|R\ast \phi_{\e}\|_{{W^{k,\infty}(\R^n)}} \lesssim \delta^{-k}
\]

\medskip 

for our choice of $\e = \delta/8$.

\medskip 

To conclude, the claim, we pick $\delta = \dist(A,(\partial B\setminus (\partial C \cap \partial B))$.
Indeed, if $x \in A$, then our construction yields $R\ast \phi_\e(x) =1$. 
On the other hand, if $x \in C\setminus B$, then, since $A \subset B$, there exists $y \in \partial B \setminus (\partial C\cap \partial B)$ such that $\dist(A,x) \geq \dist(A,y) \geq \dist(A,\partial B \setminus (\partial C\cap \partial B))$ and hence, our construction yields $R\ast \phi_\e(x) =0$.
\end{proof}

\bigskip

\begin{lemma}\label{lemma:localisation}[A Local Parabolic Estimate]
Let $U\co (0,+\infty) \times \Om \to \R$ denote a smooth solution of the equation 

\medskip 

\[
\begin{cases}
\partial_t U - \partial_x(a\partial_xU) = \partial_x f + g & \text{ in } (0,+\infty)\times \Om, \\[5pt]
U = 0 & \text{ on } (0,+\infty)\times \partial\Om.
\end{cases}
\]

\medskip 

Further, assume there exists $p  \in (1,+\infty)$, $\eta \in (0,1)$, $t_1 > t_0 > 0, \  A\subset (t_0,t_1)\times \Omega$ and $c_0 > 0 $ such that
\[
\|U\|_{L^\infty(A)}, \quad \|\partial_x a\|_{L^p(A)}, \quad \|a\|_{C^{0,\eta}(A)} , \quad \sup_A \frac{1}{a}, \quad \sup_A {a} < c_0
\]

\medskip

Then, for each $B\subset A$ such that $\dist(A, \partial B) > d$, there exists $c_1$, whose size depends only on $c_0,t_0,p, \eta, |t_1 - t_0|$ and $d$ such that

\medskip 

\[
\|\partial_x U\|_{L^p(B)} \leq c_1\left(1 + \|f\|_{L^p(A)} + \|g\|_{L^p(A)}\right).
\]

\end{lemma}

\begin{proof}
    Let $\varphi\co[0,+\infty) \times \overline{\Omega}\to [0,1]$ denote a smooth cut-off function such that 
   \begin{itemize}
       \item $\varphi\equiv 1$ on $B$;
       \item $\varphi\equiv 0$ on $([0,T)\times\Omega)\setminus A$;
       \item The size of 
       \[
       \|\varphi\|_{C^2([0,+\infty]\times \overline{\Omega})}
       \]
    depends only on $d$ and $t_0$.
   \end{itemize}

Then, multiply the equation for $U$ by $\varphi$ such that 
\[
\partial_t(\varphi U) = U\partial_t\varphi  + \varphi \partial_x(a\partial_xU) +\varphi\partial_x f + \varphi g
\]

and let $R \coloneqq U\varphi$.

\medskip 

Rewriting the above equation in divergence form, it follows that 

\begin{align*}
\partial_t R & = \partial_t(\varphi U) = U\partial_t\varphi  + \partial_x(a\partial_x(U\varphi)) - 2 \partial_x(a\partial_x\varphi U) + \partial_x(\partial_x \varphi a)U + \partial_x (\varphi f) - f\partial_x\varphi  + \varphi g \\[5pt]
& = U\partial_t\varphi  +\partial_x(a\partial_xR) - 2 \partial_x(a\partial_x\varphi U) + \partial_x(\partial_x \varphi a)U + \partial_x (\varphi f) - f\partial_x\varphi  + \varphi g
\end{align*}

\medskip 

Now, since $\varphi$ supported on the closure of $A$, and since
\[
\|U\|_{L^\infty(A)}, \quad \|\partial_x a\|_{L^p(A)} , \quad \sup_A \frac{1}{a}, \quad \sup_A {a} < c_0,
\]
it follows that 

\medskip 
\[
\|a\partial_x \varphi U\|_{L^p((0,+\infty)\times\Om)} , \quad \|\partial_x (\partial_x \varphi a)U\|_{L^p((0,+\infty)\times\Om)}
\]

\medskip 

are bounded. We now denote 

\begin{align*}
F &\coloneqq -2\partial_x(a\partial_x\varphi U) + \varphi f, \\[5pt]
G &\coloneqq U\partial_t \varphi + \partial_x (\partial_x \varphi a)U - f\partial_x \varphi + \varphi g
\end{align*}

so that 

\medskip

\begin{equation}\label{eq:Reqn}
\begin{cases}
\partial_t R = \partial_x(a\partial_x R) + \partial_x F + G \text{ in } (0,+\infty)\times \Om, \\[5pt]
R = 0 \text{ on } (0,+\infty)\times \partial\Om.
\end{cases}
\end{equation}
with $R(\cdot,0) \equiv 0$.

\medskip 

By definition of $F$ and $G$, there exists $c_2 > 0$ whose size depends only on $d,t_0$ and $c_0$ such that 

\medskip 

\[
\|F\|_{L^p((0,+\infty)\times\Om)} +   \|G\|_{L^p((0,+\infty)\times\Om)} \leq c_2\left(1 + \|f\|_{L^p(A)} + \|g\|_{L^p(A)}\right).
\]

\medskip 

Further, since the principal coefficient in Equation \eqref{eq:Reqn} is $a$ and $a$ is H\"older continuous on $A$, we can apply \cite[Theorem 1.6]{byun07} or \cite[Theorem 8.1]{DongKim11} to Equation \eqref{eq:Reqn} by which it follows that there exists $c_3 > 0 $ whose size depends only on $c_0,p, \eta$ and $|t_1 - t_0|$
such that 

\medskip 

\begin{align*}
    \|\partial_x U\|_{L^p(B)} \leq \|\partial_x R\|_{L^p((0,t_1)\times\Omega)}&  \leq c_3\left(\|F\|_{L^p((0,+\infty)\times\Om)} +  \quad \|G\|_{L^p((0,+\infty)\times\Om)}\right)\\[5pt]
&\leq  c_2c_3\left(1 + \|f\|_{L^p(A)} + \|g\|_{L^p(A)}\right)
\end{align*}

and by which we conclude the claim.
\end{proof}

\bigskip 
\begin{proposition}\label{propn:nlg}[Riccati Comparison]
    Let $H \in W^{1,1}_{loc}(0,+\infty)$, $c\in  L^1_{loc}(0,+\infty)$ and $t_1 > t_0 > 0$.
    Further, suppose that there exists $\lambda > 0$ such that 

    \medskip 
    \begin{equation}\label{eq:integralhypothesis}
    H'(t) \leq c(t) - \lambda H^2(t) \quad \mathrm{for \ almost \ every} \quad t \in (t_0,t_1). 
    \end{equation}

    \medskip 
    
    Then $H$ satisfies
   
    \medskip 
    
    \[
     H(t) \leq \frac{1}{\lambda}\cdot\left( \frac{1}{t-t_0} + 1\right) + \sup_{s \in [t_0,t_1]} \int_s^{s+2} c_{+}(r) \diff r \quad \mathrm{ for } \quad t \in (t_0,t_1).
    \]

    \medskip 
    
   Here $c_{+}$ denotes the positive part of $c$.
\end{proposition}
\begin{proof}
    First, let $k,s > 0$ and consider the ansatz $K_k\co (0,+\infty)  \to \R $ given by 
   
    \medskip 
    
    \[
    K_k(t) \coloneqq \int_{s}^t c_{+}(r) \diff r + \frac{1}{\lambda}\cdot\frac{1}{t-s + \frac{1}{k}}
    \]

    \medskip 
      
    which satisfies 

    \medskip

    \begin{equation*}
    K_k'(t) = c_{+}(t) - \frac{1}{\lambda}\left(\frac{1}{t-s+\frac{1}{k}}\right)^2 \geq c(t) - \lambda K_k^2(t)
    \end{equation*}
    
    \medskip 

    for almost every $t > s$. 
    By subtracting the above equation for $K'_k$  from the differential inequality satisfied by $H'$, it follows that

    \medskip 
    
    \[
    H'(t)-K'(t) \leq \lambda(K^2_k(t)-H^2(t)) = - \lambda(H(t)-K_k(t)) \cdot (K_k(t)+H(t)).
    \]

    \medskip 

    Further, applying a Gr\"onwall argument to the above, it follows that

    \[
    H(t)-K_k(t) \leq \left(H(s)-K_k(s) \right)\exp\left(-\lambda \int_s^t K_k(r) +H(r) \diff r\right) = \left(H(s)-\frac{k}{\lambda} \right)\exp\left(-\lambda \int_s^t K_k(r) +H(r) \diff r\right).
    \]

    \medskip 
    
    Hence, choosing $k$ so that 
    \[
    \frac{k}{\lambda} > H(s),
    \]
    the previous inequality implies that 
    \[
    H(t) \leq K_k(t) =  \int_{s}^t c_{+}(r) \diff r + \frac{1}{\lambda}\cdot\frac{1}{t-s + \frac{1}{k}}
    \]
    for every $t > s$.

    \medskip 
    
    To conclude the claim, first take the $\limsup$ as $k\to+\infty$ on both sides of the above inequality, to deduce that
    
    \medskip 
    \[
    H(t) \leq  \int_{s}^t c_{+}(r) \diff r + \frac{1}{\lambda}\cdot\frac{1}{t-s}.
    \]

    \medskip 
    
    Then, if $t \in (t_0 + 2,t_1)$, pick $s > t_0$ such that $t \in (s+1,s+2]$ so that $H(t)$ satisfies

    \medskip 
    
    \[
    H(t) \leq  \int_{s}^t c_{+}(r) \diff r + \frac{1}{\lambda}\cdot\frac{1}{t-s} \leq \int_{s}^{s+2} c_{+}(r) \diff r + \frac{1}{\lambda}.
    \]
    \medskip 

     On the other hand, if $t \in (t_0,t_0+2]$ then choosing $s = t_0$ yields
      \[
    H(t) \leq \int_{t_0}^{t_0+2} c_{+}(r) \diff r + \frac{1}{\lambda}\cdot\frac{1}{t-t_0}.
    \]
   Together, the two preceding estimates provide a bound for $H(t)$ across the whole interval $(t_0,t_1)$. Indeed, the aggregation of the two estimates yields the desired global estimate: 

    \medskip
    
    \[
     H(t) \leq  \frac{1}{\lambda}\cdot\left(\frac{1}{t-t_0}+1\right) + \sup_{s \in [t_0,t_1]}\int_{s}^{s+2} c_{+}(r) \diff r.
    \]
\end{proof}
\AtNextBibliography{\small}
\printbibliography
\end{document}